\documentclass[11pt, twoside]{article}

\usepackage[english]{babel}

\usepackage{amssymb}
\usepackage{mathrsfs}
\usepackage{amsmath}
\usepackage{amsthm}
\usepackage{amsfonts}
\usepackage{latexsym}
\usepackage{indentfirst}
\usepackage{color}
\usepackage{txfonts}
\usepackage{enumitem}

\usepackage{anysize}

\usepackage[colorlinks=true,
linkcolor=blue,
citecolor=red,
urlcolor=magenta,
]{hyperref}

\allowdisplaybreaks

\hypersetup{pdftitle={Lizorkin--Triebel Spaces and Differences},
pdfauthor={Marc Hovemann, Winfried Sickel, Dachun Yang, Wen Yuan and Yirui Zhao}}

\newtheorem{theorem}{Theorem}[section]
\newtheorem{lemma}[theorem]{Lemma}
\newtheorem{corollary}[theorem]{Corollary}
\newtheorem{proposition}[theorem]{Proposition}
\theoremstyle{definition}
\newtheorem{remark}[theorem]{Remark}
\newtheorem{definition}[theorem]{Definition}

\numberwithin{equation}{section}

\setlist[enumerate]{font=\normalfont,align=right,labelsep=0.5em,
  leftmargin=*,itemsep=0.3\baselineskip,parsep=0pt,
  topsep=0.4\baselineskip,partopsep=0pt}
\setlist[enumerate,1]{label=(\roman*),ref=\roman*,widest=viii}
\setlist[enumerate,2]{label=(\alph*),ref=\alph*,widest=m}
\setlist[enumerate,3]{label=(\arabic*),ref=\arabic*}

\begin{document}
\arraycolsep=1pt
\title{\bfseries\Large Sharp Characterizations of Lizorkin--Triebel Spaces
in Terms of Differences\footnotetext{\hspace{-0.35cm} 2020
\emph{Mathematics Subject Classification}. Primary 46E35;
Secondary 42B25, 42B35.
\endgraf \emph{Key words and phrases}.
Lizorkin--Triebel space, difference, ball mean,
pointwise modulus of smoothness,
$u$-mean.
\endgraf
This project is partially supported by the National Natural Science Foundation of China
(Grant Nos. 12431006 and 12371093), the Beijing Natural Science
Foundation (Grant No. 1262011), and
the Fundamental Research Funds
for the Central Universities (Grant No. 2253200028).}}
% Corresponding author to be designated; attach the following footnote to the chosen name.
% \footnote{Corresponding author, E-mail: \texttt{}.}
\author{Marc Hovemann, Winfried Sickel,
Dachun Yang,
Wen Yuan and Yirui Zhao}
\date{\today}
\maketitle

\vspace{-0.7cm}

\begin{center}
\begin{minipage}{13cm}
{\small\textbf{Abstract}\quad
We study various  characterizations by differences of  Lizorkin--Triebel spaces $F^s_{p,q}$.
These investigations are done in the framework of so-called $u$-means,
generalizing Stein-type differences, ball means, and pointwise moduli of smoothness.
Our main aim here consists in the determination of the optimal parameter range.
It turns out that the known
sufficient conditions are indeed optimal in this respect.
Our contribution is the necessity in
all these cases.
}
\end{minipage}
\end{center}

\vspace{0.2cm}
\tableofcontents
\vspace{0.2cm}

\section{Introduction}

Throughout this article, we work in $\mathbb{R}^d$, and hence
we suppress the underlying space $\mathbb{R}^d$
from the notation for function spaces.

Nowadays Lizorkin--Triebel spaces $F^s_{p,q}$ represent
a well-established tool to describe  the regularity of
functions and distributions. There are various possibilities to characterize them, e.g.,
by Fourier decompositions, atoms, molecules, wavelets, local approximation,
and differences.
Some of these characterizations are valid only under additional
restrictions with respect to the
parameters $s,p$, and $q$.
The characterizations by differences give a direct description in physical
space, but the admissible parameters depend on how the differences are
averaged. The main purpose of this article is to determine the sharp parameter
range for difference characterizations based on $u$-means, which include
Stein-type differences, ball means, and pointwise moduli of smoothness
as special cases.

An important starting point has been the work of Stein \cite{St}; see also
Strichartz \cite{Str}. For $s\in(0,1)$ and
$p\in(\max\{1,\frac{2d}{d+2s}\},\infty)$, a function $f$ belongs to the
Bessel potential space $H^s_p$ if and only if $f\in L_p$ and
\[
 \mathfrak D_s f(\cdot):=
 \left[\int_{\mathbb{R}^d}\frac{|f(\cdot)-f(y)|^2}{|\cdot-y|^{d+2s}}\,dy
 \right]^{\frac{1}{2}}
 \in L_p.
\]
Moreover, $\|f|H^s_p\|$ is equivalent to
$\|f|L_p\|+\|\mathfrak D_s f|L_p\|$.
The corresponding second-order statement holds for $s\in(0,2)$ and
$p\in(\max\{1,\frac{2d}{d+2s}\},\infty)$, with
\[
 \mathfrak D_s^* f(x):=
 \left[\int_{\mathbb{R}^d}
 \frac{|f(x+y)+f(x-y)-2f(x)|^2}{|y|^{d+2s}}\,dy
 \right]^{\frac{1}{2}},\quad \forall\,x\in\mathbb{R}^d.
\]
In that case, membership in $H^s_p$ is equivalent to
$f,\mathfrak D_s^*f\in L_p$, and
$\|f|L_p\|+\|\mathfrak D_s^*f|L_p\|$ is an equivalent norm.
The identity $H^s_p=F^s_{p,2}$ for $p\in(1,\infty)$ motivates
the extension to the general scale including higher-order smoothness.
In this larger context we will discuss the sharpness of the restrictions for $s$ and $p$ below
in Subsection \ref{Stein}.
For the Stein-type expressions below we shall use forward differences; the
general centered expression as considered by Stein is not part of our main theorem.

In addition to these Stein-type characterizations, we will consider several
further variants.
Let us mention that in our investigations the spaces $F^s_{p,q}$
are defined in a  Fourier-analytic way; see Definition \ref{def-lt}.
This definition is valid
for the full parameter ranges $s\in\mathbb{R}$, $p\in(0,\infty)$, and
$q\in(0,\infty]$. The case $p=\infty$ requires a modified definition
and is not considered here.

The Stein-type, ball mean, and pointwise modulus characterizations
can be treated in a common framework of difference spaces
$Y^{s,N,a}_{p,q,u}$, defined by $u$-means
of differences of order $N$. The mean exponent $u$ is independent of the scale
exponent $q$, and the three characterizations correspond respectively to $u=q$,
$u=1$, and $u=\infty$. Theorem~\ref{completion-characterization}
determines exactly when
$F^s_{p,q}$ and $Y^{s,N,a}_{p,q,u}$ coincide
as sets and establishes the
equivalence of their quasi-norms in that range.
This represents the main result of our article.
As it turns out in this way the sufficient conditions have been already known.

These sufficient conditions have their foundations in the work of
Kalyabin \cite{Ka1b}, Triebel \cite[Theorem~2.5.10]{Tr83}, Seeger
\cite{See}, Triebel \cite[Theorem~3.5.3]{Tr92}, and Hedberg and Netrusov
\cite[Theorem~1.1.14]{HN}. We present their relation to the general
difference spaces through Netrusov classes.
Concerning necessary conditions there have been only some isolated 
results in the literature, we refer in particular
to Christ and Seeger \cite{CS1} and Prats and Saksman \cite{PS}.
We have turned this limited knowledge into the full picture by giving the
complete necessity analysis in this framework, including the critical
lines involving $p$, $q$, and $u$ and the endpoints $s=0$ and $s=N$.

To a certain extent  we will also study the endpoint difference spaces. Theorem
\ref{all-order-endpoint-embedding} proves
$Y^{N,N,a}_{p,\infty,u}\hookrightarrow F^N_{p,2}$ for
$p\in(\frac{d}{d+N},\infty)$ and $u,a\in(0,\infty]$.
Its proof uses local polynomial approximation to obtain the
integrability needed for a local Hardy space argument, including
$u\in(0,1)$. We also record the resulting Sobolev and
Haj\l asz space embeddings.

We also discuss Fubini-type characterizations and Nikol'skij--Stein
variants for Sobolev spaces, focusing primarily on known results.

The remainder of this article is organized as follows.
In Section \ref{Section2}, we present the concrete difference
characterizations, the general main theorem, and the Fubini-type results.
We also review the history of difference characterizations, recall
results of Nikol'skij, Stein, and others on Sobolev spaces, and discuss
spaces defined on domains.
The Fourier-analytic definition of Lizorkin--Triebel spaces and their
basic properties are recalled in Section \ref{Section3}.
Section \ref{Yura} is devoted to the Netrusov classes introduced and
developed in \cite{Ne89,Ne1,HN} and their characterizations by differences.
The purpose of Section \ref{YuraII} is to establish the basic properties
of the general difference spaces and verify the sufficiency.
In Section \ref{proof2}, we give the proofs of the necessary conditions of the main result,
where they are grouped according to the corresponding parameter restrictions.
Finally, in Section \ref{endpoint-section}, we investigate the
triviality of the endpoint spaces and establish endpoint embeddings,
together with related results for Sobolev spaces.

\textbf{Notation and Conventions}\quad As usual $\mathbb{N}$ denotes
the natural numbers, $\mathbb{N}_0$
the {natural numbers including $0$}, $\mathbb{Z}$ the {integers}, and $\mathbb{R}$ the {real numbers}.
The \emph{notation $\mathbb{R}^d$} denotes the $d$-dimensional  Euclidean space.
We write
\[
 B(x,t) := \{y\in \mathbb{R}^d: \ |x-y|< t\},\quad x \in \mathbb{R}^d\ \text{and}\ t\in(0,\infty).
\]
Given $f: \mathbb{R}^d \to \mathbb{C}$, the first-order difference is defined
as $\Delta_h^1 f (x) := f(x+h)-f(x)$ with $x,h \in \mathbb{R}^d$.
Higher-order differences are introduced  by induction
\[\Delta^{N+1}_h f (x) :=  \Delta_h^1 \left(\Delta^{N}_h f\right) (x),
 \quad x,h\in\mathbb{R}^d\ \text{and}\ N\in\mathbb{N} .
\]
Sometimes it is more convenient to use the explicit formula without further reference:
\[
\Delta^{N}_h f (x) = \sum_{j=0}^N (-1)^j \, \binom{N}{j}\, f(x+[N-j]h),
\quad x,h\in\mathbb{R}^d\ \text{and}\ N\in\mathbb{N}.
\]
For a differentiable function $f$, we write
$\nabla f(x):=(\frac{\partial f}{\partial x_1}(x),\ldots,\frac{\partial f}{\partial x_d}(x))^T$
for any $x\in\mathbb{R}^d$, where the superscript $T$ denotes transposition.
Let $\mathcal{S}$ be the collection of all {Schwartz functions} on $\mathbb{R}^d$ endowed
with the usual topology and denote by $\mathcal{S}'$ its {topological dual}, namely
the space of all bounded linear functionals on $\mathcal{S}$
endowed with the weak $\ast$-topology.
The symbol $\mathcal{F}$ refers to  the {Fourier transform},
$\mathcal{F}^{-1}$ to its {inverse transform}, both defined on $\mathcal{S}'$.
By the \emph{notation $C^\infty_0$} we denote the set of all infinitely often
differentiable  functions on $\mathbb{R}^d$
with compact support.

Given a quasi-Banach space $X$,
the operator norm of a linear operator $T:X\to X$ is denoted by $\|T|\mathcal{L} (X)\|$.
For any $p,q \in(0,\infty]$, we write

\[
\sigma_p:= d\,  \max \left\{0, \frac{1}{p} - 1\right\} \ \mbox{and}\ \sigma_{p,q}:= d\, \max \left\{0,
\frac{1}{p} -1 , \frac{1}{q} - 1 \right\}  .
\]

For $r\in(0,\infty]$, let the \emph{notation $L_r^{\mathrm{loc}}$}
denote the collection of all
locally $r$-integrable functions on $\mathbb{R}^d$.

The limit $t\to 0^+$ means that there exists
a positive constant $c_0\in(0,\infty)$ such that
$t\in(0,c_0)$ and $t\to 0$.
For any $s\in\mathbb{R}$, we use the \emph{notation $\lceil s\rceil$} to denote
the smallest integer not less than $s$ and the \emph{notation $\lfloor s\rfloor$}
to denote the largest integer not greater than $s$.
The symbols $c,$ $c_1,$ $\ldots$ denote positive constants which are independent
of the main parameters involved, but may vary from line to line.
For any nonnegative quantities $F$ and $G$, we write $F\lesssim G$
or $G\gtrsim F$ if $F\leq cG$ for some such constant $c$.
If both $F\lesssim G$ and $G\lesssim F$ hold, we write $F\sim G$.
The \emph{cardinality} of a finite set $A$ is denoted by $\#A$.
Finally, in all proofs we consistently retain the notation
introduced in the original theorem (or related statement).

\section{Characterizations of Lizorkin--Triebel Spaces by Differences}

\label{Section2}

This section presents the following characterizations:
\begin{itemize}
 \item Stein-type characterizations (see Subsection \ref{Stein});
 \item ball mean characterizations (see Subsection \ref{BallMean});
 \item characterizations by a pointwise modulus of smoothness (see Subsection \ref{PMS});
 \item Fubini-type characterizations (see Subsection \ref{Fub});
 \item Nikol'skij--Stein characterization of Sobolev spaces (see Subsection \ref{NikolStein}).
\end{itemize}
Subsection \ref{general-results} places the three isotropic descriptions
in the general framework of $u$-means with $u\in(0,\infty]$ and
states the complete characterization theorem. Finally, in Subsection \ref{history}
we recall some selected results on difference
characterizations of Lizorkin--Triebel spaces.

\subsection{Stein-Type Characterizations of Lizorkin--Triebel Spaces}
\label{Stein}

In this subsection, we present Stein-type characterizations of
Lizorkin--Triebel spaces using differences of order $N$.

\begin{definition}\label{def1}
Let  $s\in\mathbb{R}$, $p\in(0,\infty)$, $q\in(0,\infty]$, and $N \in \mathbb{N}$.
Then $X^{s,N}_{p,q}$ is the collection of all
$f \in L_{q}^{\mathrm{loc}}$ such that
\begin{equation}\label{eq-1}
\| \, f \, |X^{s,N}_{p,q}\| :=   \| \, f\, | L_p \| +
\left\| \left[ \int_{\mathbb{R}^d}  \frac{|\Delta_h^N f|^q}{|h|^{sq}} \,\frac{dh}{|h|^d} \right]^{\frac{1}{q}} \middle| L_p \right\|,
\end{equation}
with the usual modification made if $q=\infty$, is finite.
\end{definition}

For $s\in(-\infty,0)$, the expression in \eqref{eq-1} yields only the trivial space,
as the following proposition shows.

\begin{proposition}\label{prop-negative-triviality}
Let $s\in(-\infty,0)$, $p\in(0,\infty)$, $q\in(0,\infty]$, and
$N\in\mathbb{N}$. Then $X^{s,N}_{p,q}=\{0\}$.
\end{proposition}
\begin{proof}
Suppose that $f\in X^{s,N}_{p,q}$ so that $f\in L_p$.
Fix $x$ with $|f(x)|\in(0,\infty)$, and let
$\varepsilon:=\frac{|f(x)|}{2(2^N-1)}$. The exceptional set
\[
E_x:=\bigcup_{j=1}^N\{h\in\mathbb{R}^d:|f(x+jh)|>\varepsilon\}
\]
has finite measure by Chebyshev's inequality and the change of variables
$y=x+jh$ for the $j$-th set in the union.
For $h\notin E_x$, the difference formula gives
\[
|\Delta_h^N f(x)|
\ge |f(x)|-\sum_{j=1}^N\binom{N}{j}|f(x+jh)|
\ge \frac{|f(x)|}{2}.
\]
Let $A_k:=\{h\in\mathbb{R}^d:2^k\le|h|<2^{k+1}\}$ for $k\in\mathbb N_0$,
and choose $k_0\in\mathbb{N}_0$
such that $|A_{k_0}|\ge2|E_x|$, which is possible because $|E_x|<\infty$.
Then $|A_k\setminus E_x|\ge|A_k|-|E_x|\ge\frac12|A_k|$
for any integer $k\ge k_0$. Consequently, if $q\in(0,\infty)$, then
\[
\int_{\mathbb{R}^d}\frac{|\Delta_h^Nf(x)|^q}{|h|^{sq}}\,\frac{dh}{|h|^d}
\gtrsim |f(x)|^q\sum_{k=k_0}^{\infty}2^{-ksq}
=\infty.
\]
If $q=\infty$, the essential supremum of
$|h|^{-s}|\Delta_h^Nf(x)|$ over $A_k\setminus E_x$ is at least
$\frac{1}{2}|f(x)|2^{-ks}$, which tends to infinity as $k\to\infty$.
Thus, the inner difference expression is infinite wherever $f(x)\ne0$,
up to a null set. Since this expression has finite $L_p$ quasi-norm, it follows that $f=0$ almost everywhere.
This completes the proof of Proposition \ref{prop-negative-triviality}.
\end{proof}

For $N=1$ and $q=2$, we recover the first-order characterization in
the Introduction: the change of variables $y:=x+h$ gives
\[
  \int_{\mathbb{R}^d} \frac{|\Delta_h^1 f(x)|^2}{|h|^{2s}} \,\frac{dh}{|h|^d}
  =   \int_{\mathbb{R}^d} \frac{|f(y)- f(x)|^2}{|y-x|^{2s}} \,\frac{dy}{|y-x|^d} .
\]
If $p=q=2$ and $N=2$, then, by interchanging integration and using $x:= y - h$, we find that
\begin{align*}
&\int_{\mathbb{R}^d}\int_{\mathbb{R}^d}
\frac{|f(x+2h)-2f(x+h)+f(x)|^2}{|h|^{d+2s}}\,dh\,dx\\
&\quad=\int_{\mathbb{R}^d}\int_{\mathbb{R}^d}
\frac{|f(y+h)-2f(y)+f(y-h)|^2}{|h|^{d+2s}}\,dy\,dh.
\end{align*}
Hence, this particular case  $p=q=2$ and $N=2$  of the Stein characterizations  is also included in our
investigations here.
For us the form in \eqref{eq-1} is more convenient than that one used by Stein.
However, we will not deal here with Stein's variant.
Before we turn to the first result we reformulate the restrictions used by Stein \cite{St}. Observe that
\[
p\in\left(\max\left\{1,\frac{2d}{d+2s}\right\},\infty\right)\quad\Longleftrightarrow\quad s\in\left(d
\left[\frac{1}{p}-\frac{1}{2}\right],\infty\right)\ \mbox{and}\ p\in(1,\infty).
\]

\begin{theorem}\label{main}
 Let $s\in\mathbb{R}$, $p\in(0,\infty)$, $q\in(0,\infty]$, and $N \in \mathbb{N}$.
Then $F^s_{p,q}=X^{s,N}_{p,q}$ as sets if and only if
\begin{equation}\label{extrem}
  s\in\left(d\max\left\{0,\frac{1}{p}-1,\frac{1}{q}-1,\frac{1}{p}-\frac{1}{q}\right\},N\right) .
\end{equation}
Under the condition in \eqref{extrem} their quasi-norms are equivalent.
\end{theorem}

\begin{remark}\label{bem1}
\begin{enumerate}
\item As mentioned above,  $H^s_p = F^s_{p,2}$ if
$p\in(1,\infty)$ and $s\in \mathbb{R}$; see also Lemma \ref{bessel} below.
If we fix $q=2$ and assume $p\in(1,\infty)$, then Theorem \ref{main} confirms
that Stein \cite{St} has found the optimal range for the validity
of his characterizations in the cases
where $N=1$ and $N=2$, $p=2$, and he was aware of this.
His simple argument for $s\in(0,d(\frac{1}{p}-\frac{1}{q}))$
will be recalled in Subsection \ref{prats}.
Detailed comments on the history of Theorem \ref{main} will be given below in Subsection \ref{history}.
\item If $p<q$ and
$s\in(d\max\{0,\frac{1}{p}-1\},d(\frac{1}{p}-\frac{1}{q})]$,
then $F^s_{p,q}\not\subset X^{s,N}_{p,q}$, as follows from
Theorem \ref{completion-pu-obstruction} when $s\in(-\infty,N)$ and from
Lemma \ref{monoton2} and Theorem \ref{completion-upper-endpoint} when $s\in[N,\infty)$.
For the first-order case $N=1$ and $q=2$ recalled in the Introduction,
the critical relation
\begin{equation*}
p\in(1,2)\ \mbox{and}\ s=d\left(\frac{1}{p}-\frac{1}{2}\right)\in(0,1)
\end{equation*}
is equivalent to $p=\frac{2d}{d+2s}$. In this limiting situation,
Fefferman \cite{F1} proved the weak-type estimate
\[
\left\| \left[ \int_{\mathbb{R}^d} \frac{|\Delta_h^1 f|^2}{|h|^{2s}} \,\frac{dh}{|h|^d} \right]^{\frac{1}{2}}
\middle| L_{p,\infty} \right\|
\lesssim \| \, f\, |F^s_{p,2}\|  ,
\]
where $L_{p,\infty}$ denotes the weak $L_p$ space. We refer to
\cite{CW,DSSVY23,F2,Sato19,SWYY18,BSVY,Frank,Wang} for further related developments.
\item When we compare the spaces $F^s_{p,q}$ and $X^{s,N}_{p,q}$
theoretically the following situations may occur:
\begin{enumerate}[label=(\alph*)]
 \item  $F^s_{p,q}= X^{s,N}_{p,q}$ as sets and their quasi-norms are equivalent;
 \item  $F^s_{p,q}\neq X^{s,N}_{p,q}$ as sets;
 \item  $F^s_{p,q}= X^{s,N}_{p,q}$ as sets and their quasi-norms are not equivalent.
\end{enumerate}
From Theorem \ref{main}, we infer that case (c) cannot occur.
\end{enumerate}
\end{remark}

\textbf{A Useful  Modification} \quad
We next restrict the increments to $|h|<a$, where $a\in(0,\infty)$,
and introduce the corresponding difference spaces.

\begin{definition}\label{def1a}
Let $s\in\mathbb{R}$, $p\in(0,\infty)$, $q\in(0,\infty]$,  $N \in \mathbb{N}$, and
$a\in(0,\infty]$.
Then $X^{s,N,a}_{p,q}$ is the collection of all
$f \in L_{q}^{\mathrm{loc}}$ such that
\begin{align*}
\|f|X^{s,N,a}_{p,q}\| :=\|f| L_p \|
+ \left\| \left[ \int_{|h|< a}
\frac{|\Delta_h^N f|^q}{|h|^{sq}} \,\frac{dh}{|h|^d} \right]^{\frac{1}{q}}
\middle| L_p \right\|,
\end{align*}
with the usual modification made if $q=\infty$, is finite.
\end{definition}

Clearly,  $X^{s,N,\infty}_{p,q} =  X^{s,N}_{p,q}$.
The  counterpart of Theorem \ref{main} reads as follows.

\begin{theorem}
Let $s\in\mathbb{R}$, $p\in(0,\infty)$, $q\in(0,\infty]$,
$N\in\mathbb{N}$, and $a\in(0,\infty)$.
Then $F^s_{p,q}=X^{s,N,a}_{p,q}$ as sets if and only if
\eqref{extrem} holds. Under the condition in \eqref{extrem}, their quasi-norms are equivalent.
\end{theorem}

\begin{remark}
 Sometimes the possibility to work with $a\in(0,\infty)$ is of importance.
It allows a better localization of estimates.
\end{remark}

\subsection{Characterizations by Ball Means of Differences}\label{BallMean}

We now turn to characterizations by ball means of differences,
which hold for a wider parameter range than the Stein-type characterizations.

\begin{definition}\label{def1y}
Let $s\in\mathbb{R}$, $p\in(0,\infty)$, $q\in(0,\infty]$, and $N \in \mathbb{N}$.
Then $Y^{s,N}_{p,q}$ is the collection of all
$f \in L_{1}^{\mathrm{loc}}$ such that
\begin{align*}
\|f|Y^{s,N}_{p,q}\| :=\|f| L_p \|
+ \left\| \left[ \int_{0}^\infty \frac{1}{t^{sq}} \left\{ \frac1{t^{d}} \int_{B({\bf 0},t)}
|\Delta_h^N f|\,dh\right\}^q\, \frac{dt}{t} \right]^{\frac{1}{q}} \middle| L_p \right\|,
\end{align*}
with the usual modification made if $q=\infty$, is finite.
\end{definition}

Obviously there is an additional integration in the quasi-norm
$\| \, \cdot \, |Y^{s,N}_{p,q}\|$.
One has to take mean-values of differences over balls first.

\begin{theorem}\label{mainmain}
 Let $s\in\mathbb{R}$, $p\in(0,\infty)$, $q\in(0,\infty]$, and $N \in \mathbb{N}$.
Then $F^s_{p,q}=Y^{s,N}_{p,q}$ as sets if and only if
\begin{equation}\label{extrem1}
  d \, \max \left\{0, \frac{1}{p} -1, \frac{1}{q} -1 \right\} < s  < N .
\end{equation}
Under the condition in \eqref{extrem1}, their quasi-norms are equivalent.
\end{theorem}

\begin{remark}\label{bem2}
\begin{enumerate}
\item Condition \eqref{extrem1} is no more restrictive than condition \eqref{extrem}.
Hence, the parameter range in Theorem \ref{mainmain} is wider than that in Theorem \ref{main}.
This is the advantage of the additional integration.
\item Let $p\in(0,\infty)$, $q\in(0,\infty]$, and $s\in(0,\infty)$.
Then
$Y^{s,N}_{p,q} \cap [L_1+ L_\infty] \hookrightarrow F^s_{p,q}$;
see Corollary \ref{emb11} below.
\item As in the case of the spaces $X^{s,N}_{p,q}$, when  we compare $ Y^{s,N}_{p,q}$
and $F^s_{p,q}$,  Theorem \ref{mainmain} shows
that the theoretically possible situation of coincidence of the sets and nonequivalence of
the quasi-norms does not occur; see Remark \ref{bem1}.
\end{enumerate}
\end{remark}

\textbf{The Modification}\quad We also consider the scale integral
restricted to $t\in(0,a)$, where $a\in(0,\infty)$.

\begin{definition}\label{def1ya}
Let $s\in\mathbb{R}$, $p\in(0,\infty)$, $q\in(0,\infty]$, $N \in \mathbb{N}$,
and $a\in(0,\infty]$.
Then $Y^{s,N,a}_{p,q}$ is the collection of all
$f \in L_{\max \{p,1\}}^{\mathrm{loc}}$ such that
\begin{align*}
\|f|Y^{s,N,a}_{p,q}\| :=\| \, f\, | L_p \|
+ \left\| \left[ \int_{0}^a \frac1{t^{sq}} \left\{ \frac1{t^{d}} \int_{B({\bf 0},t)}
|\Delta_h^N f| \,dh\right\}^q \,\frac{dt}{t} \right]^{\frac{1}{q}}
\middle| L_p \right\|,
\end{align*}
with the usual modification made if $q=\infty$, is finite.
\end{definition}

As before we have   $Y^{s,N,\infty}_{p,q} =  Y^{s,N}_{p,q}$.
Here the main result is as follows.

\begin{theorem}
Let $s\in\mathbb{R}$, $p\in(0,\infty)$, $q\in(0,\infty]$,
$N\in\mathbb{N}$, and $a\in(0,\infty)$.
Then $F^s_{p,q}=Y^{s,N,a}_{p,q}$ as sets if and only if
\eqref{extrem1} holds. Under the condition in \eqref{extrem1}, their quasi-norms are equivalent.
\end{theorem}

For related difference characterizations, see also
\cite{IN19} and \cite[Section~2.5.3]{Saw18}.

\subsection{Characterizations by Pointwise Moduli of Smoothness}\label{PMS}

In this subsection, we study characterizations by pointwise moduli of smoothness,
replacing the ball mean of $|\Delta_h^Nf(x)|$ by
$\mathop{\operatorname{ess\,sup}}_{|h|<t}|\Delta_h^Nf(x)|$.

\begin{definition}\label{def1z}
Let $s\in\mathbb{R}$, $p\in(0,\infty)$, $q\in(0,\infty]$, and $N \in \mathbb{N}$.
Then $Z^{s,N}_{p,q}$ is the collection of all
$f \in L_{\infty}^{\mathrm{loc}}$ such that
\begin{align*}
\|f|Z^{s,N}_{p,q}\|:=\|f| L_p\|+
\left\|\left[ \int_{0}^\infty
\mathop{\operatorname{ess\,sup}}_{|h|< t}\frac{|\Delta_h^N f|^q}{t^{sq}} \,\frac{dt}{t}
\right]^{\frac{1}{q}} \middle| L_p \right\|,
\end{align*}
with the usual modification made if $q=\infty$, is finite.
\end{definition}

\begin{theorem}\label{maininfty}
Let $s\in\mathbb{R}$, $p\in(0,\infty)$, $q\in(0,\infty]$, and $N\in\mathbb{N}$.
Then $F^s_{p,q}=Z^{s,N}_{p,q}$ as sets if and only if
\begin{equation}\label{extrem1bb}
 s\in\left(d\max\left\{\frac{1}{p},\frac{1}{q}\right\},N\right).
\end{equation}
Under the condition in \eqref{extrem1bb}, their quasi-norms are equivalent.
\end{theorem}

\begin{remark}
\begin{enumerate}
\item Condition \eqref{extrem1bb} is more restrictive than the conditions \eqref{extrem}
and \eqref{extrem1}. For the simplification we have to pay a high price.
\item As before, when comparing $ Z^{s,N}_{p,q}$ and $F^s_{p,q}$,
Theorem \ref{maininfty} rules out the theoretically possible situation of coincidence of the sets
and nonequivalence of the quasi-norms. See the comments following
Theorem \ref{main} and Remark \ref{bem2}.
\end{enumerate}
\end{remark}

\textbf{The Modification} \quad We also consider the scale integral
restricted to $t\in(0,a)$, where $a\in(0,\infty)$.

\begin{definition}\label{def1za}
Let $s\in\mathbb{R}$, $p\in(0,\infty)$, $q\in(0,\infty]$, $N \in \mathbb{N}$,
and $a\in(0,\infty]$.
Then $Z^{s,N,a}_{p,q}$ is the collection of all
$f \in L_{\infty}^{\mathrm{loc}}$ such that
\begin{align*}
\|f|Z^{s,N,a}_{p,q}\| :=\|f| L_p \|
+ \left\| \left[ \int_{0}^a \mathop{\operatorname{ess\,sup}}_{|h|<t}
\frac{|\Delta_h^N f|^q}{t^{sq}} \,\frac{dt}{t} \right]^{\frac{1}{q}} \middle| L_p \right\|,
\end{align*}
with the usual modification made if $q=\infty$, is finite.
\end{definition}

Clearly,  $Z^{s,N,\infty}_{p,q} =  Z^{s,N}_{p,q}$.
Here the main result is as follows.

\begin{theorem}
Let $s\in\mathbb{R}$, $p\in(0,\infty)$, $q\in(0,\infty]$,
$a\in(0,\infty)$, and $N\in\mathbb{N}$.
Then $F^s_{p,q}=Z^{s,N,a}_{p,q}$ as sets if and only if
\eqref{extrem1bb} holds. Under the condition in \eqref{extrem1bb}, their quasi-norms are equivalent.
\end{theorem}

\subsection{The General Characterization by \texorpdfstring{$u$}{u}-Means}
\label{general-results}

In this subsection, we unify the preceding three difference characterizations
using the $u$-means introduced by Seeger \cite{See}.

\begin{definition}\label{ypsilon}
Let $d,N\in\mathbb{N}$, $p\in(0,\infty)$, $q,u,a\in(0,\infty]$, and
$s\in\mathbb{R}$. The space $Y^{s,N,a}_{p,q,u}$ consists of the
functions $f\in L_p$ such that
\begin{align*}
 \|f|Y^{s,N,a}_{p,q,u}\|
 :=\|f|L_p\|+ \left\|\left[\int_0^a \frac1{t^{sq}}
 \left\{\frac{1}{t^d}\int_{B({\bf 0},t)}|\Delta_h^Nf|^u\,dh
 \right\}^{\frac{q}{u}}\,\frac{dt}{t}
 \right]^{\frac{1}{q}}\middle|L_p\right\|,
\end{align*}
with the usual modification made when $u=\infty$ and/or $q=\infty$, is finite.
\end{definition}

Now we are in a position to formulate our main result.

\begin{theorem}\label{completion-characterization}
Let $d,N\in\mathbb{N}$, $p\in(0,\infty)$, $q,u,a\in(0,\infty]$, and
$s\in\mathbb{R}$. Then $F^s_{p,q}=Y^{s,N,a}_{p,q,u}$ as sets if and only if
\begin{equation}\label{completion-range}
 s\in\left(
 d\max\left\{0,\frac{1}{p}-1,\frac{1}{q}-1,
                   \frac{1}{p}-\frac{1}{u},\frac{1}{q}-\frac{1}{u}\right\},N
 \right).
\end{equation}
Under the condition in \eqref{completion-range}, their quasi-norms are equivalent.
\end{theorem}

The sufficient conditions in Theorem \ref{completion-characterization}
follow from the classical difference theory of Kalyabin \cite{Ka1b},
Triebel \cite[Theorem~2.5.10]{Tr83}, Seeger \cite{See}, Triebel
\cite[Theorem~3.5.3]{Tr92}, and Hedberg and Netrusov
\cite[Theorem~1.1.14]{HN} (see also \cite[Lemma~3.5]{SSV14} for finite $a$).
See Corollary \ref{umittel} for the argument
in the present notation. Section \ref{proof2} proves the necessary
conditions, including the limiting cases, and concludes the proof of the theorem.

The following table summarizes the cases $u=1$, $u=q$, and $u=\infty$.
In each case, the parameter $s$ lies strictly between the listed lower endpoint and $N$.
\begin{center}
\renewcommand{\arraystretch}{1.5}
\begin{tabular}{lll}
\hline
Mean exponent & Difference expression & Lower endpoint for $s$\\
\hline
$u=1$ & Ball means &
$d\max\{0,\frac{1}{p}-1,\frac{1}{q}-1\}$\\
$u=q$ & Stein-type differences &
$d\max\{0,\frac{1}{p}-1,\frac{1}{q}-1,
              \frac{1}{p}-\frac{1}{q}\}$\\
$u=\infty$ & Pointwise moduli &
$d\max\{\frac{1}{p},\frac{1}{q}\}$\\
\hline
\end{tabular}
\end{center}
By Theorem~\ref{completion-characterization}, the identifications in
Remark~\ref{identities}, and the exclusions for $s\notin(0,N)$ in
Section~\ref{proof2}, we recover the preceding three characterizations
for both $a\in(0,\infty)$ and $a=\infty$.

\begin{remark}
Although the parameter range in Theorem \ref{completion-characterization}
is independent of $a\in(0,\infty]$, the difference spaces themselves
may depend on whether $a$ is finite. Indeed, Corollary \ref{nec9}(i) gives
$Y^{s,N,a}_{p,q,u}\neq Y^{s,N,\infty}_{p,q,u}$
when $a\in(0,\infty)$, $s\in[0,N)$, and
$s\in(-\infty,d(\frac{1}{p}-\frac{1}{u})]$.
At $s=N$, the conditions for triviality of $Y^{N,N,a}_{p,q,u}$ also depend on whether $a$ is
finite; see Theorem \ref{endpoint-triviality}.
\end{remark}	

\subsection{Fubini-Type Characterizations of Lizorkin--Triebel Spaces}
\label{Fub}

Our aim in this subsection is to characterize Lizorkin--Triebel spaces
by one-dimensional slices. We begin with the familiar Sobolev case.
Let $d\ge 2$, $p\in(1,\infty)$, and $N \in \mathbb{N}$.
We denote by $W_p^N$ the
Sobolev space, namely the collection of all functions
whose distributional derivatives of order at most $N$ belong to $L_p$.
We associate to any $f: \mathbb{R}^d \to \mathbb{C}$ and any point
$x^j :=(x_1, \ldots \, , x_{j-1},x_{j+1}, \ldots \, , x_d) \in \mathbb{R}^{d-1}$ the function
\[
 F_{j,x^j}(t):= f(x_1, \ldots \, , x_{j-1},t\, , x_{j+1}, \ldots \, x_d)\, ,
 \quad t \in \mathbb{R}\ \text{and}\ j\in\{1,\ldots,d\} .
\]
Then a function $f\in L_p$ belongs to $W^N_p$ if and only if there
exists a set $E\subset\mathbb{R}^{d-1}$ of $(d-1)$-dimensional Lebesgue measure $0$
such that
\begin{itemize}
 \item
$F_{j,x^j}\in W^N_p (\mathbb{R})$ for any $x^j \in \mathbb{R}^{d-1} \setminus E$
and any $j\in\{1,\ldots,d\}$;
\item $ \int_{\mathbb{R}^{d-1}} \, \| \,  F_{j,x^j}| W^N_p (\mathbb{R})\|^p \, dx^j < \infty $
for $j\in\{1,\ldots,d\}$.
\end{itemize}
We refer to Ne\v{c}as \cite[Theorem~2.2]{Ne}.
Obviously to work with the functions  $F_{j,x^j}:~ \mathbb{R} \to \mathbb{C}$, $j\in\{1,\ldots,d\}$,
might have advantages  compared with a direct use of $f$ itself.

Working with
\[
 \|\, f\, |W^N_p \|^p := \|\, f\, |L_p\|^p +
 \sum_{j=1}^d \left\| \,\frac{\partial^N f}{\partial x_j^N}\, \middle|L_p\right\|^p
\]
in all dimensions $d$ we obtain
\begin{align*}
\sum_{j=1}^d
  \int_{\mathbb{R}^{d-1}} \, \| \,  F_{j,x^j} | W^N_p (\mathbb{R})\|^p \, dx^j
&=   d\, \|\, f \, |L_p\|^p +  \sum_{j=1}^d  \left\| \,\frac{\partial^N f}{\partial x_j^N}\,
\middle|L_p\right\|^p
\\
&\sim   \|\, f\, |W^N_p \|^p  .
\end{align*}
In other words,
$\|\, \cdot \, |W^N_p\|$ and $\sum_{j=1}^d (\int_{\mathbb{R}^{d-1}} \, \| \,  F_{j,x^j}| W^N_p (\mathbb{R})\|^p \,
dx^j)^{\frac{1}{p}}$ are equivalent.
In the case $N=0$ this is essentially Fubini's theorem.

Let $d\ge 2$, $p\in(0,\infty)$, and $q\in(0,\infty]$.
Following Triebel \cite[4.1]{Tr01}, we shall say that $F^s_{p,q}$
has the \emph{Fubini property} if, for any $f\in F^s_{p,q}$,
\begin{equation}\label{ws-a15}
\|\, f\, |F^s_{p,q} \|^p \sim
\sum_{j=1}^d \,  \int_{\mathbb{R}^{d-1}}  \, \| \,  F_{j,x^j}| F^s_{p,q} (\mathbb{R})\|^p \, dx^j
\end{equation}
holds. The Fubini property is due to Kalyabin \cite{Kal80}
$[p,q\in (1,\infty)]$ and Triebel \cite[Theorem~4.4]{Tr01};
see also \cite[Theorem~2.5.13]{Tr83}.
The converse membership implication below follows from the argument in
\cite[proof of Theorem~4.4, Step~2, pp.\,37--39]{Tr01} and the ball-mean
characterization in \cite[Theorem~3.5.3(i), p.\,194]{Tr92}.
\begin{proposition}\label{Fubini0}
Let $d\ge 2$,  $p\in(0,\infty)$,  $q\in(0,\infty]$, and
\begin{equation}\label{ws-a16}
s\in\left(d\,\max \left\{0, \frac{1}{p} -1, \, \frac{1}{q}-1 \right\},\infty\right).
\end{equation}
Then $F^s_{p,q}$ has the Fubini property.
Moreover, a function $f\in L_{\max\{1,p\}}$ belongs to
$F^s_{p,q}$ if and only if, for
$j\in\{1,\ldots,d\}$ and for almost every $x^j\in \mathbb R^{d-1}$, its slices $F_{j,x^j}$ belong to
$F^s_{p,q}(\mathbb{R})$  and
\[
 \sum_{j=1}^d\int_{\mathbb{R}^{d-1}}
       \|F_{j,x^j}|F^s_{p,q}(\mathbb{R})\|^p\,dx^j<\infty.
\]
In particular, the equivalence \eqref{ws-a15}
holds for any $f\in L_{\max\{1,p\}}$.
\end{proposition}

Using this proposition and Theorem \ref{mainmain}, we obtain the following result.

\begin{theorem}\label{Fubini1}
Let $d\ge 2$, $N\in\mathbb N$, $p\in(0,\infty)$, and $q\in(0,\infty]$.
Let $s$ satisfy \eqref{ws-a16} and $s\in(-\infty,N)$.
Then a function $f\in L_{\max\{1,p\}}$ belongs to $F^s_{p,q}$ if and
only if, for
$j\in\{1,\ldots,d\}$ and almost every $x^j\in\mathbb{R}^{d-1}$, its slices $F_{j,x^j}$ belong to $F^s_{p,q}(\mathbb{R})$  and
\begin{align*}
 \|f|F^s_{p,q}\|^\spadesuit
 :=\,&\|f|L_p\|\\
 &+ \sum_{j=1}^d
 \left\{\int_{\mathbb{R}^{d-1}}\int_{\mathbb{R}}
 \left(\int_0^\infty \frac 1{t^{sq}}
 \left[\frac 1{t}\int_{-t}^t|\Delta_h^NF_{j,x^j}(x_j)|\,dh\right]^q
 \,\frac{dt}{t}\right)^{\frac pq}\,dx_j\,dx^j\right\}^{\frac1p},
\end{align*}
with the usual modification made when $q=\infty$, is finite.
In particular,
the quasi-norms $\|\, \cdot\, |F^s_{p,q}\|$ and
$\|\, \cdot\, |F^s_{p,q}\|^\spadesuit$
are equivalent on $L_{\max \{p,1\}}$.
\end{theorem}

\begin{remark}
The advantage of Fubini-type characterizations consists in the possibility to extend
estimates from the one-dimensional case to the multi-dimensional case.
This has turned into a standard argument when dealing with estimates of composition operators in
the framework of
Lizorkin--Triebel spaces; we refer, e.g., to Bourdaud \cite{Bou93}, Runst and Sickel
\cite[Chapter~5]{RS}, and Triebel \cite[Section~25]{Tr01}.
\end{remark}

Replacing Theorem \ref{mainmain} by Theorem \ref{main} we obtain a further characterization.

\begin{theorem}
Let $d\ge 2$, $N\in \mathbb{N}$, $p\in(0,\infty)$, and $q\in(0,\infty]$.
Let $s$ satisfy
\[
 s\in\left(\max\left\{0,\frac{1}{p}-\frac{1}{q},\frac{d}{p}-d,\frac{d}{q}-d\right\},N\right) .
\]
Then a function $f\in L_{\max\{1,p\}}$ belongs to $F^s_{p,q}$ if and
only if, for
$j\in\{1,\ldots,d\}$ and almost every $x^j\in\mathbb{R}^{d-1}$, its slices $F_{j,x^j}$ belong to $F^s_{p,q}(\mathbb{R})$  and
\begin{align*}
\|\, f\, |F^s_{p,q}\|^\heartsuit
:=\,&\|\, f \, |L_p\|
\\
&+ \sum_{j=1}^d\,
\left( \int_{\mathbb{R}^{d-1}} \, \left\{\int_{-\infty}^\infty
\left[
\int_{-\infty}^\infty \frac{| \Delta_h^N F_{j,x^j}(x_j)|^q }{|h|^{sq}}  \, \frac{dh}{|h|} \right]^{\frac{p}{q}}
\,  dx_j\right\} \, dx^j \right)^{\frac{1}{p}},
\end{align*}
with the usual modification made when $q=\infty$, is finite.
In particular,
the quasi-norms $\|\, \cdot\, |F^s_{p,q}\|$ and
$\|\, \cdot\, |F^s_{p,q}\|^\heartsuit$
are equivalent on $L_{\max \{p,1\}}$.
\end{theorem}

\begin{remark}
 It is interesting to note that $s$ needs to satisfy $s\in(\frac{1}{p}-\frac{1}{q},\infty)$
 and not $s\in(d[\frac{1}{p}-\frac{1}{q}],\infty)$.
\end{remark}

Next we replace  Theorem \ref{mainmain} by Theorem \ref{maininfty}.

\begin{theorem}
Let $d\ge 2$, $N\in \mathbb{N}$, $p\in(0,\infty)$, and $q\in(0,\infty]$.
Let $s$ satisfy
\[
 s\in\left(\max\left\{\frac{1}{p},\frac{1}{q},\frac{d}{p}-d,\frac{d}{q}-d\right\},N\right) .
\]
Then a function $f\in L_{\max\{1,p\}}$ belongs to $F^s_{p,q}$ if and
only if, for
$j\in\{1,\ldots,d\}$ and almost every $x^j\in\mathbb{R}^{d-1}$, its slices $F_{j,x^j}$ belong to $F^s_{p,q}(\mathbb{R})$ and
\begin{align*}
\|\, f\, |F^s_{p,q}\|^\clubsuit
:=\,&\|\, f \, |L_p\|
\\
&+ \sum_{j=1}^d\,
\left( \int_{\mathbb{R}^{d-1}} \, \left\{\int_{-\infty}^\infty
\left[
\int_{0}^\infty \, \frac{\mathop{\operatorname{ess\,sup}}\limits_{-t< h< t} | \Delta_h^N F_{j,x^j}(x_j)|^q}{t^{sq}} \,
\frac{dt}{t} \right]^{\frac{p}{q}}
\,  dx_j\right\} \, dx^j \right)^{\frac{1}{p}},
\end{align*}
with the usual modification made when $q=\infty$, is finite.
In particular,
the quasi-norms $\|\, \cdot\, |F^s_{p,q}\|$ and
$\|\, \cdot\, |F^s_{p,q}\|^\clubsuit$
are equivalent on $L_{\max \{p,1\}}$.
\end{theorem}

\begin{remark}
Again it is of some interest to note that a part of the restrictions do not depend on $d$.
\end{remark}

Up to now we have only considered differences $\Delta_h^N f$ of the function
$f$ itself.
But in many situations one can switch to lower-order differences
$\Delta_h^M D^\alpha f$ of the distributional derivatives of $f$.
Essentially this follows from the following property of the Lizorkin--Triebel spaces;
see \cite[(2.3.8/3)]{Tr83}.
Let $p\in(0,\infty)$, $q\in(0,\infty]$, $s\in \mathbb{R}$, and $m \in \mathbb{N}$. Then
$\|\, f \, |F^s_{p,q}\|$ and
\[
\sum_{|\alpha|\le m} \, \|\, D^\alpha f \, |F^{s-m}_{p,q}\|
\]
are equivalent on $F^s_{p,q}$. Moreover, a tempered distribution $f$
belongs to $F^s_{p,q}$ if and only if
\begin{equation}\label{coordinate-derivative-characterization}
\|\, f \, |F^{s-m}_{p,q}\| +
\sum_{j=1}^d \, \left\|\, \frac{\partial^m f}{\partial x_j^m} \, \middle|F^{s-m}_{p,q}\right\|
<\infty.
\end{equation}
The left-hand side of \eqref{coordinate-derivative-characterization} defines
an equivalent quasi-norm on $F^s_{p,q}$
(see also \cite[Proposition~1.2]{Saw08}).
Under some additional conditions one can replace the term
$\|\, f \, |F^{s-m}_{p,q}\|$ just by $\|\, f \, |L_{p}\|$.
 We omit further details.

 \subsection{Nikol'skij--Stein Characterizations of Sobolev Spaces}\label{NikolStein}

 In this subsection, we review Nikol'skij--Stein characterizations at
 $s=N\in\mathbb{N}$, focusing on $W^N_p$ and $F^N_{p,2}$.
 Recall that $W^N_p=F^N_{p,2}$ with equivalent norms for $p\in(1,\infty)$.

 There is a remarkable extension of the following familiar characterization of $W^1_\infty (\mathbb{R})$.
 If a function $f:~(a,b) \to \mathbb{C}$ satisfies a Lipschitz condition
 with nonnegative constant $L_f$ then it has almost everywhere on $(a,b)$ a derivative $f'$ satisfying the
 inequality $|f'(x)|\le L_f$, $x\in (a,b)$.

 \begin{proposition}\label{besov}
 	Let $p\in(1,\infty)$ and $N \in \mathbb{N}$. Then
 	$f \in W^N_p$ if and only if $f\in L_p$ and
 	\[
 	\|\, f\, |{W}^N_p\|^* := \sup_{h \neq {\bf 0}} \frac{\|\Delta_h^N f|L_p\|}{|h|^{N}} < \infty .
 	\]
 	Moreover, $\|\, \cdot \, |W^N_p\|$ and  $\|\, \cdot \, |L_p\|+
 	\|\, \cdot \, |{W}^N_p\|^*$ are equivalent on $L_p$.
 \end{proposition}

 \begin{remark}
 	\begin{enumerate}
 		\item Proposition \ref{besov} is a surprising result. Let $p\in(1,\infty)$ and $s\in(0,N)$.
 		Then $f\in L_p$ and
 		\[
 		\sup_{h \neq {\bf 0}} \frac{\|\Delta_h^N f|L_p\|}{|h|^{s}}< \infty
 		\]
 		characterize the membership of $f$ in the Nikol'skij--Besov space $B^s_{p,\infty}$.
 		In the case $s=N$ the class $B^N_{p,\infty}$  is  strictly larger than the Sobolev
 		space  $W^N_p$.
 		\item Proposition \ref{besov} with $N=1$ can be found in  Nikol'skij \cite[Chapter~4, Section~8]{Ni}
 		and Stein \cite[Chapter~5, Section~3, Proposition~3]{St}.
 		There are several references for the case of $N \ge 2$, sometimes without proof.
 		Let us mention at least Kudryavtsev and Nikol'skij \cite[p.\,35]{KN},
 		Burenkov \cite[5.3]{Bu}, and  Kolyada \cite[p.\,141]{Kol}.
 		A rather short and elegant proof valid for any $N \in \mathbb{N}$ can be found in Triebel \cite{Tr10}.
 		\item It is  well known that Proposition \ref{besov} cannot be extended to $d=p=1$; see, e.g.,
 		\cite[4.8.2]{Ni}.
 	\end{enumerate}
 \end{remark}

 The following fractional counterpart of Proposition \ref{besov} follows from
 the $K$-functional characterization of Wilmes \cite[Theorem~7]{Wi}.
 To state it, we use differences of fractional order.
 Let $s\in(0,\infty)$. Then we define
 \[
 \Delta_h^s f (x):= \sum_{j=0}^\infty (-1)^j \binom{s}{j}\, f(x+[s-j]h)\, , \quad x,h\in\mathbb{R}^d .
 \]

 \begin{proposition}
 	Let $p\in(1,\infty)$ and $s\in(0,\infty)$. Then
 	$f \in H^s_p= F^s_{p,2}$ if and only if $f\in L_p$ and
 	\[
 	\|\, f\, |{H}^s_p\|^* := \sup_{0< t <1} \frac1{t^{s}}
 	\sup_{|h|< t} \, \|\, \Delta_h^s f\, |L_p\|< \infty .
 	\]
 \end{proposition}

 \begin{remark}
 	For a further study of spaces defined by $\Delta_h^sf$ we refer to the recent article by Dom\'inguez,
 	Haroske, and Tikhonov \cite{DHT} and the references given there.
 \end{remark}

 Finally, we would like to discuss a relative of Proposition \ref{besov} in the case $p\in(0,1]$.
 There have been several attempts to extend the definition of Sobolev spaces to values $p\in(0,1)$.
 Based on a characterization of $W^1_p$, $p\in(1,\infty)$, given by  Haj{\l}asz \cite{H96},
 Koskela and Saksman \cite{KS},  and  Koskela, Yang, and Zhou \cite{KYZ}
 considered the following spaces.

 \begin{definition}
 	Let $p\in(0,\infty)$.
 	\begin{enumerate}
 		\item The \emph{homogeneous  Haj{\l}asz--Sobolev space $\dot{M}^1_p$} is defined as the
 		collection of all
 		functions $f \in L_p^{\mathrm{loc}}$ satisfying that there exists
            a nonnegative function $g\in L_p$ such that, for almost every $x,y\in\mathbb{R}^d$,
 		\begin{equation}\label{ws-a36}
 		|f(x)-f(y)|\le |x-y|\, [g(x)+ g(y)].
 		\end{equation}
 		We write
 		\[
 		\|\, f\, |\dot{M}^1_p\|:=   \inf \{\| \, g\, |L_p\|:~ g \mbox{ satisfies }~
 		\eqref{ws-a36}\} .
 		\]
 		\item The  \emph{inhomogeneous  Haj{\l}asz--Sobolev space ${M}^1_p$} is defined as the
 		intersection   $\dot{M}^1_p \cap F^0_{p,2}$ equipped with the quasi-norm
 		\[
 		\|\, f\, |{M}^1_p\|:=  \| \, f\, |F^0_{p,2}\| +
 		\| \, f\, |\dot{M}^1_p\| .
 		\]
 	\end{enumerate}
 \end{definition}

 Important for us is the following alternative characterization; see
 \cite{KS} and \cite[Corollary~3.1]{KYZ}.

 \begin{theorem}\label{kosk1}
 	Let $p\in(\frac{d}{d+1},\infty)$. Then $M^1_p = F^1_{p,2}$ with equivalent quasi-norms.
 \end{theorem}

 Koskela, Yang, and Zhou \cite[Corollary~3.2]{KYZ} studied the
 inhomogeneous higher-order Haj{\l}asz--Sobolev spaces.

 \begin{definition}
 Let $p\in(0,\infty)$ and $m\in\mathbb{N}\cap[2,\infty)$.
 The \emph{inhomogeneous space $M_p^m$} consists of the functions
 $f\in L_1^{\mathrm{loc}}\cap F^0_{p,2}$ whose distributional derivatives
 $D^\alpha f$ for any multi-index $\alpha$ with
 $|\alpha|=m-1$
 belong to $M_p^1$. We equip this space with the quasi-norm
 \[
  \|f|M_p^m\|:=\|f|F^0_{p,2}\|
  +\sum_{|\alpha|=m-1}\|D^\alpha f|M_p^1\|.
 \]
 \end{definition}

 The following identity follows from Theorem~\ref{kosk1} and the
 derivative characterization \eqref{coordinate-derivative-characterization}.

 	\begin{theorem}\label{kosk2}
 		Let $m\in\mathbb{N}\cap[2,\infty)$ and
 		$p\in(\frac{d}{d+1},\infty)$. Then
 		$M_p^m=F^m_{p,2}$ with equivalent quasi-norms.
 	\end{theorem}

 In Subsection \ref{skleinerN} we shall apply Theorem \ref{kosk1}.
 For us also extensions to higher-order differences would be of interest.
 The spaces $M^N_p$ are not exactly what we need.
 For us it would be interesting whether Bojarski's characterization
 and/or Triebel's characterization of $W^N_p$, $p\in(1,\infty)$,
 has counterparts for $p\in(0,1]$.

 Bojarski \cite{Bo2} showed the following.
 A function $f \in L_p$ belongs to $W^N_p$ if and only if
 there exists a nonnegative function $g \in L_p$ such that,
 for almost every $x,y\in\mathbb{R}^d$,
 \begin{equation}\label{bojarski-pointwise-difference}
 |\Delta_h^N f(x)|\le |x-y|^N[g(x)+g(y)],
 \end{equation}
 where $h:=\frac{y-x}{N}$. The corresponding difference norm is
 $\|f|L_p\|+\inf_g\|g|L_p\|$, where the infimum is taken over
 all nonnegative $g\in L_p$ satisfying \eqref{bojarski-pointwise-difference}.

 Triebel \cite{Tr10} suggested  to consider
 spaces ${\mathbb L}_p^N (\mathbb{R}^d)^N$, $p\in(0,\infty]$, defined as follows.
 A function $f \in L_p$ belongs to ${\mathbb L}_p^N (\mathbb{R}^d)^N$ if and only if
 there exists a nonnegative function $g \in L_p$ such that,
 for any $h\in\mathbb{R}^d$ with $|h|\in(0,1]$ and for almost every $x\in\mathbb{R}^d$,
 \begin{equation}\label{triebel-pointwise-difference}
\frac{|\Delta_h^N f(x)|}{ |h|^{N}}\le \sum_{j=0}^N g(x+jh);
 \end{equation}
 see also Haroske and Triebel \cite{HT1,HT2}.
 We equip ${\mathbb L}_p^N(\mathbb{R}^d)^N$ with the quasi-norm
 $\|f|L_p\|+\inf_g\|g|L_p\|$, where the infimum is taken over
 all nonnegative $g\in L_p$ satisfying \eqref{triebel-pointwise-difference}.

 Triebel \cite[Theorem~(iii), p.\,71]{Tr10} proved that
 ${\mathbb L}_p^N(\mathbb{R}^d)^N=W^N_p$ for $p\in(1,\infty)$ in the sense of
 equivalent norms. He also obtained some embeddings involving Besov
 spaces defined by differences \cite[Theorem~(i), p.\,71]{Tr10}.
 From $W^N_p=F^N_{p,2}$ for $p\in(1,\infty)$, we deduce that
 ${\mathbb L}_p^N(\mathbb{R}^d)^N=F^N_{p,2}$ in this range. For $N=1$, this
 identity extends to $p\in(\frac{d}{d+1},1]$ by
 \cite[(4.1), p.\,79]{Tr10}. Corollary~\ref{pointwise-hardy-sobolev} gives
 the corresponding identity with equivalent quasi-norms for
 $N\in\mathbb{N}\cap[2,\infty)$ and $p\in(\frac{d}{d+N},1]$.

\subsection{Some Comments   to the History of This Subject}
\label{history}

In this subsection, we review selected results on difference
characterizations of Lizorkin--Triebel and Bessel potential spaces,
including results on domains. We generally omit works devoted to
Besov spaces or homogeneous spaces.

We begin with three early articles on one-dimensional periodic functions.
By $\mathbb{T}$ we denote the one-dimensional torus, usually interpreted as the interval $[0,2\pi]$, where $0$ and $2\pi$ are identified.
Let $f \in L_1 (\mathbb{T})$ satisfy  $\int_{0}^{2\pi} f(x)\, dx =0$.
We write $S(f)(x) := \sum_{k \in \mathbb{Z}, ~ k \neq 0} c_k (f)e^{ikx}$
for the Fourier series of $f$
and $c_k (f)$ for its Fourier coefficients. Then
the mapping $f \mapsto f_\alpha $, where
\[
 f_\alpha (x) := \sum_{k \in \mathbb{Z}, ~ k \neq 0} c_k (f) \, (ik)^{-\alpha}\, e^{ikx}\, , \quad x \in \mathbb{R} ,
\]
is investigated. All remaining quotations, beginning with Stein in 1961,  concern the non-periodic case.

\begin{itemize}

\item[{\bf 1944}]
Zygmund \cite{Zy1} settled a conjecture of Marcinkiewicz
\cite{Mar}. He showed that
\[
 \|\, f \, |L_p (\mathbb{T})\|^p \sim \int_0^{2\pi}\left[
 \int_0^{2\pi} \frac{|f_1 (x+h)- 2 f_1 (x) + f_1 (x-h)|^2} {h^{2}} \,\frac{dh}{h}
\right]^{\frac{p}{2}}\, dx
\]
if $p\in(1,\infty)$.
Note that
\[
f_1(x)=\int_0^x f(t)\,dt+C\, , \quad x \in \mathbb{R} .
\]
This should be compared with Theorem \ref{main} in the case $p\in(1,\infty)$, $q=2$, and
$s=1$.

\item[{\bf 1953}]
Hirschman \cite[(1), p.\,531]{Hi} claimed that, for $\alpha\in(0,1)$ and
$p\in(1,\infty)$,
\begin{equation}\label{hirsch}
\|\, f \, |L_p (\mathbb{T})\|^p \sim \int_0^{2\pi}\left[
\int_0^{2\pi} \frac{|f_\alpha (x+h)-f_\alpha (x-h)|^2}{h^{2\alpha}}\, \frac{dh}{h}
\right]^{\frac{p}{2}}\, dx \, .
\end{equation}

\item[{\bf 1958}] Flett pointed out a gap in Hirschman's argument and
established \eqref{hirsch} for $\alpha\in(0,1)$ and
$p\in(\max\{1,\frac{2}{1+2\alpha}\},\infty)$ (see \cite[Theorem 23]{Fl}).

 \item[{\bf 1961}] Stein \cite{St} continued the work of Hirschman \cite{Hi}
 and Flett \cite{Fl}
 but switched to the $d$-dimensional nonperiodic situation.
 We refer to the Introduction for more details.
 Besides the square functions $\mathfrak{D}_s f$ and
$ \mathfrak{D}_s^* f$, Stein also investigated
 \[
 \mathfrak{D}^{(1)}_s f(\cdot):= \left[\int_{\mathbb{R}^d} \frac{|f(\cdot-y)-f(\cdot+y)|^2}{|y|^{d+ 2s}} \,
 dy\right]^{\frac{1}{2}} \in L_p  .
\]
 The results with respect to $\mathfrak{D}^{(1)}_s f$
 are the same as in the case of $\mathfrak{D}_s f$.
Furthermore, Stein \cite{St3} proved the following slightly different characterization;
see also Strichartz \cite{Str}.
Let $s\in(0,2)$ and $p\in(1,\infty)$. Then $f\in H^s_p$ if and only if
$f\in L_p$ and
\[
D^\varepsilon_s f(\cdot) := \int_{|y|>\varepsilon} \frac{f(\cdot+y)-f(\cdot)}{|y|^{d+s}} \, dy
\]
converges in $L_p$ as $\varepsilon \to0^+$ to a limit $D_s f$.
Then the norms $\|\, f\, |H^s_p\|$ and
$\|\, f\, |L_p\| + \|\, D_s f \, |L_p\|$
are equivalent. This result  is a bit surprising because we are working with a first-order difference but it is
valid for $s\in (0,2)$.
Here it is necessary to consider $f(x+y)-f(x)$ instead of $|f(x+y)-f(x)|$.

 \item[{\bf 1967}] The next contribution we would like to mention is the article by Strichartz
 \cite{Str}.  Strichartz showed that the sufficiency part of Theorem \ref{mainmain}
 holds for $N=1$, $p\in(1,\infty)$, and $q=2$, the case of Bessel potential spaces.
 He also studied the following ball means of symmetric first- and
 second-order differences.
 \[
 \mathfrak{S}_s^1 f(x):= \left( \int_0^\infty \left[ \int_{B({\bf 0},1)}|f(x+ry)-f(x-ry)|\, dy \right]^2
 \,\frac{dr}{r^{1+2s}}\right)^{\frac{1}{2}}\, , \quad x \in \mathbb{R}^d ,
 \]
 and
 \[
 \mathfrak{S}_s^2 f(x):= \left( \int_0^\infty \left[ \int_{B({\bf 0},1)}
 |f(x+ry)+f(x-ry)-2 f(x)|\, dy \right]^2 \,\frac{dr}{r^{1+2s}}\right)^{\frac{1}{2}}\, , \quad x \in \mathbb{R}^d .
 \]
 For $p\in(1,\infty)$, $j\in\{1,2\}$, and $s\in(0,j)$,
 Strichartz proved that $f\in F^s_{p,2}=H^s_p$ if and only if
 $f\in L_p$ and $\mathfrak{S}_s^j f\in L_p$. Moreover,
 \[
 \|f|F^s_{p,2}\|
 \sim \|f|L_p\|+\|\mathfrak{S}_s^j f|L_p\|,
 \]
 where the implicit positive constants depend only on $d$, $p$, $s$, and $j$.
 Finally, Strichartz also showed that a Fubini-type characterization holds for Bessel potential spaces.
 Combined with his earlier results, this counterpart of Proposition \ref{Fubini0}
 reduces to Theorem \ref{Fubini1} for $p\in(1,\infty)$, $q=2$, and $s\in(0,N)$.

\item[{\bf 1969a}]
Let $p\in(1,2)$ and  $q=2$.
Fefferman \cite{F1} was dealing with the limiting situation
$s:=d(\frac{1}{p}-\frac{1}{2})\in(0,1)$ in Theorem \ref{main};
see also \cite{F2} and Remark \ref{bem1}(ii) for further details.

\item[{\bf 1969b}]
Wheeden \cite[Theorems~3 and~4]{Wh1} studied Marcinkiewicz-type
integrals with a homogeneous angular factor. We state the
inhomogeneous formulation. Let $d\ge2$, $p\in(1,\infty)$,
$s\in(0,2)$, and $\beta\in(0,\infty)$. For a function $\Omega$,
homogeneous of degree zero, define
\[
 \mathcal M_{s,\beta,\Omega}f(x)
 :=\left(\int_0^\infty\left|
 \frac1{t^{s+\beta}}\int_{0<|h|<t}
 \frac{[f(x-h)-f(x)]\, \Omega(h)}{|h|^{d-\beta}}\,dh
 \right|^2\,\frac{dt}{t}\right)^{\frac{1}{2}},\quad \forall\,x\in\mathbb{R}^d.
\]
If $\Omega\in L_1(S^{d-1})$ and, when $s\in[1,2)$,
\[
 \int_{S^{d-1}}z_j\Omega(z)\,d\sigma(z)=0,
 \quad j\in\{1,\ldots,d\},
\]
then
$\|\mathcal M_{s,\beta,\Omega}f|L_p\|\lesssim\|f|F^s_{p,2}\|$.
Conversely, let $\{\Omega_j\}_j$ be an orthonormal basis of the
spherical harmonics of degree $m\in\mathbb{N}_0$ with $m\ge 2$. If
$s\in[1,2)$ their homogeneous degree-zero extensions satisfy
\[
 \|f|F^s_{p,2}\|\lesssim\|f|L_p\|
             +\sum_j \|\mathcal M_{s,\beta,\Omega_j}f|L_p\|
\]
for any $f\in L_p$ for which the right-hand side is finite.

In some sense this is an extension of the work of Stein \cite{St,St3}; see the comments in item 1961 above.
Using $f(x+h)-f(x)$ in place of $|f(x+h)-f(x)|$
extends the admissible range of $s$ from $(0,1)$
to $(0,2)$.

\item[{\bf 1972}] Also Lizorkin \cite{Li} concentrated on characterizations of Bessel potential spaces.
One of his results is the following \cite[Theorem 6]{Li}.
We shall use the notation from Subsection \ref{Fub}, in particular,
\[
  F_{j,x^j}(t):= f(x_1, \ldots \, , x_{j-1},t\, , x_{j+1}, \ldots \, x_d)\, ,
  \quad t \in \mathbb{R}\ \text{and}\ j\in\{1,\ldots,d\} .
\]
By $F_{j,x^j}^{(\ell)}(t)$ we denote $ \frac{\partial^\ell f}{\partial x_j^\ell}
(x_1, \ldots \, , x_{j-1},t\, , x_{j+1}, \ldots \, x_d)$
for any $\ell\in\mathbb{N}_0$.
\\
Let $p\in(1,\infty)$ and $s\in(0,\infty)$.
Then $f\in F^s_{p,2}$ if and only if
$f\in L_p$ and, for any $j\in\{1,\ldots,d\}$,
\begin{align*}
 \left\|\left[\int_0^\infty
 \left|\int_t^{2t}\frac{\Delta_h^2F^{(s^+)}_{j,x^j}(x_j)}{h^{s^-}}
 \,\frac{dh}{h}\right|^2\,\frac{dt}{t}\right]^{\frac12}
 \middle|L_p\right\|<\infty.
\end{align*}
Furthermore, $ \|f|F^s_{p,2} \|$ and
\begin{align}
\|f\|^* :=\,&\|f| L_p\|+ \sum_{j=1}^d
\left\|\left[\int_0^\infty \left| \int_{t}^{2t}
\frac{\Delta^2_h F^{(s^+)}_{j,x^j} (x_j)}{h^{s^-}}
\, \frac{dh}{h}\right|^2 \,\frac{dt}{t}
 \right]^{\frac{1}{2}}\, \middle|L_p\right\|
\label{lizorkin}
\end{align}
are equivalent on $F^s_{p,2}$, where
$s^+\in\mathbb{N}_0$ and $s^-\in(0,1]$ are determined by $s=s^++s^-$.
This norm is related to the slice norm in Theorem \ref{Fubini1}:
\begin{align*}
 \|f\|^{**}:=\,&\|f|L_p\|\\
 &+ \sum_{j=1}^d\left[\int_{\mathbb{R}^{d-1}}\int_{\mathbb{R}}
 \left\{\int_0^\infty \frac1{t^{2s}}
 \left[\frac{1}{t}\int_{-t}^t
 |\Delta_h^NF_{j,x^j}(x_j)|\,dh\right]^2\,\frac{dt}{t}
 \right\}^{\frac{p}{2}}\,dx_j\,dx^j\right]^{\frac{1}{p}}.
\end{align*}
In the case $s\in(0,1]$, i.e., $s=s^-$ and $s^+ =0$,  and $N=2$ we observe immediately that
$\|\, f\, \|^* \lesssim \|\, f\, \|^{**}$ holds.
The reverse inequality seems to be less trivial.\\
It is interesting to note that \cite{Li} was one of  the first articles where Lizorkin--Triebel spaces
were considered.
As a definition Lizorkin used the norm $\|\, f\, \|^*$ with $2$ replaced by
$\theta \in [1,\infty)$.
Triebel's first articles \cite{Tr73a}, \cite{Tr73b}
on the spaces $F^s_{p,q}$ appeared shortly later in 1973.
But there he was not considering characterizations by differences.
\\
Let us mention that in \cite[Theorem 3]{Li} Lizorkin gave a further characterization by differences,
closer to our  main topic.
However, it seems that this assertion is not true in the generality as stated there.
We know a counterexample in a very special situation.

\item[{\bf 1977}] In this year Kalyabin \cite{Ka1}--\cite{Ka2} began to prove characterizations of
Lizorkin--Triebel spaces in the case where $p,q\in(1,\infty)$ and $s\in(0,\infty)$ by ball means in the Fubini-type form.

\item[{\bf 1980}] Triebel \cite{Tr80} published his first article dealing with the characterization of
Lizorkin--Triebel spaces by differences.
There the sufficiency part of Theorem \ref{mainmain} under the additional restriction $q\in(0,\infty)$
can be found as well as
the sufficiency part of Theorem \ref{main} (under the more restrictive conditions
$q\in[1,\infty]$ and $s\in(\frac{d}{\min\{p,q\}},\infty)$). His monograph
\cite[Subsections~2.5.9--2.5.11 and~2.5.13]{Tr83} treats characterizations by differences.
Theorem \ref{main} (sufficiency part, $s\in(\frac{d}{\min\{p,q\}},\infty)$)
and Theorem \ref{maininfty} (sufficiency part) are  covered by \cite[Theorem 2.5.10]{Tr83}.
Theorem \ref{mainmain} (sufficiency part, $q\in(0,\infty)$) is covered by \cite[Corollary 2.5.11]{Tr83}.
Triebel suggested also considering the following  modification of ball means; compare with \eqref{lizorkin}.
Instead of
\[
 \left(
  \int_{0}^\infty \frac1{t^{sq}} \left[\frac1{t^{d}} \int_{B({\bf 0},t)}
|\Delta_h^N f(x)| \,dh\right]^q \,\frac{dt}{t}\right)^{\frac{1}{q}}
 \]
 he suggested to use spherical shell means given by
\[
 \left(
  \int_{0}^\infty \frac1{t^{sq}} \left[\frac1{t^{d}} \int_{\frac{t}{2}<|h|<t}
|\Delta_h^N f(x)| \,dh\right]^q \,\frac{dt}{t}\right)^{\frac{1}{q}}\, , \quad x \in \mathbb{R}^d .
 \]
For $q\in(0,\infty)$ he showed that the sufficiency assertion
in Theorem \ref{mainmain} remains valid for these means.
Finally, under a rather technical condition on $s$, Theorem \ref{Fubini1} can be found there;
see \cite[Theorem 2.5.13]{Tr83}.
More precisely, Triebel stated and partly proved a slightly weaker assertion
in these contributions, establishing the equivalence of quasi-norms on $F^s_{p,q}$.
Furthermore, \cite[Subsection 2.5.9]{Tr83}
contains several further modified characterizations by differences.

\item[{\bf 1985}] Kalyabin \cite{Ka2} investigated characterizations by ball means of differences
for Lizorkin--Triebel spaces in the case $p,q\in(1,\infty)$ on Lipschitz domains.

\item[{\bf 1989}] Seeger \cite{See} seems to be the first who considered general $u$-means of differences.
Let $u\in(0,\infty]$.
Then we write
\[
  d_{t,u}^N f(x):= \left[\frac{1}{|B({\bf 0},t)|}\,  \int_{B({\bf 0},t)} |\Delta_h^N f(x)|^u \,
  {dh} \right]^{\frac{1}{u}}\, ,
  \quad x \in \mathbb{R}^d\ \text{and}\ t\in(0,\infty)   ;
\]
see Definition \ref{ypsilon}.
For $u\in[1,\infty]$
Seeger established equivalence of quasi-norms under the optimal restrictions, i.e.,
the sufficiency parts of Theorems \ref{mainmain} and \ref{maininfty} are covered.
Since Theorem \ref{main} can be seen as  a consequence of the case $u=q$ also
the sufficiency part of the Stein-type characterization can be found there under the restriction
$q\in[1,\infty]$.
In addition let us mention that Seeger considered this problem also for $(\varepsilon, \delta)$ domains,
but restricted to $p\in(1,\infty)$ and $q\in(1,\infty]$.

\item[{\bf 1992}] In his book \cite{Tr92}  Triebel studied again characterizations by differences.
In \cite[Corollary 2.6.2/1]{Tr92} he improved his own result from \cite[Theorem~2.5.10]{Tr83}
on Stein-type characterizations. Again under the restriction $s\in(\frac{d}{\min\{p,q\}},N)$
he showed the coincidence of $X^{s,N}_{p,q}$ and $F^s_{p,q}$.
In \cite[Theorem 3.5.3]{Tr92} he studied characterizations in terms of general $u$-means,
allowing also  values of $u\in(0,1)$.
Special cases are the identities $F^s_{p,q}= Y^{s,N,1}_{p,q}$ and
 $F^s_{p,q}= Z^{s,N,1}_{p,q}$ provided that $s\in(\frac{d}{\min\{p,q\}},N)$.
In addition, he studied $u$-means of differences for
Lizorkin--Triebel spaces $F^s_{p,q}(\Omega)$ on bounded
$C^\infty$ domains $\Omega$.
 In particular, the counterparts of  Theorems  \ref{mainmain} and \ref{maininfty} (sufficiency)
 can be found in \cite[Theorem~5.2.2]{Tr92}.

\item[{\bf 1996}] In the new edition \cite{BIN96}
of the monograph \cite{BIN78} by Besov, Il'in, and Nikol'skij
there is a completely new paragraph on Lizorkin--Triebel spaces in the case $p,q\in(1,\infty)$.
Among other topics, ball mean characterizations in the  Fubini form are investigated.
These characterizations are also studied on domains satisfying
a flexible horn condition. Here also Stein-type characterizations are investigated.

\item[{\bf 2003}]  Dispa \cite{Di} characterized the spaces $F^s_{p,p} (\Omega)$
in terms of differences. Here  $\Omega$ is a bounded  Lipschitz domain.

\item[{\bf 2006}]   Christ and  Seeger \cite{CS1} have been the first who found
that the fine index $q$ plays a more important role than probably expected.
They proved that, when $q<p$, the additional condition $s\in(\frac{d}{q},\infty)$ is
necessary for characterizations
by pointwise moduli of smoothness (see \cite[Theorem~1.3]{CS1}).

\item[{\bf 2006}] Also in his third volume on function spaces \cite{Tr06} Triebel has considered
characterizations by differences.
In \cite[Remark 9.15]{Tr06} he comments on necessary conditions in connection with the characterization by
ball means relying on the results of Christ and Seeger \cite{CS1}.
As a conclusion he stated that
$s= \sigma_{p,q} = d \max\{0, \frac{1}{p} - 1, \frac{1}{q} -1\}$ is the critical line for such
characterizations. He did not consider the critical line itself.
Again  Triebel considered also $u$-means of differences in the case $u\in[1,\infty]$ for Lizorkin--Triebel spaces
$F^s_{p,q}(\Omega)$ on domains. This time  he worked with bounded Lipschitz domains.
The counterparts of  Theorems  \ref{mainmain} and \ref{maininfty} (sufficiency)
can be found in \cite[Theorem~1.118]{Tr06}.

\item[{\bf 2007}]  Hedberg and Netrusov  developed in  \cite{HN} a general theory of
Besov--Lizorkin--Triebel-type spaces. Within this approach, in \cite[Theorem 1.1.14]{HN}, they established  a
rather general characterization of Netrusov classes (see Definition
\ref{def-ne} in Section \ref{Yura} below) in terms of general $u$-means of differences.
A part of this theorem plays a major role in this article;
see Proposition \ref{netrusov} below.

\item[{\bf 2009}]
Schneider and Vyb\'iral \cite[Corollary~3.11]{SV} showed that
the characterization by $p$-means of differences fails at
$s=\sigma_p$ for $p\in(0,1)$ and $q\in(0,\infty]$.
In Subsection \ref{schvy}, we treat $s=\sigma_p$ for general
$u$-means of differences.

\item[{\bf 2012a}]  Besov \cite{Be} studied the possibility to characterize Besov spaces with smoothness
zero by differences.
Among other things, he investigated families of oscillating indicator functions which will play a role also in this
article; see  Subsection \ref{indicator}.

\item[{\bf 2012b}] Alabern, Mateu, and Verdera \cite{AMV}
discussed a further characterization of Bessel potential spaces.
For $s\in(0,2)$ and $f\in L_1^{\mathrm{loc}}$,
they introduced the following square function: for $x\in\mathbb{R}^d$,
\[
 {S}_s f(x):= \left[ \int_0^\infty \frac1{t^{2s}} \left| \frac{1}{|B(x,t)|}\int_{B(x,t)} f(y)-f(x)\,
 dy \right|^2 \,\frac{dt}{t}\right]^{\frac{1}{2}}.
 \]
 As in items 1961 by Stein, 1969 by Wheeden, and 1972 by Lizorkin these authors
 skipped the absolute value.
 Under the restrictions $p\in(1,\infty)$ and $s\in(0,2)$ they have proved
 the following.
 A function $f\in L_p$ belongs to $H^s_p$ if and only if
 $S_s(f) \in L_p$.
 \\
 Let us compare this with the ball mean characterization of the Bessel potential spaces. The essential part of
 the norm of $Y^{s,1}_{p,2}$  is given by
\[
\left\| \left\{\int_{0}^\infty \frac1{t^{2s}} \left[\frac1{t^{d}} \int_{B(\cdot,t)}
|f(y) - f(\cdot)| \,dy\right]^2 \,\frac{dt}{t} \right\}^{\frac{1}{2}} \middle| L_p \right\|   .
\]
Apart from the normalization factor $|B({\bf 0},1)|$,
the main difference is that $S_s f(x)$ uses $f(y)-f(x)$
instead of $|f(y)-f(x)|$ inside the ball integral.
Theorem \ref{mainmain} says that the ball means characterize
$H^s_p= F^s_{p,2}$ if and only if $s\in(0,1)$.
Deleting the absolute value leads to the surprising extension of the admissible range for $s$ from $(0,1)$
to $(0,2)$. This different behaviour  has a simple explanation.
Wheeden \cite{Wh1,Wh2} and, independently, Alabern, Mateu, and Verdera
\cite{AMV} observed the following cancellation.
For $f\in C^2$ and any compact subset $K\subset\mathbb{R}^d$, there
is a positive constant $c$, independent of $x\in K$ and $t\in(0,1]$, such that
\[
\left|\frac{1}{|B(x,t)|}\, \int_{B(x,t)} [f(y)-f(x)]\, dy\right| \le c\,t^2\, , \quad x\in K ,
\]
which follows from the Taylor expansion  of $f$ of order $2$
\begin{equation}\label{taylor}
 f(y) = f(x) + \nabla f (x)\, \cdot \, (y-x) + O(|x-y|^2) .
\end{equation}
Taking absolute values of $f(y)-f(x)$ destroys the symmetry of
$\nabla f \, \cdot \, (x-y)$ which means
\[
\int_{B(x,t)} \, \nabla f (x) \, \cdot \, (x-y)\, dy = 0 \quad \mbox{for any}\ x \in \mathbb{R}^d \ \mbox{and
any}\ t\in(0,\infty)   ,
\]
whereas
\[
\int_{B(x,t)} |\nabla f(x)\cdot(y-x)|\,dy
\sim |\nabla f(x)|t^{d+1}.
\]
From \eqref{taylor} and this estimate, it follows that the ball mean
of $|f(y)-f(x)|$ is of order $t$ as $t\to0^+$ at any point $x$ with
$\nabla f(x)\ne{\bf 0}$.
The authors of \cite{AMV} discussed interesting extensions to higher-order Bessel potential spaces as well.
For a locally integrable function $g$ and a ball $B$ we write
$g_B := \frac{1}{|B|} \int_B g(y)\, dy$.
With
\begin{align}\label{glatt1}
 S_2(f,g)(x):=\left[\int_0^\infty \frac{1}{t^{4}}
 \left|\frac{1}{|B(x,t)|}\int_{B(x,t)}
 \left[f(y)-f(x)-g_{B(x,t)}|y-x|^2\right]\,dy\right|^2
 \,\frac{dt}{t}\right]^{\frac12}
\end{align}
and
\begin{align*}
 S_s(f,g)(x):=\left[\int_0^\infty \frac{1}{t^{2s}}
 \left|\frac{1}{|B(x,t)|}\int_{B(x,t)}
 \left[f(y)-f(x)-g(x)|y-x|^2\right]\,dy\right|^2
 \,\frac{dt}{t}\right]^{\frac12},
\end{align*}
where $x\in\mathbb{R}^d$,
they showed that the following characterizations hold.
\begin{enumerate}
\item Let $p\in(1,\infty)$. Then $f\in W^2_p $ if and only if
$f\in L_p$ and there exists a function $g \in L_p$ such that
$S_2 (f,g) \in L_p$.
If $f \in W^2_p$ then one can take $g:= \frac{\Delta f}{2d}$, and if
$g\in L_p$ and $S_2(f,g)\in L_p$, then necessarily $g=\frac{\Delta f}{2d}$ almost everywhere.
Here $\Delta$ stands for the Laplace operator.
\item Let $p\in(1,\infty)$ and $s\in(2,4)$. Then $f\in H^s_p $ if and only if
$f\in L_p$ and there exists a function $g \in L_p$ such that
$S_s (f,g) \in L_p$.
If $f \in H^s_p$ then one can take $g:= \frac{\Delta f}{2d}$, and if
$g\in L_p$ and $S_s(f,g)\in L_p$, then necessarily $g=\frac{\Delta f}{2d}$ almost everywhere.
\\
The variants for $s\in(4,\infty)$ are technically more involved, we skip details and refer to \cite{AMV}.
\end{enumerate}
\item[{\bf 2013}] Yang, Yuan, and Zhou \cite{YYZ} extended the results of
 Alabern, Mateu, and Verdera \cite{AMV} to the inhomogeneous and homogeneous
 Lizorkin--Triebel spaces.
 Therefore, they introduced a discrete square function as
 follows: for $x \in \mathbb{R}^d$,
\[
 {S}_{s,q} (f)(x):= \left[ \sum_{k=-\infty}^\infty 2^{ksq} \,
 \left| \frac{1}{|B(x,2^{-k})|}\, \int_{B(x,2^{-k})} f(y)-f(x) \, dy \right|^q\right]^{\frac{1}{q}}
 \]
(with the usual modification made if $q= \infty$).
Under the restrictions $p\in(1,\infty)$ , $q\in(1,\infty]$, and $s\in(0,2) $ they proved
that $f \in F^s_{p,q}$ if and only if $f\in L_p$ and $S_{s,q}(f) \in L_p$.
Extensions to higher-order
Lizorkin--Triebel spaces are discussed as well.
Also characterizations of $F^s_{\infty,q}$ are considered.

\item[{\bf 2015a}]
We may rewrite
\[
\frac{1}{|B(x,t)|}\, \int_{B(x,t)} f(y)-f(x)\, dy =
f_{B(x,t)} - f(x) = \frac{1}{2} \, \frac{1}{|B({\bf 0},1)|}\, \int_{B({\bf 0},1)}
\widetilde{\Delta}^2_{ty}f(x)\, dy  ,
\]
where $\widetilde{\Delta}^2_{h}f$ is a symmetric difference operator defined
as
\[
 \widetilde{\Delta}^1_{h}f(x):= f\left(x+\frac{h}{2}\right)-f\left(x-\frac{h}{2}\right)
 \ \mbox{and}\ \widetilde{\Delta}^{N+1}_{h}f:= \widetilde{\Delta}^1_{h} (\widetilde{\Delta}^N_{h}f) ,
\]
$N\in\mathbb{N}$ and $x,h\in\mathbb{R}^d$; see \cite{DGYY1}.
Higher-order average operators $B_{\ell,t}$ are defined
by $B_{1,t} f(x):= f_{B(x,t)}$ and
\[
 B_{\ell,t} f (x) := -\frac{2}{\binom {2\ell}{\ell}} \, \sum_{j=1}^\ell
 (-1)^j \binom{2\ell}{\ell-j}\, B_{1,jt} f(x), \quad x\in\mathbb{R}^d,\ t\in(0,\infty),\ \text{and}\ \ell\in\mathbb{N} .
\]
Then the following identity takes place:
\[
f(x) - B_{\ell,t} f(x) = \frac{(-1)^\ell}{\binom{2\ell}{\ell}} \, \frac{1}{|B({\bf 0},1)|}\,
\int_{B({\bf 0},1)}
\widetilde{\Delta}^{2\ell}_{ty}f(x)\, dy, \quad x \in \mathbb{R}^d,
~ \ell \in \mathbb{N},~t\in(0,\infty)  .
\]
In   Dai, Gogatishvili, Yang, and Yuan \cite{DGYY1,DGYY2}
the authors show how to characterize Sobolev and Lizorkin--Triebel
spaces in terms of related square functions.

\item[{\bf 2015b}]
He, Yang, and Yuan \cite{HDW} and  Yang, Yuan, and Zhou \cite{YYZ}
studied the square function
\[
 \left[ \int_0^\infty \, \left| \,
 \frac{f_{B(x,t)}-f(x)}{t^2}- g_{B(x,t)}\, \right|^2 \,\frac{dt}{t}\right]^{\frac{1}{2}}\, ,
 \quad x \in \mathbb{R}^d,
\]
instead of $S_2 (f,g)$; see \eqref{glatt1}.

\item[{\bf 2017}] Prats and Saksman \cite[Theorem~1.3]{PS} proved a
first-order Stein-type characterization of $F^s_{p,q}(\Omega)$ on bounded
uniform domains $\Omega$ for $p,q\in(1,\infty)$ and
$s\in(\max\{0,d(\frac{1}{p}-\frac{1}{q})\},1)$.
For the corresponding characterization on $\mathbb{R}^d$, they showed that
$s\in(d(\frac{1}{p}-\frac{1}{q}),\infty)$ is necessary; see \cite[Remark~3.8]{PS}.
We extend this argument to general $u$-means in Subsection~\ref{prats}.

\end{itemize}

\section{Definition and Basic Properties of Lizorkin--Triebel Classes}
\label{Section3}

In this section, we recall the definition and basic properties of
Lizorkin--Triebel classes.
Nowadays there are many equivalent characterizations of Lizorkin--Triebel spaces
available, for example  characterizations in Fourier-analytic terms,
characterizations by differences, characterizations by atoms and molecules,
characterizations by wavelets, the $\varphi$-transform, and many more.
Some of them are not valid for the maximal range of the parameters $p,q$, and $s$,
given by $p,q\in(0,\infty]$ and $s\in \mathbb{R}$.

For us, the authors, the Fourier-analytic way is in the centre. It builds a bridge between several of the
other characterizations.
Only these spaces, originating from the Fourier-analytic definition, we shall call
Lizorkin--Triebel spaces.

Let $\varphi_0 \in C_0^{\infty}$ be a nonnegative function such that
 $\varphi_0(x) = 1$ if $|x|\leq 1$ and $ \varphi_0 (x) =0$ if $|x|\geq\frac{3}{2}$.
For $k\in \mathbb{N}$ we define
\begin{equation}\label{varphi1}
\varphi_k(x) := \varphi_0\left(2^{-k}x\right)-\varphi_0\left(2^{-k+1}x\right) ,\quad\ x \in \mathbb{R}^d .
\end{equation}
Because of
\[
 \sum_{k=0}^\infty \varphi_k(x) = 1\, , \quad x\in \mathbb{R}^d
\]
and
\[
 {\mathrm{supp}\,} \varphi_k \subset \left\{x\in \mathbb{R}^d: \: 2^{k-1}\le |x|\le 3 \cdot 2^{k-1}\right\}\, , \quad k \in \mathbb{N} ,
\]
we  call the system $\{\varphi_k\}_{k\in \mathbb{N}_0 }$ a \emph{smooth  dyadic resolution of unity} on $\mathbb{R}^d$.
Clearly, by the Paley--Wiener--Schwarz theorem,
$\mathcal{F}^{-1}[\varphi_{k}\, \mathcal{F} f]$, $k \in \mathbb{N}_0$,
is a smooth function for any $f\in \mathcal{S}'$.

\begin{definition}\label{def-lt}
Let $\{\varphi_k\}_{k\in \mathbb{N}_0 }$ be the above system.
Let $p\in(0,\infty)$, $q\in(0,\infty]$,  and $s \in \mathbb{R}$.  Then  $ F^{s}_{p,q}$ is the
         collection of all tempered distributions $f \in \mathcal{S}'$
         such that
\begin{align*}
          \|\, f \, |F^s_{p,q}\|_{\varphi_0} :=
         \left\| \left(\sum\limits_{k=0}^{\infty} 2^{k s q}\,
         \left| \mathcal{F}^{-1}[\varphi_{k}  \mathcal{F} f]\right|^q \right)^{\frac{1}{q}} \,
          \middle|L_p\right\|,
\end{align*}
with the usual modification made if $q= \infty$, is finite.
\end{definition}

\begin{remark}
\begin{enumerate}
\item Lizorkin--Triebel spaces are quasi-Banach spaces independent of the generator $\varphi_0 $
(in the sense of equivalent quasi-norms); see \cite[2.3.2]{Tr83}.
Therefore, we will write $\|\, f \, |F^s_{p,q}\|$ instead of
$\|\, f \, |F^s_{p,q}\|_{\varphi_0}$.
Here in this article we do not distinguish spaces which coincide as sets
but differ by  equivalent quasi-norms.
General references for Lizorkin-Triebel spaces are Triebel's books \cite{Tr83,Tr92,Tr06}, the book by
Besov, Il'in, and Nikol'skij \cite{BIN96} and the article of Frazier and Jawerth \cite{FJ}.
\item We do not consider the classes $F^s_{\infty,q}$ in this article.
This interesting case requires further investigations. For at least some descriptions in terms of differences
we refer to  Strichartz \cite{Str2} and
Yuan, Sickel, and Yang
\cite[4.3.4]{ysy}.
Concerning the general theory of these classes we refer to Frazier and Jawerth \cite{FJ},
Yuan, Sickel, and Yang \cite{ysy}, and the recent book of Triebel \cite{Tr19}.
\end{enumerate}
\end{remark}

\begin{definition}
 Let $p\in(1,\infty)$ and $s\in \mathbb{R}$.
Then the \emph{Bessel potential space   $ H^{s}_{p}$} is the
collection of all tempered distributions $f \in \mathcal{S}'$
such that
\[
\|\, f \, |H^s_{p}\| :=
\left\| \, \mathcal{F}^{-1}[ (1+|\xi|^2)^{\frac{s}{2}} \mathcal{F} f (\xi)] \middle|L_p\right\|
<\infty .
\]
\end{definition}

For the following identification of Bessel potential spaces as special
Lizorkin--Triebel spaces, we refer to \cite[2.5.6]{Tr83} and the references therein.

\begin{lemma}\label{bessel}
Let $p\in(1,\infty)$, $s\in \mathbb{R}$, and $N \in \mathbb{N}_0$.
Then the following statements hold.
\begin{enumerate}
\item
$H^s_p = F^s_{p,2}$ with the equivalent norms.
\item
$W^N_p = H^N_p = F^N_{p,2}$ with the equivalent norms.
\end{enumerate}
\end{lemma}

Several well-known embeddings will be needed later on.
For $p\in(0,\infty)$ and $q\in(0,\infty]$,
we denote by $L_{p,q}$ the Lorentz space.

\begin{lemma}\label{emb1}
Let $p\in(0,\infty)$ and $q\in(0,\infty]$.
\begin{enumerate}
\item If $p\in(0,1)$, then
$F^{\sigma_p}_{p,q}$ is continuously embedded into $ L_{1,p}$.
\item If $p\in(0,1)$  and  $s\in[\sigma_p,\infty)$, then
$F^s_{p,q}$ is continuously embedded into $L_{1} \cap L_p$.
\item If $p\in[1,\infty)$ and  $s\in(0,\infty)$, then
$F^s_{p,q}$ is continuously embedded into $ L_p$.
\item If  $p\in[1,\infty)$ and  $q\in(0,2]$, then
$F^0_{p,q}$ is continuously embedded into $L_p$.
\item If  $p\in[1,\infty)$ and  $q\in(2,\infty]$, then
$F^0_{p,q}$  contains singular distributions.
\item Let $s\in\mathbb{R}$. Then the following two assertions are equivalent.
\begin{enumerate}[label=(\alph*)]
\item $F^s_{p,q}\subset L_1^{\mathrm{loc}}$;
\item $F^s_{p,q}\subset L_{\max\{1,p\}}$.
\end{enumerate}
\end{enumerate}
\end{lemma}

\begin{proof}
Part (i) has been proved by   Vyb\'iral \cite{Vy2}.
Concerning (ii) we only consider the limiting situation $s= \sigma_p$.
Let $f\in F^{\sigma_p}_{p,q}$.
By (i), the embedding $L_{1,p}\hookrightarrow L_1$, and
\cite[Lemma~3.20]{JS08}, we obtain
\begin{equation}\label{w007}
\left\| \, f  - \sum_{j=0}^M \mathcal{F}^{-1} [\varphi_j \mathcal{F} f] \, \middle|L_1\right\| \lesssim \left\|\,
\left(\sum_{j=M+1}^\infty 2^{j\sigma_p q} |\mathcal{F}^{-1} [\varphi_j \mathcal{F} f]|^q
\right)^{\frac{1}{q}}\,\middle|L_p\right\|<\infty,
\end{equation}
where the implicit positive constant is independent of $M$ and the usual
modification is made when $q=\infty$. Let $q\in(0,\infty)$.
From \eqref{w007}, we infer that
\[
\left(\sum_{j=M+1}^\infty 2^{j\sigma_p q} |\mathcal{F}^{-1} [\varphi_j \mathcal{F} f]|^q
\right)^{\frac{1}{q}}< \infty \quad \mbox{a.e.}
\]
This implies
\[
\lim_{M \to \infty} \left(\sum_{j=M+1}^\infty 2^{j\sigma_p q} |\mathcal{F}^{-1} [\varphi_j \mathcal{F} f]|^q
\right)^{\frac{1}{q}}=0 \quad \mbox{a.e.}
\]
Observe that the $p$-th powers of these tails are bounded above, independently of $M$, by
\[
\left(\sum_{j=0}^\infty 2^{j\sigma_p q} |\mathcal{F}^{-1} [\varphi_j \mathcal{F} f]|^q
\right)^{\frac{p}{q}}.
\]
The integrability of this majorant follows from $f\in F^{\sigma_p}_{p,q}$;
together with the almost everywhere convergence above, the dominated convergence theorem yields
\[
\lim_{M\to \infty}\,
 \left\|\, \left(\sum_{j=M+1}^\infty 2^{j\sigma_p q} |\mathcal{F}^{-1} [\varphi_j \mathcal{F} f]|^q
\right)^{\frac{1}{q}}\,\middle|L_p\right\|=0\,
\]
and therefore, by using \eqref{w007},
\begin{equation}\label{L1}
\lim_{M\to \infty}\left\| \, f  - \sum_{j=0}^M \mathcal{F}^{-1} [\varphi_j \mathcal{F} f] \, \middle|L_1\right\|=0 .
\end{equation}
If $q=\infty$, choose $t\in(p,1)$. Using the embedding
$F^{\sigma_p}_{p,\infty}\hookrightarrow F^{\sigma_t}_{t,1}$ in
\cite[2.7.1]{Tr83} and the finite-$q$ case, we conclude that \eqref{L1} also holds.
From \eqref{L1}, we deduce that there exists a subsequence of the partial sums
such that
\[
 \lim_{\ell\to\infty}\sum_{j=0}^{M_\ell}\mathcal{F}^{-1}[\varphi_j\mathcal{F} f](x)=f(x)
 \quad \text{for almost any } x\in\mathbb{R}^d.
\]
Applying the triangle inequality with exponent $p$ in $L_p$
and summing a geometric series, we find that, for any $L,M\in\mathbb{N}_0$ with $L\le M$,
\begin{align}
 \left\|\sum_{j=L}^M|\mathcal{F}^{-1}[\varphi_j\mathcal{F} f]|\middle|L_p\right\|^p
 &\le \sum_{k=L}^M 2^{-k\sigma_p p}
 \left\|\sup_{j\in\mathbb{N}_0}2^{j\sigma_p}|\mathcal{F}^{-1}[\varphi_j\mathcal{F} f]|
 \middle|L_p\right\|^p
 \nonumber\\
 &\lesssim 2^{-L\sigma_p p}\|f|F^{\sigma_p}_{p,\infty}\|^p,
 \label{Lp}
\end{align}
where the implicit positive constant is independent of $L$, $M$, and $f$.
From Fatou's lemma and \eqref{Lp} with $L=0$, it follows that
\begin{align*}
 \|f|L_p\|^p
 &\le \liminf_{\ell\to\infty}
 \left\|\sum_{j=0}^{M_\ell}\mathcal{F}^{-1}[\varphi_j\mathcal{F} f]\middle|L_p\right\|^p\\
 &\lesssim \|f|F^{\sigma_p}_{p,\infty}\|^p
 \le \|f|F^{\sigma_p}_{p,q}\|^p.
\end{align*}
Together with (i) and $L_{1,p}\hookrightarrow L_1$, this shows that (ii) holds.

Parts (iii)--(v) can be found in Sickel and Triebel \cite{sitr},
and (vi) follows from \cite[Corollary~3.3.1(i)]{sitr}.
This completes the proof of Lemma \ref{emb1}.
\end{proof}

\begin{remark}
The embeddings described in Lemma \ref{emb1} have a certain history.
We would like to mention at least Jawerth \cite{Ja77}, Triebel \cite[2.7.1]{Tr83}, Franke \cite{Fr},
Sickel and Triebel \cite{sitr}, and Vyb\'iral \cite{Vy2}.
For the general embedding relations with respect to Lorentz  spaces we refer
to Seeger and Trebels \cite{SeTr}.
\end{remark}

\begin{lemma}\label{emb3}
Let $p\in(0,\infty)$ and  $q\in(0,\infty]$. Further we suppose either $s\in[d(\frac{1}{p}-1),\infty)$
if $p\in(0,1)$ or $s\in(0,\infty)$ if $p\in[1,\infty)$.
\begin{enumerate}
\item Let $s\in(-\infty,\frac{d}{p})$ and $\frac{1}{u} := \frac{1}{d} (\frac{d}{p} - s)$.
Then $F^s_{p,q} \hookrightarrow L_r$ holds if  $r\in[p,u]$.
\item Let $s=\frac{d}{p}$ and $ p\in(1,\infty) $.
Then $F^s_{p,q} \hookrightarrow L_r$ holds if  $r\in[p,\infty)$.
\item Let $s=\frac{d}{p}$ and $p\in(0,1]$.
Then $F^s_{p,q} \hookrightarrow L_r$ holds if  $r\in[p,\infty]$.
\item Let $s\in(\frac{d}{p},\infty)$.
Then $F^s_{p,q} \hookrightarrow L_r$ holds if  $r\in[p,\infty]$.
\end{enumerate}
\end{lemma}

\begin{proof}
Under the assumptions of the
present lemma, both (ii) and (iii) of
Lemma \ref{emb1} give $F^s_{p,q}\hookrightarrow L_p$.

For (i), the assumptions imply $u\in[1,\infty)$ and $p<u$.
Since $s-\frac{d}{p}=-\frac{d}{u}$, the Sobolev embedding theorem yields
\[
F^s_{p,q}\hookrightarrow F^0_{u,2}\hookrightarrow L_u;
\]
see \cite[Theorem~2.7.1(ii)]{Tr83} and \cite[Theorem~3.1]{GK20} for the first embedding.
For the second, $F^0_{u,2}=L_u$ when $u\in(1,\infty)$,
whereas $F^0_{1,2}=h^1\hookrightarrow L_1$;
see \cite[Sections~2.5.6, 2.5.8]{Tr83}.
Interpolation with the $L_p$ estimate, by H\"older's inequality,
gives the conclusion for $r\in[p,u]$.

For (ii), let $r\in(p,\infty)$. By decreasing the smoothness index
and applying the same Sobolev embedding theorem, we obtain
\[
F^{\frac{d}{p}}_{p,q}
\hookrightarrow F^{\frac{d}{p}-\frac{d}{r}}_{p,q}
\hookrightarrow F^0_{r,2}=L_r.
\]
The case $r=p$ follows from the initial $L_p$ estimate.

In (iii) and (iv), the embedding $F^s_{p,q}\hookrightarrow L_\infty$
follows from \cite[Theorem~3.3.1(i)]{sitr}.
Interpolation with the $L_p$ estimate gives the conclusion for
$r\in[p,\infty]$.
This completes the proof of Lemma \ref{emb3}.
\end{proof}

Let $\psi$ be a nonnegative function in $C_0^{\infty}$ having the following additional property:
there exist positive constants $A,B$  such that
\[
A \le \sum_{\mu \in \mathbb{Z}^d} \, \psi(x-\mu) \le B \quad \mbox{for any}\ x\in \mathbb{R}^d.
\]
We shall use the notation $\psi_{\mu}(x):=\psi(x-\mu)$
for $\mu\in\mathbb{Z}^d$ and $x\in\mathbb{R}^d$.

\begin{definition}
Let $p\in(0,\infty)$, $q\in(0,\infty]$, and $s \in \mathbb{R}$.
Then $F^{s,\ell oc}_{p,q}$ denotes the collection of all $g \in \mathcal{S}'$ such that
$ \varphi   \cdot  g \, \in F^s_{p,q}$ for any $\varphi \in C_0^\infty$.
\end{definition}

\begin{proposition}\label{lokal}
Let $p\in(0,\infty)$, $q\in(0,\infty]$, and $s\in \mathbb{R}$.
Then $F^{s}_{p,q}$ is the collection of all $ g\in F^{s,\ell oc}_{p,q}$ such that
\begin{align*}
\| \, g\, |F^s_{p,q}\|^\# := \left[\sum_{\mu\in \mathbb{Z}^d}\| \, \psi_{\mu}\, \cdot \, g\, |F^s_{p,q}\|^p
\right]^{\frac{1}{p}} <\infty .
\end{align*}
Under the above assumptions, $\| \, g\, |F^s_{p,q}\|^\#$ and $\| \, g\, |F^s_{p,q}\|$
are equivalent on $\mathcal{S}'$.
\end{proposition}

\begin{remark} A proof of Proposition \ref{lokal} can be found in \cite[Theorem~2.4.7 and
Remark~2.4.7/4]{Tr92}.
The cases $p=q$ and $q=2$ ($p\in(1,\infty)$) have been known before, we refer to Strichartz \cite{Str},
Peetre \cite{Pe}, and Maz'ya and Shaposhnikova \cite[Theorem~2.1.1/3]{MS1},
\cite[Theorem~3.1.1/2]{MS2}.
\end{remark}

Finally we would like to mention that $F^s_{p,q}$ is flexible with respect to dilations.

\begin{lemma}\label{flex}
Let $p\in(0,\infty)$, $q\in(0,\infty]$, and $s\in \mathbb{R}$. Let $\varepsilon\in(0,1]$.
Then $f \in \mathcal{S}'$ belongs to $F^s_{p,q}$ if
$f(\lambda \, \cdot \, )$ belongs to $F^s_{p,q}$ for some $\lambda\in(0,\infty)$. Furthermore, there exist
positive constants $c_\varepsilon$ and $C_\varepsilon$, independent of $f$ and
$\lambda\in[\varepsilon,\varepsilon^{-1}]$, such that the estimate
\[
c_\varepsilon \, \| \, f\, |F^s_{p,q}\|\le  \| \, f(\lambda \, \cdot \, )\, |F^s_{p,q}\|\le
C_\varepsilon \, \| \, f\, |F^s_{p,q}\|
\]
holds for any $f \in F^s_{p,q}$ and $\lambda \in [\varepsilon, \varepsilon^{-1}]$.
\end{lemma}

\begin{proof}
Let $\lambda\in(0,\infty)$. From the Fourier scaling formula, we infer that,
for any $x\in\mathbb{R}^d$ and $k\in\mathbb{N}$,
\begin{align*}
   \mathcal{F}^{-1} [\varphi_1 (2^{-k+1} \ast) \mathcal{F} (f(\lambda\, \cdot \, )) (\ast)](x)
=   \mathcal{F}^{-1} [\varphi_1 (2^{-k+1} \lambda \cdot) \mathcal{F} f (\cdot)](\lambda x)
\end{align*}
and
\begin{align*}
\mathcal{F}^{-1} [\varphi_0 ( \ast) \mathcal{F} (f(\lambda\, \cdot \, )) (\ast)](x)  &=  \mathcal{F}^{-1} [\varphi_0 (\lambda \cdot) \mathcal{F} f
(\cdot)](\lambda x).
\end{align*}
The present lemma follows from these identities and \cite[Theorem~2.3.6]{Tr83}.
This completes the proof of Lemma \ref{flex}.
\end{proof}

\section{Netrusov Classes  and  Differences}
\label{Yura}

The main target of this section is to
study the relations between Netrusov classes
and $u$-means of differences. Precisely speaking,
we recall and show some basic properties of Netrusov classes
in Subsection \ref{s4.1} and then, in Subsection \ref{s4.2},
we characterize Netrusov classes by $u$-means of differences.

In \cite{Ne89} Netrusov studied several modifications of Lizorkin--Triebel spaces.
We need one of them; see also \cite[Definition~1.1.5]{HN}.

\begin{definition}\label{def-ne}
Let $p,r,s\in(0,\infty)$ and $q\in(0,\infty]$.  Then  $ FL^{s}_{p,q,r}$ is the
         collection of all functions $f \in L_r^{\mathrm{loc}}$
         which have a representation
\begin{equation}\label{ws-10}
f= \sum_{j=0} ^\infty f_j
\end{equation}
with convergence in $ L_r^{\mathrm{loc}}$ such that
\begin{equation}\label{ws-11}
\left\| \left(\sum\limits_{j=0}^{\infty} 2^{j s q}\, | f_j |^q \right)^{\frac{1}{q}} \,
\middle|L_p
          \right\|,
\end{equation}
with the usual modification made if $q= \infty$, is finite and that, for any $j \in \mathbb{N}_0$,
\begin{equation}\label{ws-12}
 f_j\in \mathcal{S}'\ \text{and}\ {\mathrm{supp}\,} \mathcal{F} f_j \subset B ({\bf 0}, 2^{j+1}).
\end{equation}
We endow this space with the quotient quasi-norm
\begin{align*}
          \|\, f \, |FL^s_{p,q,r}\| := \inf_{\{f_j\}_j}
         \left\| \left(\sum\limits_{j=0}^{\infty} 2^{j s q}\,
         \left| f_j\right|^q \right)^{\frac{1}{q}} \, \middle|L_p\right\|,
\end{align*}
where the infimum is taken over all systems $\{f_j\}_j$
satisfying \eqref{ws-10}--\eqref{ws-12}.
\end{definition}

This definition is closely related to Definition \ref{def-lt}.
The Netrusov classes share several properties with Lizorkin--Triebel spaces.
For instance, the Netrusov classes are monotone with respect to $q$ or, more exactly,
we have the following continuous embedding
\[
FL^s_{p,q_0,r}\hookrightarrow FL^s_{p,q_1,r}\hookrightarrow
FL^s_{p,\infty,r} ,
\]
where $q_0\in(0,\infty)$ and $q_1\in(q_0,\infty)$.

\subsection{Basic Properties}\label{s4.1}

In this subsection, we collect some basic properties of Netrusov classes needed below,
including their relation with Lizorkin--Triebel spaces.
In the range $s\in(0,\infty)$ and $r\in(0,\min\{p,q\})$ used
below, these classes are quasi-Banach spaces and embed continuously
into $L_r^{\mathrm{loc}}$; see \cite[Proposition~1.1.9]{HN}.

\begin{lemma}\label{emb5}
Let  $q\in(0,\infty]$ and  $r\in(0,\min\{p,q\})$.
\begin{enumerate}
\item If $p\in(0,1)$ and $s\in[\sigma_p,\infty)$,
then
$ FL^{s}_{p,q,r} \hookrightarrow L_1 \cap L_p$.
\item If $p\in[1,\infty)$ and $s\in(0,\infty)$,
then
$ FL^{s}_{p,q,r} \hookrightarrow  L_p$.
\end{enumerate}
\end{lemma}

\begin{proof}
Let $f=\sum_{j=0}^\infty f_j$ be an admissible representation as in
Definition~\ref{def-ne}, and write
\[
 G:=\sup_{j\ge0}2^{js}|f_j|\ \text{and}\ A:=\|G|L_p\|.
\]
By the pointwise inequality between the supremum and the $\ell_q$ quasi-norm,
$A$ is bounded by the sequence quasi-norm in \eqref{ws-11}.

We first prove the $L_p$ assertions. In both (i) and (ii) we have
$s\in(0,\infty)$. For any $L\in\mathbb{N}_0$, the geometric series gives
\begin{align}\label{eq:geo}
 \sum_{j=L}^\infty|f_j|
 \le G\sum_{j=L}^\infty2^{-js}
 =\frac{2^{-Ls}}{1-2^{-s}}G.
\end{align}
Consequently, the series converges absolutely almost everywhere and
in $L_p$ to a function $g$, with $\|g|L_p\|\lesssim A$.
Using H\"older's inequality with $r\in(0,p)$ on any bounded measurable
set $K\subset\mathbb{R}^d$, we find that
\[
 \|v|L_r(K)\|\le |K|^{\frac1r-\frac1p}\|v|L_p(K)\|.
\]
Thus, the partial sums also converge to $g$ in $L_r^{\mathrm{loc}}$.
From Definition~\ref{def-ne} and the uniqueness of the limit,
we deduce that $f=g$ almost everywhere. This shows that the $L_p$ assertions hold.

For (i), it remains to prove the $L_1$ estimate. Here
$p\in(0,1)$ and $s\in[\sigma_p,\infty)$, where $\sigma_p=d(\frac1p-1)$.
By the Fourier support condition \eqref{ws-12} and Nikol'skij's
inequality (\cite[Proposition~1.3.2 and Remark~1.3.2/1]{Tr83}), we conclude that
\[
 \|f_j|L_\infty\|
 \lesssim 2^{\frac{jd}{p}}\|f_j|L_p\|
 \lesssim A2^{j(\frac dp-s)}
 \lesssim A2^{jd},
 \quad j\in\mathbb{N}_0.
\]
In particular,
$\sup_{j\ge0}2^{-jd}|f_j(x)|\lesssim A$ and
$\sup_{j\ge0}2^{j\sigma_p}|f_j(x)|\le G(x)$.
We now apply the sequence inequality in
\cite[Lemma~3.7]{BM01}, with $s_1=-d$,
$s_2=\sigma_p$, $\theta=1-p$, and sequence exponent $1$.
Since $p\sigma_p+(1-p)(-d)=0$, it yields
\[
 \sum_{j=0}^\infty|f_j(x)|
 \lesssim \left[\sup_{j\ge0}2^{j\sigma_p}|f_j(x)|\right]^p
       \left[\sup_{j\ge0}2^{-jd}|f_j(x)|\right]^{1-p}
 \lesssim A^{1-p}G(x)^p.
\]
From this and Tonelli's theorem, it follows that
\[
 \sum_{j=0}^\infty\|f_j|L_1\|
 =\int_{\mathbb{R}^d}\sum_{j=0}^\infty|f_j(x)|\,dx
 \lesssim A^{1-p}\int_{\mathbb{R}^d}G(x)^p\,dx
 =A.
\]
Hence $f\in L_1$ and $\|f|L_1\|\lesssim A$.
Here the implicit positive constants are independent of the admissible representation.
Taking the infimum over these representations shows that the claimed
continuous embeddings hold.
This completes the proof of Lemma \ref{emb5}.
\end{proof}

\begin{lemma}\label{auxiliary-r}
Let $s,p\in(0,\infty)$ and $q\in(0,\infty]$.
\begin{enumerate}
\item For any $r_0,r_1\in(0,p)$,
$FL^s_{p,q,r_0}=FL^s_{p,q,r_1}$
with the same admissible representations in Definition~\ref{def-ne}
and equivalent quasi-norms.
\item Let $r\in(0,p)$ and $\lambda\in(0,\infty)$.
A measurable function $f$ belongs to $FL^s_{p,q,r}$ if and only if
$f(\lambda\,\cdot)$ belongs to $FL^s_{p,q,r}$.
Moreover, for any $f\in FL^s_{p,q,r}$,
 \begin{align}\label{new1}
\|f|FL^s_{p,q,r}\|\sim \|f(\lambda\,\cdot)|FL^s_{p,q,r}\|,
 \end{align}
 where the implicit positive equivalence constants are independent of $f$.
\end{enumerate}
\end{lemma}
\begin{proof}
For (i), using the estimates in the proof of Lemma~\ref{emb5}, we find that any sequence satisfying
\eqref{ws-11} and \eqref{ws-12}
has a sum in $L_p$ and its partial sums also converge
in $L_r^{\mathrm{loc}}$ for any $r\in(0,p)$.
Thus, a representation admissible for $r_0$ is admissible for $r_1$,
with the same sum, and conversely.
Since the sequence quasi-norm in \eqref{ws-11} does not involve $r$,
taking the infimum over these representations proves equality of the two quasi-norms.

Next, we consider (ii). Let $f=\sum_{j=0}^\infty f_j$ be an admissible representation
of $f\in FL^s_{p,q,r}$. Choose $k\in\mathbb{N}_0$ such that
$\lambda\le2^k$, and define
\[
 g_j(x):=
 \begin{cases}
 0&\text{if }0\le j<k,\\
 f_{j-k}(\lambda x)&\text{if }j\ge k
 \end{cases},\quad \forall\,x\in\mathbb{R}^d.
\]
A change of variables shows that
$\sum_{j=0}^\infty g_j=f(\lambda\,\cdot)$ in
$L_r^{\mathrm{loc}}$. For $j\ge k$, the Fourier scaling formula gives
\[
 {\mathrm{supp}\,}\mathcal{F} g_j
 =\lambda\,{\mathrm{supp}\,}\mathcal{F} f_{j-k}
 \subset B({\bf 0},\lambda2^{j-k+1})
 \subset B({\bf 0},2^{j+1}).
\]
For $j<k$, the Fourier support condition follows from $g_j=0$.
Reindexing the sum and changing variables yield, if $q\in(0,\infty)$,
\begin{align*}
 \left\|\left(\sum_{j=0}^\infty2^{jsq}|g_j|^q\right)^{\frac1q}\middle|L_p\right\|
 =2^{ks}\lambda^{-\frac dp}\left\|\left(\sum_{\ell=0}^\infty2^{\ell sq}|f_\ell|^q\right)^{\frac1q}
 \middle|L_p\right\|.
\end{align*}
It is easy to verify the same identity for $q=\infty$ by replacing
the sequence sums with suprema. Thus, $\{g_j\}_j$ is an admissible representation
of $f(\lambda\,\cdot)$.
From these, we infer that
\[
 \|f(\lambda\,\cdot)|FL^s_{p,q,r}\|
 \le 2^{ks}\lambda^{-\frac dp}\|f|FL^s_{p,q,r}\|.
\]
Applying this estimate with dilation factor $\lambda^{-1}$ proves
the converse membership assertion and the reverse quasi-norm estimate.
This completes the proof of Lemma \ref{auxiliary-r}.
\end{proof}

\begin{remark}
Let us mention that the hidden constants in the equivalence 	\eqref{new1}
depend on the fixed $\lambda >0$.
\end{remark}

\begin{proposition}\label{coincidence}
Let $p\in(0,\infty)$, $q\in(0,\infty]$, $r\in(0,\min\{p,q\})$,  and
$s\in (d\, \max \{0, \frac{1}{p} -1, \frac{1}{q} - 1\}, \infty)$.
Then  $ FL^{s}_{p,q,r} = F^s_{p,q}$ with equivalent quasi-norms.
\end{proposition}
\begin{proof}
By the assumption on $s$, we obtain $\frac{d}{d+s}<\min\{p,q\}$.
Hence, we may choose $r_*\in(\frac{d}{d+s},\min\{p,q\})$, so that
$s\in(d\max\{0,\frac{1}{r_*}-1\},\infty)$.
From \cite[Proposition~1.1.12]{HN} with the sequence quasi-norm in \eqref{ws-11},
$\varepsilon_+=\varepsilon_-=s$, and local exponent $r_*$, we deduce that
$FL^s_{p,q,r_*}=F^s_{p,q}$ with equivalent quasi-norms.
Using Lemma~\ref{auxiliary-r}(i), we find that replacing $r_*$ by $r$
preserves the space and its quasi-norm.
This completes the proof of Proposition~\ref{coincidence}.
\end{proof}

\begin{lemma}\label{emb10}
Let $p,r\in(0,1]$, $q\in(0,\infty]$, and $s \in(0,\infty)$.
Then
\[
 F^s_{p,q} \cap L_1  \hookrightarrow FL^{s}_{p,q,r} .
 \]
\end{lemma}

\begin{proof}
Let $f \in  F^s_{p,q} \cap L_1  $.
Observe that for any $\ell \in \mathbb{N}_0$ we have
$\sum_{j=0}^\ell \varphi_j = \varphi_0 (2^{-\ell}\, \cdot \, ) $,
where $\varphi_\ell$ is as in \eqref{varphi1}.
From $f\in L_1$ and the fact that
$\{(2\pi)^{-\frac{d}{2}}\mathcal{F}^{-1}(\varphi_0(2^{-\ell}\,\cdot\,))\}_\ell$ is an approximation
of the identity, it follows that
\[
 f = \lim_{\ell \to \infty} \mathcal{F}^{-1} [\varphi_0 (2^{-\ell} \, \cdot \, ) \, \mathcal{F} f]
 = \lim_{\ell \to \infty} \sum_{j=0}^\ell \mathcal{F}^{-1} [\varphi_j \, \mathcal{F} f] =
 \sum_{j=0}^\infty \mathcal{F}^{-1} [\varphi_j \, \mathcal{F} f]
\]
with convergence in $L_1$. By H\"older's inequality on bounded sets,
we also obtain the convergence in $L_r^{\mathrm{loc}}$ for $r\in(0,1]$.
From Definition \ref{def-ne}, we infer that
$f \in FL^{s}_{p,q,r}$ and $\|\, f\, |FL^{s}_{p,q,r}\|\le \|\, f\, |F^{s}_{p,q}\|$.
 This completes the proof of Lemma \ref{emb10}.
\end{proof}

\textbf{A First Comparison of Netrusov and Lizorkin--Triebel Classes}\quad
To compare Netrusov and Lizorkin--Triebel classes for small $r$, we use
the following criterion for local integrability due to Sickel and Triebel
\cite[Theorem~3.3.2(i), p.\,114]{sitr}.

\begin{lemma}\label{local-integrability-criterion}
Let $s\in\mathbb{R}$, $p\in(0,\infty)$, and $q\in(0,\infty]$.
Then $F^s_{p,q}\subset L_1^{\mathrm{loc}}$ if and only if
either $p\in(0,1)$ and $s\in[d(\frac1p-1),\infty)$,
or $p\in[1,\infty)$ and $s\in(0,\infty)$,
or $p\in[1,\infty)$, $s=0$, and $q\in(0,2]$.
\end{lemma}
Here $L_1^{\mathrm{loc}}$ is identified with the regular distributions
induced by locally integrable functions. Thus, if none of the three
parameter conditions in Lemma \ref{local-integrability-criterion} holds,
then $F^s_{p,q}$ contains a singular distribution.

Note that Netrusov classes are classes of functions in all constellations of the parameters.

\begin{lemma}\label{vergleich1}
Let $p\in(0,1)$, $r\in(0,1]$, and  $q\in(0,\infty]$.
\begin{enumerate}
\item If $s\in(0,\sigma_p)$,
then $F^{s}_{p,q} \neq FL^{s}_{p,q,r} $ as sets.
\item If $s= \sigma_p$, then
$F^{s}_{p,q} \hookrightarrow  FL^{s}_{p,q,r}$.
\end{enumerate}
\end{lemma}

\begin{proof}
For (i), using \cite[Remark~2.2.4/3, p.\,34]{RS} and
\cite[Theorem~2.2.2(i), p.\,30]{RS}, we find that the Dirac distribution
$\delta$ belongs to $B^s_{p,\min\{p,q\}}\subset F^s_{p,q}$
when $p\in(0,1)$ and $s\in(-\infty,\sigma_p)$
(see also \cite[Example~3.2, (3.2)]{HMS16}).
From this and the fact that the Netrusov class consists of functions, we deduce that the two spaces cannot coincide.
For (ii), Lemma \ref{emb1} gives
$F^{\sigma_p}_{p,q}\hookrightarrow F^0_{1,1}\hookrightarrow L_1$.
Applying Lemma \ref{emb10}, we obtain the desired embedding.
This completes the proof of Lemma \ref{vergleich1}.
\end{proof}

\subsection{Netrusov Classes  and  \texorpdfstring{$u$}{u}-Means of Differences}\label{s4.2}

In this subsection, we characterize Netrusov classes by $u$-means of
differences. For $u\in(0,\infty]$, we consider
\[
  d_{t,u}^N f(x):= \left[\frac{1}{|B({\bf 0},t)|}\,  \int_{B({\bf 0},t)} |\Delta_h^N f(x)|^u \,
  {dh} \right]^{\frac{1}{u}}\, ,
  \quad x \in \mathbb{R}^d\ \text{and}\ t\in(0,\infty)   .
\]
The result in \cite[Theorem~1.1.14]{HN} is of fundamental importance for our investigations.
A part of this theorem  reads as follows.

\begin{proposition}\label{netrusov}
Let $p\in(0,\infty)$, $q,u\in(0,\infty]$, $r\in(0,\min\{p,q\})$, $s\in \mathbb{R}$, and $N \in \mathbb{N}$.
If
\begin{equation}
\label{ws-02}
s\in\left(d\max\left\{0,\frac{1}{r}-\frac{1}{u}\right\},N\right),
\end{equation}
then a function $f \in L_r^{\mathrm{loc}}$ belongs to $FL^s_{p,q,r}$ if and only if
$f \in L_u^{\mathrm{loc}}$ and
\begin{align}\label{4.6x}
 \|f\|_1
 &:=\left\|\left[
 \left\{\int_{B(\cdot,1)}|f(y)|^u\,dy\right\}^{\frac qu}
 \right.\right.\nonumber\\
 &\qquad\left.\left.+
 \sum_{i=1}^\infty2^{iq(s+\frac du)}
 \left\{\int_{B({\bf 0},2^{-i})}|\Delta_h^Nf|^u\,dh\right\}^{\frac qu}
 \right]^{\frac1q}\middle|L_p\right\|,
\end{align}
with the usual modifications made if $u=\infty$ and/or $q=\infty$, is finite.
Under the above assumptions, $\|\, f\, |FL^s_{p,q,r}\|$ and
$\|\, f\, \|_1$ are equivalent on $L_r^{\mathrm{loc}}.$
\end{proposition}

We do not want to overload notation. For that reason we simply wrote $\|\, f\,\|_1$. So we skip
 $s,p,q,u$, and $r$ in the notation.
\begin{proof}[Proof of Proposition \ref{netrusov}]
Let $p$, $q$, and $s$ be fixed.
 We choose $E$ to be the collection of all sequences $\{f_j\}_{j=0}^\infty$ of $p$-th power integrable
 functions on $\mathbb{R}^d$ such that
 \[
  \left\|\, \{f_j\}_{j=0}^\infty\, \middle|E\right\| :=
  \left\|\left(\sum_{j=0}^\infty |2^{sj}\, f_j|^q \right)^{\frac{1}{q}} \middle| L_p\right\|<\infty .
 \]
From \cite[p.\,6]{HN}, it follows that $E$ belongs to $S(s,s,r)$
for any $r\in(0,\min\{p,q\})$. For this choice of $E$, the space $Y^L(E)$ in
\cite[Definition~1.1.5]{HN} is precisely $FL^s_{p,q,r}$.
The parameter restrictions required by
\cite[Theorem~1.1.14, (i)--(ii)]{HN} follow from \eqref{ws-02}. By \cite[Theorem~1.1.14]{HN} with
$\varepsilon_+=\varepsilon_-=s$, dimension $d$, difference order $N$,
and local integrability exponent $u$, we conclude that the desired conclusions hold.
 This completes the proof of Proposition \ref{netrusov}.
\end{proof}

For given $p$ and $q$ we choose $u=r\in(0,\min\{p,q\})$. Then we see that any space
$FL^s_{p,q,r}$ with $s\in(0,\infty)$ allows a characterization by differences.
We will be  interested in a particular modification of the given characterization in Proposition
\ref{netrusov}.

For a measurable function $f$, $q,u\in(0,\infty]$, $N\in\mathbb{N}$,
$s\in[0,\infty)$, and $a\in(0,\infty]$, we write
\begin{align}\label{eq:Da}
 D_af(x):=\left(\int_0^a \frac1{t^{sq}}
 \left[\frac1{t^{d}}\int_{|h|<t}|\Delta_h^Nf(x)|^u\,dh\right]^{\frac qu}
 \,\frac{dt}{t}\right)^{\frac1q},\quad \forall\,x\in\mathbb{R}^d.
\end{align}
When $u=\infty$ or $q=\infty$, the corresponding integral expression
is replaced by an essential supremum. For simplicity, we suppress the
dependence of $D_a$ on $s$, $q$, $u$, and $N$; the values and ranges of
these parameters will be clear from the context whenever this notation is used.

\begin{theorem}\label{netrusovca}
Let all the notation and assumptions be as in Proposition~\ref{netrusov},
and let $a\in(0,\infty)$. Then a function $f \in L_r^{\mathrm{loc}}$ belongs to $FL^s_{p,q,r}$ if and only
if
$f \in L_u^{\mathrm{loc}}$ and
\begin{align*}
 \|f\|_{2,a}:=
 \left\|\left[\int_{B(\cdot,1)}|f(y)|^u\,dy\right]^{\frac1u}
 \middle|L_p\right\|+\|D_af|L_p\|<\infty.
\end{align*}
Under the above assumptions, $\|\, f\, |FL^s_{p,q,r}\|$ and
$\|\, f\, \|_{2,a}$ are equivalent on $L_r^{\mathrm{loc}}$.
\end{theorem}

\begin{proof}
Fix $f\in L_r^{\mathrm{loc}}$.
For $b\in(0,\infty)$, we write
\begin{align}\label{eq:ave}
 A_bf(x)&:=\left[\int_{B(x,b)}|f(y)|^u\,dy\right]^{\frac1u}\quad \text{and}\notag\\
 S_bf(x)&:=\left\{\sum_{i=1}^\infty\frac1{(b2^{-i})^{sq}}
 \left[\frac1{(b2^{-i})^{d}}\int_{|h|<b2^{-i}}|\Delta_h^Nf(x)|^u\,dh\right]^{\frac qu}
 \right\}^{\frac1q},\quad \forall\,x\in\mathbb{R}^d,
\end{align}
with the usual modifications made if $u=\infty$ and/or
$q=\infty$. In particular,
$$\|f\|_{2,a}=\|A_1f|L_p\|+\|D_af|L_p\|.$$

Proposition~\ref{netrusov} gives
\begin{align*}
 \|f|FL^s_{p,q,r}\|
 \sim\|A_1f|L_p\|+\|S_1f|L_p\|.
\end{align*}
For fixed $b\in(0,\infty)$ and $g:=f(b\,\cdot)$,
from a change of variables, we infer that
$A_1g(x)=b^{-\frac du}A_bf(bx)$
and $S_1g(x)=b^sS_bf(bx).$
Using these identities, Proposition \ref{netrusov}, Lemma~\ref{auxiliary-r},
and a change of variables in the $L_p$ quasi-norm, we obtain
\begin{align*}
 \|f|FL^s_{p,q,r}\|
 \sim\|A_bf|L_p\|+\|S_bf|L_p\|,
\end{align*}
where the implicit positive equivalence constants are independent of $f$.

It is easy to verify that the quasi-norms
$\|A_bf|L_p\|$ and $\|A_1f|L_p\|$ are equivalent
for any fixed $b$.
Consequently, for $f\in L_r^{\mathrm{loc}}$, membership in
$FL^s_{p,q,r}$ is equivalent to $f\in L_u^{\mathrm{loc}}$ and
the finiteness of $\|A_1f|L_p\|+\|S_bf|L_p\|$. Moreover,
\begin{align}\label{eq:fas}
 \|f|FL^s_{p,q,r}\|
 \sim\|A_1f|L_p\|+\|S_bf|L_p\|.
\end{align}

We claim that, for almost every $x\in\mathbb R^d$,
\begin{align}\label{eq:cds}
 D_{\frac b2}f(x)\lesssim S_bf(x)\lesssim D_bf(x).
\end{align}
To see this for finite $q$, fix $\rho\in(0,\infty)$. Observe that simple monotonicity arguments
yield
\begin{align*}
 &\int_{\frac\rho2}^{\rho}\frac1{t^{sq}}
 \left[\frac1{t^{d}}\int_{|h|<t}|\Delta_h^Nf(x)|^u\,dh\right]^{\frac qu}
 \,\frac{dt}{t}\\
 &\quad\lesssim\frac1{\rho^{sq}}
 \left[\frac1{\rho^{d}}\int_{|h|<\rho}|\Delta_h^Nf(x)|^u\,dh\right]^{\frac qu}\\
 &\quad\lesssim\int_{\rho}^{2\rho}\frac1{t^{sq}}
 \left[\frac1{t^{d}}\int_{|h|<t}|\Delta_h^Nf(x)|^u\,dh\right]^{\frac qu}
 \,\frac{dt}{t}.
\end{align*}
From these inequalities with $\rho=b2^{-i}$, after summing over $i\ge1$,
we deduce that \eqref{eq:cds} holds.

Suppose first that $f\in L_r^{\mathrm{loc}}\cap L_u^{\mathrm{loc}}$
and $\|f\|_{2,a}<\infty$.
The estimate \eqref{eq:cds} with $b=a$ gives $S_af\lesssim D_af$.
Applying \eqref{eq:fas}, we find that
$f\in FL^s_{p,q,r}$ and
\begin{align*}
 \|f|FL^s_{p,q,r}\|
 &\lesssim\|A_1f|L_p\|+\|S_af|L_p\|\\
 &\lesssim\|A_1f|L_p\|+\|D_af|L_p\|
 =\|f\|_{2,a}.
\end{align*}
Conversely, suppose that $f\in FL^s_{p,q,r}$.
Proposition \ref{netrusov} gives $f\in L_u^{\mathrm{loc}}$.
From \eqref{eq:cds} with $b=2a$, it follows that
\begin{align*}
 \|f\|_{2,a}\lesssim\|A_1f|L_p\|+\|S_{2a}f|L_p\|\lesssim\|f|FL^s_{p,q,r}\|.
\end{align*}
This completes the proof of Theorem \ref{netrusovca}.
\end{proof}

Next we would like to replace the term $\|
[\int_{B(\cdot,1)} |f(y)|^u \, dy ]^{\frac{1}{u}} |L_p\|$ by $\|f|L_p\|$.
Obviously this requires the inequality
$\|f |L_p\| \lesssim \|f |FL^s_{p,q,r}\|$.
Here we use the geometric series estimate in the proof of
Lemma~\ref{emb5}, which gives this embedding for any $s\in(0,\infty)$.

\begin{theorem}\label{netrusovfa}
Let all the notation and assumptions be as in Proposition~\ref{netrusov},
and let $a\in(0,\infty)$.
Then a function $f \in L_r^{\mathrm{loc}}$ belongs to $FL^s_{p,q,r}$ if and only if
$f \in L_u^{\mathrm{loc}}$ and
\begin{equation}\label{w005}
 \|f\|_{3,a}:=\|f|L_p\|+\|D_af|L_p\|<\infty.
\end{equation}
Under the above assumptions, $\|\, f\, |FL^s_{p,q,r}\|$ and
$\|\, f\, \|_{3,a}$ are equivalent on $L_r^{\mathrm{loc}}$.
\end{theorem}

The following lemma will be used in the proof of
Theorem~\ref{netrusovfa}.

\begin{lemma}\label{local-mean-control}
Let $p\in(0,\infty)$, $q,u\in(0,\infty]$, $N\in\mathbb{N}$,
$s\in[0,\infty)$, and $a\in(0,\infty)$. If $f,D_af\in L_p$, then
$f\in L_u^{\mathrm{loc}}$ and, for any fixed $R\in(0,\infty)$,
\begin{equation}\label{local-mean-bound}
 \left\|\left[\int_{B(\cdot,R)}|f(y)|^u\,dy\right]^{\frac{1}{u}}\middle|L_p\right\|
 \le c\left[\|f|L_p\|+\|D_af|L_p\|\right],
\end{equation}
where $c$ depends only on $d,$ $p,$ $q,$ $u,$ $N,$ $s,$ $a$, and $R$.
Moreover, $\|f|L_p\|+\|D_af|L_p\|$ has an equivalent value if $a$ is
replaced by any other fixed finite positive upper limit.
\end{lemma}

\begin{proof}
We give the proof for $u,q\in(0,\infty)$.

\noindent \emph{Step 1.}
We choose $T:=\frac{a}{4}$ and $\rho:=\frac{NT}{4}$. Note that we are interested in estimates independent
of $x$ and $f$. For instance, dependence on $T$ is acceptable.
The restriction of the scale integral to $[T,2T]$
and the monotonicity of the integral in $h$ give
\begin{align}\label{eq:dda}
 \left[\frac1{T^{d}}\int_{|h|<T}|\Delta_h^Nf(x)|^u\,dh\right]^{\frac{1}{u}}
 \lesssim D_af(x),\quad \forall\,x\in\mathbb{R}^d.
\end{align}
Fix $z\in\mathbb{R}^d$ and write $B:=B(z,\rho)$. We choose
\begin{align*}
 K:=c_0\left(\frac{1}{|B|}\int_B
 \left[|f(x)|^p+|D_af(x)|^p\right]\,dx\right)^{\frac{1}{p}},
\end{align*}
where $c_0$ depends only on $d,N$, and $p$ and will be chosen below.
If $K=0$, then $f=0$ almost everywhere on $B$, and the desired local
estimate is immediate. We may therefore assume $K\in(0,\infty)$.
For $y\in B$, let
\begin{align*}
 E_y:=\left\{x\in B:\ D_af(x)\le K\ \text{and}\
 \left|f\left(\left[1-\frac{k}{N}\right]x+\frac{k}{N}y\right)\right|\le K
 \text{ for }k\in\{0,\ldots,N-1\}\right\}.
\end{align*}
Since $B$ is convex, the point $(1-\frac{k}{N})x+\frac{k}{N}y$
belongs to $B$ whenever $x,y\in B$ and $k\in\{0,\ldots,N-1\}$.
Chebyshev's inequality and a change of variables therefore yield
\begin{align*}
 |B\setminus E_y|
 &\lesssim K^{-p}\left[\int_B|D_af(x)|^p\,dx+
 \sum_{k=0}^{N-1}\left(\frac{N}{N-k}\right)^d
 \int_B|f(x)|^p\,dx\right]\\
 &\le c_1c_0^{-p}|B|\le\frac{|B|}{2},
\end{align*}
where $c_1$ depends only on $d$ and $N$ and where $c_0$ is chosen sufficiently
large that $c_1c_0^{-p}\le\frac12$. Thus, $|E_y|\ge\frac{|B|}{2}$.

By expanding the difference, we obtain
\begin{align*}
 f(y)=\Delta_{\frac{y-x}{N}}^Nf(x)
 -\sum_{k=0}^{N-1}(-1)^{N-k}\binom Nk
 f\left(\left[1-\frac{k}{N}\right]x+\frac{k}{N}y\right),\quad \forall\,x,y\in B.
\end{align*}
For $x\in E_y$, this implies $|f(y)|^u\lesssim |\Delta_{\frac{y-x}{N}}^Nf(x)|^u+K^u$.
We average this inequality over $E_y$ and then integrate over $y\in B$.
Writing $G:=\{x\in B:D_af(x)\le K\}$, we use \eqref{eq:dda}, $E_y\subset G$, and
$\frac{|y-x|}{N}<T$ to obtain
\begin{align*}
 \int_B|f(y)|^u\,dy
 &\lesssim\frac{1}{|B|}\int_G\int_B
 \left|\Delta_{\frac{y-x}{N}}^Nf(x)\right|^u\,dy\,dx+ K^u|B|\\
 &\le\frac{N^d}{|B|}\int_G\int_{|h|<T}
 |\Delta_h^Nf(x)|^u\,dh\,dx+ K^u|B|\\
 &\lesssim\frac{N^dT^d}{|B|}\int_G|D_af(x)|^u\,dx+ K^u|B|\lesssim K^u|B|.
\end{align*}
In the last step we used $D_af\le K$ on $G$ and
$N^dT^d\sim |B|$.
Consequently,
\begin{align*}
 \left[\frac{1}{|B|}\int_B|f(y)|^u\,dy\right]^{\frac{1}{u}}
 \lesssim \left(\frac{1}{|B|}\int_B
 \left[|f(x)|^p+|D_af(x)|^p\right]\,dx\right)^{\frac{1}{p}}.
\end{align*}
From the arbitrariness of $z$, we infer that $f\in L_u^{\mathrm{loc}}$.

\noindent
\emph{Step 2.}
For $R\in(0,\infty)$, let $ A_Rf$ be as in \eqref{eq:ave}.
The local estimate and Tonelli's theorem, with $\rho$ fixed, imply
\begin{align*}
 \|A_\rho f|L_p\|^p
 &\lesssim \int_{\mathbb{R}^d}\frac{1}{|B({\bf 0},\rho)|}
 \int_{B(z,\rho)}\left[|f(x)|^p+|D_af(x)|^p\right]\,dx\,dz\\
 &=\|f|L_p\|^p+\|D_af|L_p\|^p.
\end{align*}
For a fixed $R\in(0,\infty)$, choose a finite covering
$B({\bf 0},R)\subset\bigcup_{\nu=1}^m B(z_\nu,\rho)$ with $m$
depending only on $R,a,d$, and $N$. Using this covering, we find that, for any
$z\in\mathbb R^n$,
\begin{align*}
 A_Rf(z)\lesssim \sum_{\nu=1}^m A_\rho f(z+z_\nu).
\end{align*}
Translation invariance and the quasi-triangle inequality in $L_p$
now give \eqref{local-mean-bound}.

\noindent
\emph{Step 3.}
Let $a\in(0,\infty)$ and $b\in(a,\infty)$. For $t\in[a,b]$, from the expansion of the difference and
the change of variables $y=x+kh$ for $k\in\{1,\ldots,N\}$, we deduce that
\begin{align*}
 \left[\frac1{t^{d}}\int_{|h|<t}|\Delta_h^Nf(x)|^u\,dh\right]^{\frac{1}{u}}
 &\lesssim |f(x)|+ \sum_{k=1}^N
 \left[\frac1{t^{d}k^{d}}\int_{B(x,kt)}|f(y)|^u\,dy\right]^{\frac{1}{u}}\\
 &\lesssim |f(x)|+A_{Nb}f(x),\quad \forall\,x\in\mathbb{R}^d.
\end{align*}
Splitting the scale integral at $a$ therefore yields
\begin{align*}
 D_bf(x)\lesssim D_af(x)+|f(x)|+A_{Nb}f(x),\quad \forall\,x\in\mathbb{R}^d.
\end{align*}
Applying \eqref{local-mean-bound} with cutoff $a$ and radius $Nb$, we obtain
\begin{align*}
 \|f|L_p\|+\|D_bf|L_p\|
 \lesssim \|f|L_p\|+\|D_af|L_p\|.
\end{align*}
The reverse inequality follows from $D_af\le D_bf$.
This establishes the assertion about the upper limit.

The cases $u=\infty$ and/or $q=\infty$ are analogous, with the corresponding
integrals replaced by essential suprema. We omit the details.
This completes the proof of Lemma \ref{local-mean-control}.
\end{proof}

\begin{proof}[Proof of Theorem~\ref{netrusovfa}]
Condition \eqref{ws-02} implies $s\in(0,\infty)$.
From the geometric series estimate in \eqref{eq:geo}, after taking the infimum
over admissible representations, it follows that
\begin{align*}
 \|f|L_p\|\lesssim \|f|FL^s_{p,q,r}\|.
\end{align*}
Using this estimate, which holds for any $p\in(0,\infty)$,
and using Theorem~\ref{netrusovca}, we conclude that
$f\in FL^s_{p,q,r}$ implies $f\in L_u^{\mathrm{loc}}$ and
\begin{align*}
 \|f|L_p\|+\|D_af|L_p\|
 \lesssim \|f|FL^s_{p,q,r}\|.
\end{align*}
Conversely, suppose that $f\in L_r^{\mathrm{loc}}$ and $\|f\|_{3,a}<\infty$.
From Lemma~\ref{local-mean-control}, we infer that $f\in L_u^{\mathrm{loc}}$.
By Lemma~\ref{local-mean-control} again and Theorem~\ref{netrusovca}, we find that
\begin{align*}
\|f|FL^s_{p,q,r}\|\lesssim \|A_1f|L_p\|+\|D_af|L_p\|\lesssim \|f|L_p\|+\|D_af|L_p\|.
\end{align*}
This completes the proof of Theorem \ref{netrusovfa}.
\end{proof}

 Next we consider the case $a= \infty$.

\begin{lemma}\label{netrusovb}
Let all the notation and assumptions be as in Proposition~\ref{netrusov}.
Then a function $f \in L_r^{\mathrm{loc}}$ belongs to $FL^s_{p,q,r}$ if and only if
$f \in L_u^{\mathrm{loc}}$ and
\begin{align*}
 \|f\|_{2,\infty}
 &:=\left\|\left[
 \left\{\int_{B(\cdot,1)}|f(y)|^u\,dy\right\}^{\frac qu}
 \right.\right.\\
 &\qquad\left.\left.+
 \sum_{i=-\infty}^{\infty}2^{iq(s+\frac du)}
 \left\{\int_{B({\bf 0},2^{-i})}|\Delta_h^Nf|^u\,dh\right\}^{\frac qu}
 \right]^{\frac1q}\middle|L_p\right\|
\end{align*}
is finite. Under the above assumptions, $\|\, f\, |FL^s_{p,q,r}\|$ and
$\|\, f\, \|_{2,\infty}
$ are equivalent on $L_r^{\mathrm{loc}}.$
\end{lemma}

\begin{proof}
Proposition~\ref{netrusov} controls the local mean and the terms with
$i\ge1$. It remains to estimate the terms with $i\le0$, corresponding
to radii $R=2^k$ with $k\in\mathbb{N}_0$. We write $v:=\min\{1,p,q\}$.

Suppose first that $u\le p$. Minkowski's integral inequality in
$L_{\frac pu}$ and translation invariance give, for any $R\in[1,\infty)$,
\begin{align*}
 \left\|\left(\frac1{R^{d}}\int_{|h|<R}|\Delta_h^Nf|^u\,dh\right)^{\frac1u}
 \middle|L_p\right\|^u
 &=\left\|\frac1{R^{d}}\int_{|h|<R}|\Delta_h^Nf|^u\,dh
 \middle|L_{\frac pu}\right\|\\
 &\le \frac1{R^{d}}\int_{|h|<R}\|\Delta_h^Nf|L_p\|^u\,dh
 \lesssim \|f|L_p\|^u.
\end{align*}
By the quasi-triangle inequality in $L_p(\ell_q)$, the contribution of the terms with $i\le 0$ is
bounded by a fixed multiple of
$\|f|L_p\|
 (\sum_{k=0}^\infty2^{-ksv})^{\frac1v}.$
Since \eqref{ws-02} implies $s\in(0,\infty)$, the geometric series converges.

Suppose now that $u\in(p,\infty]$. We claim that, for any
$R\in[1,\infty)$,
\begin{equation}\label{large-radius-mean}
 \left\|\left[\frac1{R^{d}}\int_{|h|<R}|\Delta_h^Nf|^u\,dh\right]^{\frac1u}
 \middle|L_p\right\|
 \lesssim \|f|L_p\|+
 R^{d(\frac1p-\frac1u)}\|A_1f|L_p\|.
\end{equation}
We first show that this estimate holds for $u\in(p,\infty)$, with $A_R$ as in
\eqref{eq:ave}. Consider the partition of $\mathbb{R}^d$ into the cubes
\begin{align*}
 Q_\nu:=\frac{1}{2\sqrt d}\left(\nu+[0,1)^d\right),
 \quad \nu\in\mathbb{Z}^d.
\end{align*}
The diameter $\frac12$ of these cubes implies that $Q_\nu\subset B(x,1)$ for any
$x\in Q_\nu$. Hence
\begin{align*}
 \|f|L_u(Q_\nu)\|^p\le A_1f(x)^p,
 \quad x\in Q_\nu,
\end{align*}
and integration over the cubes gives
\begin{align*}
 \sum_{\nu\in\mathbb{Z}^d}\|f|L_u(Q_\nu)\|^p
 \le\frac{1}{|Q_{\bf 0}|}
 \sum_{\nu\in\mathbb{Z}^d}\int_{Q_\nu}A_1f(x)^p\,dx=\frac{1}{|Q_{\bf 0}|}\|A_1f|L_p\|^p.
\end{align*}

To estimate $A_{NR}f$, let
$E_{\nu,R}:=\{x\in\mathbb{R}^d:B(x,NR)\cap Q_\nu\ne\emptyset\}.$
From $R\ge1$, we deduce that
\begin{align*}
 E_{\nu,R}\subset
 B\left(\frac{\nu}{2\sqrt d},NR+\frac12\right)\
 \text{and}\ |E_{\nu,R}|\lesssim R^d.
\end{align*}
Using $\frac pu<1$ and the partition by the cubes $Q_\nu$, we obtain
\begin{align*}
 A_{NR}f(x)^p
 &=\left[\sum_{\nu\in\mathbb{Z}^d}\int_{B(x,NR)\cap Q_\nu}|f(y)|^u\,dy\right]^{\frac pu}\le\sum_{\nu\in\mathbb{Z}^d}{\bf 1}_{E_{\nu,R}}(x)\|f|L_u(Q_\nu)\|^p.
\end{align*}
Tonelli's theorem and the preceding estimates now yield
\begin{align*}
 \|A_{NR}f|L_p\|^p
 &\le\sum_{\nu\in\mathbb{Z}^d}|E_{\nu,R}|\|f|L_u(Q_\nu)\|^p\\
 &\lesssim R^d\sum_{\nu\in\mathbb{Z}^d}\|f|L_u(Q_\nu)\|^p
 \lesssim R^d\|A_1f|L_p\|^p.
\end{align*}

It remains to pass from local means to differences. From the expansion of the
difference of order $N$, with the term $(-1)^Nf(x)$ separated, it follows that
\begin{align*}
 &\left[\frac1{R^{d}}\int_{|h|<R}|\Delta_h^Nf(x)|^u\,dh\right]^{\frac1u}\\
 &\quad\lesssim |f(x)|+ \sum_{\ell=1}^N
 \left[\frac1{R^{d}}\int_{|h|<R}|f(x+\ell h)|^u\,dh\right]^{\frac1u}
 \lesssim |f(x)|+R^{-\frac du}A_{NR}f(x).
\end{align*}
By taking the $L_p$ quasi-norm and using the estimate for
$A_{NR}f$, we conclude that
\begin{align*}
 &\left\|\left[\frac1{R^{d}}\int_{|h|<R}|\Delta_h^Nf|^u\,dh\right]^{\frac1u}
 \middle|L_p\right\|\\
 &\quad\lesssim \|f|L_p\|+
 R^{-\frac du}\|A_{NR}f|L_p\|\lesssim \|f|L_p\|+
 R^{\frac dp-\frac du}\|A_1f|L_p\|.
\end{align*}
This proves \eqref{large-radius-mean}, where the implicit positive constant
is independent of $R$ and $f$. The case $u=\infty$ follows in the same way, replacing
local $L_u$ expressions by essential suprema and using
$(\sup_\nu b_\nu)^p\le\sum_\nu b_\nu^p$. We omit the details.

Since $r<p$, condition \eqref{ws-02} gives
$s>d(\frac1r-\frac1u)
 >d(\frac1p-\frac1u).$
The quasi-triangle inequality in $L_p(\ell_q)$ and
\eqref{large-radius-mean} with $R=2^k$ consequently bound the
contribution of the terms with $i\le 0$ by a fixed multiple of
\begin{align*}
 \left[\|f|L_p\|+\|A_1f|L_p\|\right]
 \left[\sum_{k=0}^\infty
 2^{-kv\{s-d(\frac1p-\frac1u)\}}\right]^{\frac1v}<\infty.
\end{align*}
In both cases, from \eqref{eq:geo} and Proposition~\ref{netrusov},
we infer that the required bound in terms of $\|f|FL^s_{p,q,r}\|$ holds.
Using the same arguments with the $\ell_q$ quasi-norm replaced by a supremum,
we find that the estimates also hold when $q=\infty$.
Conversely, from the restriction of the sum to $i\ge1$ and
Proposition~\ref{netrusov}, we deduce that $f\in FL^s_{p,q,r}$,
with the reverse quasi-norm estimate.
This completes the proof of Lemma \ref{netrusovb}.
\end{proof}

\begin{remark} The proof also establishes a useful large-scale estimate independently
of any Sobolev embedding. If $s\in(d\max\{0,\frac{1}{p}-\frac{1}{u}\},\infty)$,
then
\begin{align}\label{aa1}
 &\left\|\left[\int_1^\infty \frac1{t^{sq}}
 \left(\frac1{t^{d}}\int_{|h|<t}|\Delta_h^Nf|^u\,dh\right)^{\frac{q}{u}}
 \,\frac{dt}{t}\right]^{\frac{1}{q}}\middle|L_p\right\|\notag\\
 &\quad\lesssim\begin{cases}
 \|f|L_p\| & \text{if }u\in(0,p],\\
 \|f|L_p\|+\|A_1f|L_p\| & \text{if }u\in(p,\infty].
 \end{cases}
\end{align}
\end{remark}

The counterpart of Theorem \ref{netrusovfa} in case $a= \infty$ reads as follows.

\begin{theorem}\label{netrusovc}
Let all the notation and assumptions be as in Proposition~\ref{netrusov}.
Then a function $f \in L_r^{\mathrm{loc}}$ belongs to $FL^s_{p,q,r}$ if
and only if $f \in L_u^{\mathrm{loc}}$ and
\begin{align*}
 \|f\|_{3,\infty}
 :=\|f|L_p\|+ \left\|\left[\int_0^\infty \frac1{t^{sq}}
 \left[\frac1{t^{d}}\int_{B({\bf 0},t)}|\Delta_h^Nf|^u\,dh\right]^{\frac qu}
 \,\frac{dt}{t}\right]^{\frac1q}\middle|L_p\right\|
\end{align*}
is finite. Under the above assumptions, $\|\, f\, |FL^s_{p,q,r}\|$ and
$\|\, f\, \|_{3,\infty}$ are equivalent on $L_r^{\mathrm{loc}}$.
\end{theorem}

\begin{proof}
The result follows from Theorem~\ref{netrusovfa} and Lemma~\ref{netrusovb},
using the dyadic comparison \eqref{eq:cds} over the full range of scales.
This completes the proof of Theorem \ref{netrusovc}.
\end{proof}

\begin{remark}
The quasi-norm $\|f\|_{3,a}$, defined in \eqref{w005}
for $a\in(0,\infty)$ and in Theorem~\ref{netrusovc} for $a=\infty$,
looks much more elegant than $\|f\|_1$ in \eqref{4.6x}. But, if it comes to concrete
calculations, the quasi-norm $\|f\|_1$ has many advantages.
\end{remark}

Now we turn to the Stein-type  characterization of Netrusov classes; see Theorem
\ref{main}.

\begin{theorem}\label{netrusovd}
Let $p\in(0,\infty)$, $q\in(0,\infty]$, $a\in(0,\infty]$,
$r\in(0,\min\{p,q\})$, $s\in\mathbb{R}$, and $N\in\mathbb{N}$. If
\[
s\in\left(d\max\left\{0,\frac{1}{p}-\frac{1}{q}\right\},N\right) ,
\]
then a function $f \in L_r^{\mathrm{loc}}$ belongs to $FL^s_{p,q,r}$ if
and only if $f \in L_q^{\mathrm{loc}}$  and
\begin{align*}
 \|f\|_4:=\|f|L_p\|
 +\left\|\left[\int_{|h|<a}\frac{|\Delta_h^Nf|^q}{|h|^{sq}}
 \,\frac{dh}{|h|^d}\right]^{\frac1q}\middle|L_p\right\|<\infty.
\end{align*}
Under the above assumptions, $\|\, f\, |FL^s_{p,q,r}\|$ and
$\|\, f\, \|_4$ are equivalent on $L_r^{\mathrm{loc}}$.
\end{theorem}

\begin{proof}
Choose $r_*\in(0,\min\{p,q\})$ sufficiently close to $\min\{p,q\}$ so that
$s\in(d\max\{0,\frac{1}{r_*}-\frac{1}{q}\},N)$.
By Lemma~\ref{auxiliary-r}, we conclude that it suffices to establish
the equivalence between $\|f\|_4$ and $\|f|FL^s_{p,q,r_*}\|$.
Our point of departure is therefore Theorems~\ref{netrusovfa}
and~\ref{netrusovc} with $u=q$ and $r=r_*$.
Recall that $D_af$ is defined in \eqref{eq:Da}.

\noindent\emph{Step 1.} Let $a,q\in(0,\infty)$.
From Tonelli's theorem, it follows that
\begin{align*}
[D_af(x)]^q
 &=\int_{|h|<a}\left(\int_{|h|}^a \,\frac{dt}{t^{sq+d+1}}\right)
 |\Delta_h^Nf(x)|^q\,dh\\
 &=\frac{1}{sq+d}\int_{|h|<a}
 \left(\frac1{|h|^{sq+d}}-\frac1{a^{sq+d}}\right)|\Delta_h^Nf(x)|^q\,dh\\
 &\le\frac{1}{sq+d}\int_{|h|<a}\frac{|\Delta_h^Nf(x)|^q}{|h|^{sq}}
 \,\frac{dh}{|h|^d}.
\end{align*}
For the converse comparison, restrict the integral to $|h|<\frac a2$.
On this ball,
$|h|^{-sq-d}-a^{-sq-d}\ge(1-2^{-sq-d})|h|^{-sq-d}$, and hence
\begin{align*}
 [D_af(x)]^q
 &\ge\frac{1}{sq+d}\int_{|h|<\frac a2}
 \left(\frac1{|h|^{sq+d}}-\frac1{a^{sq+d}}\right)|\Delta_h^Nf(x)|^q\,dh\\
 &\ge\frac{1-2^{-sq-d}}{sq+d}
 \int_{|h|<\frac a2}\frac{|\Delta_h^Nf(x)|^q}{|h|^{sq}}\,\frac{dh}{|h|^d}.
\end{align*}
Using the first comparison with upper limit $a$ and the second with
upper limit $2a$, taking the $\frac1q$ powers and the
$L_p$ quasi-norms, and adding $\|f|L_p\|$, we obtain
$\|f\|_{3,a}\lesssim \|f\|_4\lesssim \|f\|_{3,2a}.$
From Theorem~\ref{netrusovfa} with upper limits $a$ and $2a$,
we infer that the desired conclusions hold.

\noindent\emph{Step 2.} Let $a\in(0,\infty)$ and $q=\infty$.
By interchanging the essential suprema, we find that
\begin{align*}
 D_af(x)=\mathop{\operatorname{ess\,sup}}_{0<t<a}\frac1{t^{s}}
   \mathop{\operatorname{ess\,sup}}_{|h|<t}|\Delta_h^Nf(x)|=\mathop{\operatorname{ess\,sup}}_{0<|h|<a}\frac{|\Delta_h^Nf(x)|}{|h|^{s}}.
\end{align*}
Thus, $\|f\|_4=\|f\|_{3,a}$, and Theorem~\ref{netrusovfa} gives the desired conclusion in this case.

\noindent\emph{Step 3.} Let $a=\infty$ and $q\in(0,\infty)$.
Tonelli's theorem yields the exact identity
\begin{align*}
 \int_0^\infty \frac1{t^{sq+d}}\int_{|h|<t}|\Delta_h^Nf(x)|^q\,dh\,\frac{dt}{t}
 =\frac{1}{sq+d}\int_{\mathbb{R}^d}
 \frac{|\Delta_h^Nf(x)|^q}{|h|^{sq}}\,\frac{dh}{|h|^d}.
\end{align*}
Taking the $\frac1q$ powers and the $L_p$ quasi-norms and adding
$\|f|L_p\|$ shows that $\|f\|_4$ and $\|f\|_{3,\infty}$
are equivalent. The assertion follows from Theorem~\ref{netrusovc}.

\noindent\emph{Step 4.} Let $a=q=\infty$.
Then the needed modifications are obvious. This completes the proof of Theorem \ref{netrusovd}.
\end{proof}

\begin{remark}
These simple arguments, used in the proof of Theorem \ref{netrusovd},
 one of the authors learned from H.~Koch (Bonn)
 during extensive discussions about characterizations by differences
 at the end of the last century.
\end{remark}

Finally we add a  consequence of Step 1 of the proof of Theorem \ref{netrusovd}.

\begin{corollary}\label{emb11}
Let $p,s\in(0,\infty)$ and $N\in\mathbb{N}$.
\begin{enumerate}
\item If $q\in(0,\infty]$, then
$Y^{s,N}_{p,q} \cap (L_1+ L_\infty) \hookrightarrow F^s_{p,q}$.
\item If $q \in [1, \infty]$,
then
$X^{s,N}_{p,q} \cap (L_1+ L_\infty) \hookrightarrow F^s_{p,q}$.
\end{enumerate}
\end{corollary}

\begin{proof}
\emph{Step 1.} Proof of (i).
Let $f\in Y^{s,N}_{p,q}\cap(L_1+L_\infty)$.
Let $\psi_0\in C_0^\infty$ be radial and nonnegative, equal to $1$ on
$B({\bf 0},1)$ and vanishing outside $B({\bf 0},\frac{3}{2})$.
Following \cite[(47)]{Si99}, we define
\[
\varphi_0(\xi):=(-1)^{N+1}\sum_{j=0}^{N-1}(-1)^j\binom{N}{j}
\psi_0((N-j)\xi),\quad \forall\,\xi\in\mathbb{R}^d.
\]
By \cite[(43)--(45)]{Si99}, the smooth dyadic resolution obtained from
$\varphi_0$ via \eqref{varphi1} gives a quasi-norm equivalent to that in
Definition~\ref{def-lt}. From \cite[Lemma~10, (46)]{Si99}, we deduce that,
for $q\in(0,\infty)$ and almost any $x\in\mathbb{R}^d$,
\begin{equation}\label{w002}
 \sum_{j=1}^\infty 2^{jsq}\left|\mathcal{F}^{-1}[\varphi_j\mathcal{F} f](x)\right|^q
 \lesssim \int_0^\infty \frac1{t^{sq}}
 \left[\frac1{t^{d}}\int_{B({\bf 0},t)}|\Delta_h^N f(x)|\,dh\right]^q\,\frac{dt}{t},
\end{equation}
where the implicit positive constant is independent of $x$ and $f$.
For $q=\infty$, we use the usual modification of \eqref{w002}.
To estimate the term with $j=0$, let $K:=(2\pi)^{-\frac d2}\mathcal{F}^{-1}\varphi_0$ and
$R:=2\sqrt d$. The Schwartz bound for $K$, with
$T\in(d\max\{1,\frac{1}{p}\},\infty)$, gives
\begin{align*}
 |K*f(x)|\lesssim \sum_{\nu\in\mathbb{Z}^d}\frac{1}{(1+|\nu|)^{T}}
                   \int_{B(x-\nu,R)}|f(y)|\,dy.
\end{align*}
Using the translation invariance, the triangle inequality with exponent
$\min\{1,p\}$, and Lemma~\ref{local-mean-control} with $u=a=1$,
we obtain
\begin{align*}
 \|K*f|L_p\|\lesssim \left\|\int_{B(\cdot,R)}|f(y)|\,dy\middle|L_p\right\|
 \lesssim \|f|Y^{s,N}_{p,q}\|,
\end{align*}
where the last inequality also used $D_1f\le D_\infty f$.
Together with \eqref{w002}, this proves (i).

\noindent\emph{Step 2.} Proof of (ii).
Let $f\in X^{s,N}_{p,q}\cap(L_1+L_\infty)$.
From H\"older's inequality and Tonelli's theorem, it follows that,
for $q\in[1,\infty)$ and almost any $x\in\mathbb{R}^d$,
\begin{align*}
 \int_0^\infty \frac1{t^{sq}}
 \left[\frac1{t^{d}}\int_{B({\bf 0},t)}|\Delta_h^Nf(x)|\,dh\right]^q\,\frac{dt}{t}
 &\lesssim \int_0^\infty \frac1{t^{sq+d}}
       \int_{B({\bf 0},t)}|\Delta_h^Nf(x)|^q\,dh\,\frac{dt}{t}\\
 &=\frac{1}{sq+d}\int_{\mathbb{R}^d}\frac{|\Delta_h^Nf(x)|^q}{|h|^{sq}}\,\frac{dh}{|h|^d}.
\end{align*}
If $q=\infty$, then
\[
 \sup_{t>0}\frac1{t^{s+d}}\int_{|h|<t}|\Delta_h^Nf(x)|\,dh
 \lesssim \mathop{\operatorname{ess\,sup}}_{h\ne{\bf 0}}\frac{|\Delta_h^Nf(x)|}{|h|^{s}}.
\]
By these estimates, the inclusion
$L_q^{\mathrm{loc}}\subset L_1^{\mathrm{loc}}$ for $q\in[1,\infty]$, and
Definitions~\ref{def1} and~\ref{def1y},
we conclude that $X^{s,N}_{p,q}\hookrightarrow Y^{s,N}_{p,q}$.
From (i), we infer that the asserted embedding holds.
This completes the proof of Corollary \ref{emb11}.
\end{proof}

\section{Basic Difference Estimates and Sufficiency}
\label{YuraII}
In this section, on the difference spaces from Definition \ref{ypsilon},
we give their elementary properties and their comparison with Netrusov classes
in Subsection \ref{s5.1}, while Subsection \ref{s5.2} is devoted to
giving the sufficient part of Theorem \ref{completion-characterization}.

\subsection{Comparison, Discretization, and Monotonicity}\label{s5.1}
In this subsection, we establish comparison, discretization, and monotonicity properties
of the difference spaces from Definition \ref{ypsilon}.
\begin{remark}\label{identities}
\begin{enumerate}
\item For $s\in[0,N]$, the following identities hold as equalities of sets with equivalent quasi-norms:

\begin{enumerate}[label=(\alph*)]
  \item ${Y}^{s,N,\infty}_{p,q,1}= {Y}^{s,N,\infty}_{p,q}=
  {Y}^{s,N}_{p,q}$; see Definitions \ref{def1y} and \ref{def1ya}.
  \item  ${Y}^{s,N,a}_{p,q,1}= {Y}^{s,N,a}_{p,q}$; see Definition \ref{def1ya}.
   \item  ${Y}^{s,N,\infty}_{p,q,\infty}=
 {Z}^{s,N,\infty}_{p,q} =  {Z}^{s,N}_{p,q}$;
   see Definitions \ref{def1z} and \ref{def1za}.
   \item  ${Y}^{s,N,a}_{p,q,\infty}= {Z}^{s,N,a}_{p,q}$;
   see Definition \ref{def1za}.
  \item  ${Y}^{s,N,\infty}_{p,q,q}= {X}^{s,N,\infty}_{p,q}=
  {X}^{s,N}_{p,q}$, $s\in(0,N)$; see Definitions \ref{def1} and \ref{def1a}.
 \item ${Y}^{s,N,a}_{p,q,q}= {X}^{s,N,a}_{p,q}$, $s\in(0,N)$;
 see Definition~\ref{def1a}.
 \item ${Y}^{s,N,a}_{p,\infty,\infty}= {X}^{s,N,a}_{p,\infty}
 = {Z}^{s,N,a}_{p,\infty}$,  $s\in[0,N]$.
   \end{enumerate}
For (e) and (f), we refer to the proof of Theorem~\ref{netrusovd}.
For (f), see also Lemma~\ref{local-mean-control}. Item (g) is obvious.
\item The spaces ${Y}^{s,N,1}_{p,q,p} $, $s\in(0,N)$, have been considered in Triebel
\cite[Definition~9.12]{Tr06} and
Schneider and Vybiral \cite{SV}.
\end{enumerate}
\end{remark}

 \begin{lemma}\label{banach}
The following statements hold.
\begin{enumerate}
\item ${Y}^{s,N,a}_{p,q,u}$ is a quasi-Banach space.
\item Let $p\in(0,\infty)$, $q,u,a\in(0,\infty]$,
$r\in(0,\min\{p,q\})$, $s\in\mathbb{R}$, and $N\in\mathbb{N}$.
Suppose that \eqref{ws-02} holds.
Then  ${Y}^{s,N,a}_{p,q,u} = FL^s_{p,q,r}$ with
equivalent quasi-norms.
\item Let $p,a\in(0,\infty)$, $q,u\in(0,\infty]$, and $N \in \mathbb{N}$.
If either $s\in[0,N)$ or $s=N$ and $q=\infty$, then $C_0^\infty \subset
Y^{s,N,a}_{p,q,u}$.
\end{enumerate}
\end{lemma}

\begin{proof}
Part (i) follows from standard arguments.
For (ii), we refer to Lemma~\ref{local-mean-control} and
Theorems~\ref{netrusovfa} and~\ref{netrusovc}. Part (iii)
follows from an application of the mean value theorem.
This completes the proof of Lemma \ref{banach}.
\end{proof}

In Corollary~\ref{endpoint-smooth-inclusion} below, we return to the
inclusion discussed in Lemma~\ref{banach}(iii) and show that
$C_0^\infty\subset Y^{N,N,\infty}_{p,\infty,u}$ if and only if
$N\in(d(\frac{1}{p}-\frac{1}{u}),\infty)$.

For later use we mention that the quasi-norm
$\|\, f\,|{Y}^{s,N,a}_{p,q,u}\|$ can be discretized in the following sense.

\begin{lemma}\label{discrete}
Let $p\in(0,\infty)$, $q,u,a\in(0,\infty]$,  $N \in \mathbb{N}$, and $s\in[0,N]$.
A function $f \in L_p$ belongs to $Y^{s,N,a}_{p,q,u}$ if and only if
\begin{align*}
 \|f\|_5
 :=\|f|L_p\|+ \left\|\left[
 \sum_{i=i_0}^\infty2^{iq(s+\frac du)}
 \left\{\int_{B({\bf 0},2^{-i})}|\Delta_h^Nf|^u\,dh\right\}^{\frac qu}
 \right]^{\frac1q}\middle|L_p\right\|,
\end{align*}
with the usual modifications made if $q=\infty$ or $u=\infty$, is finite.
For $a\in(0,\infty)$, we choose $i_0\in\mathbb{Z}$ such that
$a\in[2^{-i_0},2^{-i_0+1}]$. For $a=\infty$, the sum or supremum is
taken over $i\in\mathbb{Z}$.
Under the above assumptions, $\|\, f\, |Y^{s,N,a}_{p,q,u}\|$ and
$\|\, f\, \|_5$ are equivalent on $L_p.$
\end{lemma}

 \begin{proof}
Let $f\in L_p$. Applying the monotonicity argument for \eqref{eq:cds}
with $2b$ in place of $b$, we find that, for any $b\in(0,\infty)$ and almost any
$x\in\mathbb{R}^d$,
$D_bf(x)\lesssim S_{2b}f(x)\lesssim D_{2b}f(x),$
where the implicit positive constants are independent of $b$ and $f$.

For $a\in(0,\infty)$, let $b:=2^{-i_0}$. By \eqref{eq:ave}, the second
term in $\|f\|_5$ is $\|S_{2b}f|L_p\|$. Taking $L_p$ quasi-norms in the pointwise bounds for
$S_{2b}f$ and adding $\|f|L_p\|$ yield
\[
 \|f|Y^{s,N,b}_{p,q,u}\|
 \lesssim\|f\|_5
 \lesssim\|f|Y^{s,N,2b}_{p,q,u}\|.
\]
From Lemma~\ref{local-mean-control}, we deduce that both
$Y$ quasi-norms in this estimate are equivalent to
$\|f|Y^{s,N,a}_{p,q,u}\|$.
For $a=\infty$, the same monotonicity argument as in \eqref{eq:cds},
now over the scales $2^{-i}$ with $i\in\mathbb{Z}$, gives the desired equivalence.
This completes the proof of Lemma~\ref{discrete}.
\end{proof}

The next lemma contains  some almost trivial observations.

 \begin{lemma}\label{monoton1}
Let $N\in\mathbb{N}$, $p\in(0,\infty)$, $a\in(0,\infty]$, and $s\in[0,N]$.
For $q,u,u_0,u_1,q_0,q_1\in(0,\infty]$ with $u_0\le u_1$ and $q_0\le q_1$,
the estimates
\begin{align*}
 \|f|Y^{s,N,a}_{p,q,u_0}\|\lesssim\|f|Y^{s,N,a}_{p,q,u_1}\|\ \text{and}\
 \|f|Y^{s,N,a}_{p,q_1,u}\|\lesssim\|f|Y^{s,N,a}_{p,q_0,u}\|
\end{align*}
hold for any $f\in L_p$, where the implicit positive constants are
independent of $f$ and depend only on $d,$ $N,$ $p,$ $s,$ $a$, and the exponents
occurring in the corresponding estimate.
\end{lemma}

\begin{proof}
By H\"older's inequality, we obtain the first estimate.
From the discretization in Lemma \ref{discrete} and the monotonicity of the
$\ell_q$ quasi-norms, it follows that the second estimate holds.
This completes the proof of Lemma \ref{monoton1}.
\end{proof}

The following lemma follows from the proof of \cite[Proposition~5.12]{Ho};
we include a proof for completeness.

\begin{lemma}\label{monoton2}
Let $p\in(0,\infty)$, $q,u,a\in(0,\infty]$, and $N \in \mathbb{N}$.
If either $s\in(N,\infty)$ or $s=N$ and  $q\in(0,\infty)$, then
 $C_0^\infty \not\subset Y^{s,N,a}_{p,q,u}$.
\end{lemma}

\begin{proof}
Let $g \in C_0^\infty (\mathbb{R})$ be such that
$g(t)= e^t$ for $t\in[0,1]$ and ${\mathrm{supp}\,} g \subset B(0,2)$.
 We define
\[
 f(x):= \prod_{j=1}^d g(x_j)\, , \quad x := (x_1, \ldots, x_d)\in \mathbb{R}^d .
\]
Hence, $f\in C_0^\infty$.
Let $\nu \in \mathbb{R}^d$ be such that $|\nu|=1$.
Recall the elementary formula for the directional derivative
\[
\frac{\partial^N f}{\partial \nu^N} (\xi) = \sum_{j_1=1}^d \ldots \sum_{j_N=1}^d   \frac{\partial^N
f}{\partial \xi_{j_1} \cdots \partial \xi_{j_N}}(\xi)
 \nu_{j_1} \cdots \nu_{j_N}, \quad \xi \in \mathbb{R}^d .
\]
Let $x\in \mathbb{R}^d$ satisfy $0 \le x_i \le \frac{1}{2\sqrt{d}}$ for $i\in\{1,\ldots,d\}$. Let $h\in \mathbb{R}^d$
be chosen such that
$ 0 < \min_{i\in\{1,\ldots,d\}} h_i \le \max_{i\in\{1,\ldots,d\}} h_i \le  \frac{1}{2N\sqrt{d}}$.
We write $\nu=\frac{h}{|h|}$. Applying the mean value theorem for finite differences,
we conclude that there exists $\theta\in(0,1)$ such that
\begin{align}
|\Delta_h^N f(x)| &=   \left|\frac{\partial^N f}{\partial \nu^N} (x+ \theta Nh)  \right|\, |h|^N
\ge
\left(\sum_{j_1=1}^d \cdots \sum_{j_N=1}^d    \nu_{j_1} \cdots \nu_{j_N}\right)\,  |h|^N
\nonumber
\\
&=  (\nu_1 +\cdots + \nu_d)^N \, |h|^N \ge |h|^N .
\label{direc}
\end{align}
Integrating \eqref{direc} over the indicated cone of increments gives
\[
\left[\frac{1}{t^d}\int_{B({\bf 0},t)}|\Delta_h^N f(x)|^u\,dh\right]^{\frac{1}{u}}
\gtrsim t^N
\]
for these $x$ and any sufficiently small $t\in(0,a)$, with the usual
modification made if $u=\infty$. For $q\in(0,\infty)$, the scale integral
therefore diverges when $s\in[N,\infty)$.
If $s\in(N,\infty)$ and $q=\infty$, then the scale supremum is infinite as well.
This completes the proof of Lemma \ref{monoton2}.
\end{proof}

\subsection{Sufficient Conditions}\label{s5.2}
This subsection is to give the proof of the
sufficiency assertion in Theorem~\ref{completion-characterization}, which
follows from Proposition~\ref{coincidence} and Lemma~\ref{banach}(ii).

\begin{corollary}\label{umittel}
Let $p\in(0,\infty)$, $a,q,u\in(0,\infty]$, and $N\in\mathbb{N}$. If
\[
 s\in\left(d\max\left\{0,\frac{1}{p}-1,\frac{1}{q}-1,
                   \frac{1}{p}-\frac{1}{u},\frac{1}{q}-\frac{1}{u}\right\},N\right),
\]
then $F^s_{p,q}=Y^{s,N,a}_{p,q,u}$ with equivalent quasi-norms.
\end{corollary}
\begin{proof}
Choose $r\in(0,\min\{p,q\})$ sufficiently close to $\min\{p,q\}$ to
satisfy $s\in(d\max\{0,\frac{1}{r}-\frac{1}{u}\},N)$. Proposition
\ref{coincidence} and Lemma \ref{banach}(ii) give the assertion.
This completes the proof of Corollary \ref{umittel}.
\end{proof}

\begin{remark}
 Let us recall that the major steps in establishing those characterizations have been done
by  Kalyabin \cite{Ka1b}, Triebel \cite[Theorem~2.5.10 and Corollary~2.5.11]{Tr83}, Seeger \cite{See},
Triebel \cite[Theorem~3.5.3]{Tr92}, and Hedberg and Netrusov \cite[Theorem~1.1.14]{HN}.
\end{remark}

\section{Necessary Conditions for the General Difference Characterization}
\label{proof2}
The target of this section is to prove the necessary conditions in Theorem
\ref{completion-characterization} by grouping the arguments according
to their thresholds. In Subsection \ref{s6.1},
we give some preliminary lemmas. In Subsections \ref{prats},
we deal with the condition $s>d(\frac1p-\frac1u)$.
The condition $s>d(\frac1p-1)$ is treated in Subsection \ref{schvy}.
We consider the condition $s>d(\frac1q-\frac1u)$ in Subsection \ref{s6.4}.
In Subsection \ref{s6.5}, we show the necessity of
$s>d(\frac1q-1)$. We consider the condition $s>0$ in
Subsection \ref{indicator}. In Subsection \ref{s6.7},
we treat the condition $s<N$. Finally,
Subsection \ref{s6.8} concludes with the proof of
Theorem~\ref{completion-characterization}.

\subsection{Analytic Preliminaries}\label{s6.1}

We prepare the quasi-Banach space arguments and atomic estimates
used in the necessity proofs in this subsection.

\subsubsection*{Comparison of Quasi-Banach Spaces}

\begin{lemma}\label{quasi-banach-isomorphism}
If $X$ and $Y$ are quasi-Banach spaces and $\Lambda: X \to Y$ is
a continuous linear bijection, then there exist positive constants $a$ and $b$ such
that
$a\, \|\, x\, |X\| \le \|\, \Lambda x\, |Y\|\le b\, \|\, x\, |X\|$
for any $x\in X$.
\end{lemma}
\begin{proof}
For Banach spaces, the assertion is standard; see Rudin
\cite[Corollary~12(c), p.\,49]{Ru} and Werner \cite[Corollary~IV.3.5]{We}.
By the Aoki--Rolewicz theorem, we may equip each quasi-Banach space
with an equivalent $p$-norm for a suitable $p\in(0,1]$.
From \cite[Corollary~12(b)]{Ru} and the fact that
these norms make $X$ and $Y$ complete metrizable topological vector spaces,
we infer that the inverse of $\Lambda$ is continuous.
This completes the proof of Lemma \ref{quasi-banach-isomorphism}.
\end{proof}

We will use this lemma in a situation where we know that $X \hookrightarrow Y$, but we do not know about $X=Y$
as sets.
Using this lemma with $\Lambda$ equal to the identity
and $X=Y$, we find that the quasi-norms in $X$ and $Y$ are equivalent.
Consequently, to show that $X\subsetneqq Y$, it suffices to find a sequence
in $X$ whose $Y$ quasi-norms remain bounded while its $X$ quasi-norms tend to infinity.

We also record the closed graph theorem in the form used below;
see \cite[Section~2, p.\,1102]{KaltonQB}.

\begin{lemma}[Closed graph theorem]\label{quasi-banach-closed-graph}
Let $X$ and $Y$ be quasi-Banach spaces, and let $T:X\to Y$ be linear.
If the graph $\{(x,Tx):x\in X\}$ is closed in $X\times Y$, then $T$
is continuous.
In particular, suppose that $X$ and $Y$ are continuously embedded
into a common Hausdorff topological vector space $Z$, with the embeddings
identifying them as linear subspaces of $Z$.
If $X\subset Y$ as sets, then $X\hookrightarrow Y$.
\end{lemma}
The last assertion follows because convergence in either space implies convergence in $Z$,
so the identity map has a closed graph.

We next recall an estimate from the atomic decomposition theorem of Lizorkin--Triebel spaces.

Let $s\in\mathbb{R}$, $p\in(0,\infty)$, and $q\in(0,\infty]$.
Choose
$M\in\mathbb{N}_0\cap(\sigma_{p,q}-s,\infty)$
and a fixed function $\eta\in C_0^\infty(B({\bf 0},\frac{1}{4}))$
satisfying
\begin{equation}\label{completion-moments}
 \int_{\mathbb{R}^d}x^\beta\eta(x)\,dx=0\quad (|\beta|\le M).
\end{equation}
For $n\in\mathbb{N}_0$, let
$ \mathcal Q(n):=\{2^{-n}(k+[0,1)^d):k\in\mathbb{Z}^d\}$
be the family of dyadic cubes of edge length $2^{-n}$.
For $Q\in\mathcal Q(n)$, denote its centre by $y_Q$ and its
indicator function by ${\bf 1}_Q$.
Let $\{c_Q\}_{Q\in\bigcup_{n\in\mathbb{N}_0}\mathcal Q(n)}$ be any complex
coefficient family with only finitely many nonzero entries.
The atomic decomposition theorem (see, for instance, \cite[Section~13]{Tr97} or \cite[Theorem~1.7]{SV}) gives
\begin{align}\label{completion-atomic}
 &\left\|\sum_{n=0}^\infty\sum_{Q\in\mathcal Q(n)}
       2^{-ns}c_Q\eta(2^n(\cdot-y_Q))
       \middle|F^s_{p,q}\right\|\notag\\
 &\quad\lesssim\left\|\left(\sum_{n=0}^\infty
       \left[\sum_{Q\in\mathcal Q(n)}|c_Q|{\bf 1}_Q\right]^q
       \right)^{\frac{1}{q}}\middle|L_p\right\|.
\end{align}
Here the implicit positive constant depends only on $d,$ $s,$ $p,$ $q,$ $M$, and $\eta$;
in particular, it is independent of the coefficients and the number of nonzero terms.

From \eqref{completion-atomic} with the single nonzero
coefficient $c_Q=|Q|^{-\frac{1}{p}}$ for a cube $Q\in\mathcal Q(n)$
and from translation invariance, we deduce that
\begin{equation}\label{completion-one-atom}
 \left\|2^{-n(s-\frac{d}{p})}\eta\left(2^n(\cdot-y)\right)
       \middle|F^s_{p,q}\right\|\lesssim 1,
 \quad n\in\mathbb{N}_0\ \text{and}\ y\in\mathbb{R}^d.
\end{equation}
Here the implicit positive constant is independent of $n$ and $y$.

The following lemma excludes negative smoothness.
The limiting case $s=0$ is treated in Subsection \ref{indicator}.
\begin{lemma}\label{negative-smoothness-exclusion}
Let $s\in(-\infty,0)$, $p\in(0,\infty)$, and $q\in(0,\infty]$.
Then $F^s_{p,q}\not\subset L_p$.
\end{lemma}

\begin{proof}
Applying Lemma \ref{local-integrability-criterion} with
$s\in(-\infty,0)$, we conclude that $F^s_{p,q}$ contains a singular distribution,
which cannot be identified with an $L_p$ function.
This completes the proof of Lemma \ref{negative-smoothness-exclusion}.
\end{proof}

\subsection{Necessity of Condition \texorpdfstring{$s>d(\frac{1}{p}-\frac{1}{u})$}{s > d(1/p - 1/u)}}
\label{prats}
In this subsection,
we prove the necessity of $s>d(\frac{1}{p}-\frac{1}{u})$, building on
the arguments of Stein \cite{St} and Prats and Saksman \cite{PS}.

\begin{lemma}\label{pu}
Let $N \in \mathbb{N}$, $p\in(0,\infty)$, $q,u\in(0,\infty]$, and $s\in[0,N]$.
Then the following assertions hold.
\begin{enumerate}
\item If  $s\in(-\infty,\frac{d}{p}-\frac{d}{u}]$, then any  nontrivial compactly
supported $f \in L_u^{\mathrm{loc}}$
is not contained in $Y^{s,N,\infty}_{p,q,u}$.
\item For any $a\in(0,\infty)$ and $s\ge0$, there exist positive constants $c_1$ and $c_2$,
depending only on $d,$ $N,$ $p,$ $q,$ $u,$ $a$, and $s$, such that
$\| \, f \,| L_{u}\| \le c_1 \, \| \, f \, |Y^{s,N,a}_{p,q,u}\|$
holds  for any  $f \in Y^{s,N,a}_{p,q,u}$ with support of $f$  contained in a ball with radius $c_2$.
\end{enumerate}
\end{lemma}

\begin{proof}
\emph{Step 1.} Proof of (i).
Let $f$ be a nontrivial function in $L_u^{\mathrm{loc}}$ with support in $B({\bf 0},1)$
(the general case can be done by obvious modifications).
To obtain a lower bound, we restrict the integrals to a region where $\Delta_h^N f(x)=f(x+Nh)$.
Let $|x|>1$. We write
\[
 \Omega_0(x,t):=\left\{h\in\mathbb{R}^d:|h|<t,\ |x+Nh|<1,\ |x+\ell h|>1\right\},
\]
\[
 \Omega_1(x,t):=\left\{y\in\mathbb{R}^d:|y|<1,\ |y-x|<tN,\
 \left|x\left(1-\frac{\ell}{N}\right)+\frac{\ell}{N}y\right|>1\right\},
\]
and
\[
 \Omega_2(x):=\left\{y\in\mathbb{R}^d:|y|<1,\
 \left|x\left(1-\frac{\ell}{N}\right)+\frac{\ell}{N}y\right|>1\right\}.
\]
In these definitions, the conditions involving $\ell$ are imposed for
any $\ell\in\{1,\ldots,N-1\}$.
Temporarily we assume $q,u\in(0,\infty)$.
From Definition \ref{ypsilon} and the change of variables
$y=x+Nh$, it follows that
\begin{align*}
&\|f| Y^{s,N,\infty}_{p,q,u}\|^p\\
&\quad\ge
\int_{|x|>1} \left[ \int_{0}^\infty \frac1{t^{sq}} \left\{\frac1{t^{d}} \int_{\Omega_0 (x,t)} |f(x+ Nh)|^u \,
{dh} \right\}^{\frac{q}{u}}
\,\frac{dt}{t}\right]^{\frac{p}{q}}  \,dx
\\
&\quad= N^{-\frac{pd}{u}} \, \int_{|x|>1} \left[ \int_{0}^\infty \frac1{t^{sq}} \left\{\frac1{t^{d}} \int_{\Omega_1 (x,t)}
|f(y)|^u \, {dy} \right\}^{\frac{q}{u}}
\,\frac{dt}{t}\right]^{\frac{p}{q}}  \,dx .
\end{align*}
For $t\in(\frac{|x|+1}{N},\infty)$, the restriction
$|y-x|<tN$ in $\Omega_1(x,t)$ is automatic. By dropping this restriction
and integrating over that range of $t$, we obtain
\begin{align*}
\|f| Y^{s,N,\infty}_{p,q,u}\|^p\ge
N^{-\frac{pd}{u}}  \int_{|x|>1} \left[ \int_{y\in \Omega_2 (x)} |f(y)|^u \, {dy} \right]^{\frac{p}{u}}
\left[
\int_{\frac{|x|+1}{N}}^\infty t^{-sq} t^{-\frac{dq}{u}} \,\frac{dt}{t}\right]^{\frac{p}{q}}  \,dx .
\end{align*}
Finally, if $|x|> 2N-1$, then $B({\bf 0},1) = \Omega_2 (x)$, which results in
\begin{align*}
\|f| Y^{s,N,\infty}_{p,q,u}\|^p
&\ge   N^{-\frac{pd}{u}} \, \| f  |L_u\|^{p} \int_{|x|>2N-1}  \left[
\int_{\frac{|x|+1}{N}}^\infty t^{-sq} t^{-\frac{dq}{u}} \,\frac{dt}{t}\right]^{\frac{p}{q}}  \,dx
\\
&\gtrsim \| f |L_u\|^p \int_{|x|> 2N -1} |x|^{- (s+\frac{d}{u})p}  \,dx.
\end{align*}
If $s\in(-\infty,d(\frac{1}{p}-\frac{1}{u})]$,
then the right-hand side equals $\infty$ and the claimed
noninclusion follows. The same argument with the corresponding suprema
gives the assertion also when $u=\infty$ or $q=\infty$.

\noindent\emph{Step 2.} For (ii), choose any fixed radius $c_2\in(0,\infty)$.
If the support of $f$ lies in $B(z,c_2)$, then for
$x\in B(z,c_2)$ its $L_u$ norm is bounded by $A_{2c_2}f(x)$,
where $A_{2c_2}f$ is as in \eqref{eq:ave} with $b=2c_2$.
Integration in $x$ and Lemma \ref{local-mean-control} give
$\|f|L_u\|\lesssim \|f|Y^{s,N,a}_{p,q,u}\|$.
By translation invariance, the implicit positive constant is independent of the centre $z$.
For $u=\infty$, the corresponding essential suprema yield the same estimate.
This completes the proof of Lemma \ref{pu}.
\end{proof}

\begin{remark}
Prats and Saksman \cite[Remark~3.8, p.\,2503]{PS} used compactly
supported smooth functions to show the necessity of
$s>d(\frac1p-\frac1q)$ for first-order Stein-type difference
characterizations with $s\in(0,1)$.
The proof of Lemma \ref{pu}(i) extends this argument to general
$u$-means of differences of order $N$.
 \end{remark}

We next consider $a\in(0,\infty)$ and include the critical case
$s=d(\frac{1}{p}-\frac{1}{u})$.

\begin{theorem}\label{completion-pu-obstruction}
Let $N\in\mathbb{N}$, $p\in(0,\infty)$, $u\in(p,\infty]$, $q,a\in(0,\infty]$, and
$s\in(0,N)$ satisfy $s\in(-\infty,d(\frac{1}{p}-\frac{1}{u})]$.
Then there exists a smooth function
$f\in F^s_{p,q}\cap L_p\cap L_u^{\mathrm{loc}}$ such that
$f\notin Y^{s,N,a}_{p,q,u}$.
\end{theorem}

\begin{proof}
Choose a real, nonzero function $\eta$ as in \eqref{completion-moments}
satisfying ${\mathrm{supp}\,}\eta\subset B({\bf 0},\frac14)$ and
$\eta\ge1$ on $B({\bf 0},\delta)$ for some fixed
$\delta\in(0,\frac14)$.

Let $R_0:=\frac18\min\{a,1\}$, and choose $m_0\in\mathbb{N}$
such that $2^{-m_0}\le\frac{R_0}{4N}$.
For $j\in\mathbb{N}$, choose the dyadic radii and centres
$r_j:=2^{-m_0-\lceil 2^{jp}\rceil}$ and $y_j:=4je_1$,
where $e_1$ is the first coordinate vector, and define
\begin{equation}\label{completion-pu-bumps}
 f(x):=\sum_{j=1}^\infty c_j\eta\left(\frac{x-y_j}{r_j}\right),\quad \forall\,x\in\mathbb{R}^d,
 \quad c_j:=2^{-j}r_j^{s-\frac{d}{p}}.
\end{equation}
From \eqref{completion-one-atom}, we infer that
\[
 \left\|c_j\eta\left(\frac{\cdot-y_j}{r_j}\right)
 \middle|F^s_{p,q}\right\|
 \lesssim c_jr_j^{\frac{d}{p}-s}=2^{-j},\quad j\in\mathbb{N},
\]
where the implicit positive constant is independent of $j$.
Using this estimate, the Aoki--Rolewicz theorem, and
the completeness of $F^s_{p,q}$, we find that the series in
\eqref{completion-pu-bumps} converges in $F^s_{p,q}$.
From the local finiteness of the sum in
\eqref{completion-pu-bumps}, we deduce that its distributional limit
is the smooth function in \eqref{completion-pu-bumps}.
In particular, $f\in L_u^{\mathrm{loc}}$.
By the pairwise disjointness of the supports of the functions
$\eta(\frac{\cdot-y_j}{r_j})$ with $j\in\mathbb{N}$, we obtain
\[
 \|f|L_p\|^p
 =\|\eta|L_p\|^p\sum_{j=1}^\infty 2^{-jp}r_j^{sp}<\infty.
\]

Fix $j\in\mathbb{N}$ and $x$ with $|x-y_j|\in(2Nr_j,R_0)$.
For
$h\in B(\frac{y_j-x}{N},\frac{\delta r_j}{N}),$
we have $|x+Nh-y_j|<\delta r_j$ and, for $k\in\{0,\ldots,N-1\}$,
\begin{align*}
 |x+kh-y_j|\ge\frac{|x-y_j|}{N}-\delta r_j>\frac{r_j}{4}.
\end{align*}
Moreover, $|x+kh-y_j|\le |x-y_j|+\delta r_j<2R_0$ for
$k\in\{0,\ldots,N\}$. For $\ell\ne j$, since $|y_\ell-y_j|\ge4$,
it follows that, for $k\in\{0,\ldots,N\}$,
$|x+kh-y_\ell|\ge4-2R_0>\frac{r_\ell}{4}.$
Thus, for $k\in\{0,\ldots,N-1\}$,
\[
 f(x+kh)=0\ \text{and}\
 f(x+Nh)=c_j\eta\left(\frac{x+Nh-y_j}{r_j}\right)\ge c_j.
\]
Consequently,
\begin{equation}\label{completion-pu-difference-lower}
 \Delta_h^Nf(x)
 =\sum_{k=0}^N(-1)^{N-k}\binom Nk f(x+kh)
 =f(x+Nh)\ge c_j.
\end{equation}
Observe that, for any $t\in[2|x-y_j|,4|x-y_j|]\subset(0,a)$,
$B(\frac{y_j-x}{N},\frac{\delta r_j}{N})\subset B({\bf 0},t)$.
For $q,u\in(0,\infty)$, applying \eqref{eq:Da} together
with \eqref{completion-pu-difference-lower}, we conclude that
\begin{align}
 D_af(x)
 &\ge \left[\int_{2|x-y_j|}^{4|x-y_j|}
 \frac1{t^{sq}}\left\{\frac1{t^{d}}
 \int_{B(\frac{y_j-x}{N},\frac{\delta r_j}{N})}c_j^u\,dh
 \right\}^{\frac{q}{u}}\frac{dt}{t}\right]^{\frac1q}\nonumber\\
 &=c_j|B({\bf 0},1)|^{\frac1u}
 \left(\frac{\delta r_j}{N}\right)^{\frac{d}{u}}
 \left[\int_{2|x-y_j|}^{4|x-y_j|}
 t^{-(s+\frac{d}{u})q}\frac{dt}{t}\right]^{\frac1q}\nonumber\\
 &\sim 2^{-j}r_j^{s-\frac{d}{p}+\frac{d}{u}}
       |x-y_j|^{-s-\frac{d}{u}}
\label{completion-pu-pointwise}
\end{align}
with the usual modification made when $q=\infty$ or $u=\infty$.

If $s=d(\frac1p-\frac1u)$, integrating over the disjoint annuli
$\{x:2Nr_j<|x-y_j|<R_0\}$ yields
\[
 \|D_af|L_p\|^p
 \gtrsim \sum_{j=1}^\infty 2^{-jp}
          \log\left(\frac{R_0}{2Nr_j}\right)=\infty,
\]
because our choice of $r_j$ gives
$\log(\frac{R_0}{2Nr_j})\ge 2^{jp}\log2$.
If $s\in(-\infty,d(\frac1p-\frac1u))$, we instead integrate
\eqref{completion-pu-pointwise} over the disjoint annuli
$\{x:\frac{R_0}{2}<|x-y_j|<R_0\}$ to obtain
\[
 \|D_af|L_p\|^p
 \gtrsim \sum_{j=1}^\infty
       2^{-jp}r_j^{p(s-\frac{d}{p}+\frac{d}{u})}=\infty.
\]
Here the summands tend to infinity because
$s-\frac{d}{p}+\frac{d}{u}<0$ and
$-\log_2r_j=m_0+\lceil2^{jp}\rceil$.
Thus, $D_af\notin L_p$ in both cases, which proves $f\notin Y^{s,N,a}_{p,q,u}$.
This completes the proof of Theorem \ref{completion-pu-obstruction}.
\end{proof}

\begin{corollary}\label{nec9}
Let $d,N\in\mathbb{N}$, $p\in(0,\infty)$, $q,u\in(0,\infty]$,
and $s\in[0,N)$.
\begin{enumerate}[label=(\roman*)]
\item If $a\in(0,\infty)$ and
$s\in(-\infty,d(\frac{1}{p}-\frac{1}{u})]$, then
$Y^{s,N,a}_{p,q,u}\neq Y^{s,N,\infty}_{p,q,u}$.
\item If $s\in(-\infty,d(\frac{1}{p}-\frac{1}{u})]$, then
$F^s_{p,q}\neq Y^{s,N,\infty}_{p,q,u}$.
\item If $a\in(0,\infty)$ and
$s\in(0,d(\frac{1}{p}-\frac{1}{u})]$, then
$F^s_{p,q}\not\subset Y^{s,N,a}_{p,q,u}$.
\item If $a\in(0,\infty]$ and
$s\in(0,d(\frac{1}{p}-\frac{1}{q})]$, then
$F^s_{p,q}\not\subset X^{s,N,a}_{p,q}$.
\item If $N \le d(\frac{1}{p}-\frac{1}{u})$ then $C_0^\infty \not\subset
Y^{N,N,\infty}_{p,\infty,u}$.
\end{enumerate}
\end{corollary}
\begin{proof}
For (i), choose a nonzero $f\in C_0^\infty$.
Lemma \ref{banach}(iii) gives $f\in Y^{s,N,a}_{p,q,u}$,
whereas $f\notin Y^{s,N,\infty}_{p,q,u}$ by Lemma \ref{pu}(i).
For (ii), the same function belongs to $F^s_{p,q}$ but does not
belong to $Y^{s,N,\infty}_{p,q,u}$ by Lemma \ref{pu}(i).
Part (iii) follows from
Theorem \ref{completion-pu-obstruction}.
For (iv), from $s\in(0,d(\frac{1}{p}-\frac{1}{q})]$,
we infer that $q\in(p,\infty]$. Using
Theorem \ref{completion-pu-obstruction} with $u=q$,
we find that there exists a smooth function
$f\in F^s_{p,q}$ such that $f\notin Y^{s,N,a}_{p,q,q}$.
From the identity $Y^{s,N,a}_{p,q,q}=X^{s,N,a}_{p,q}$ in
Remark \ref{identities}(i)(e)--(g), we deduce that
$f\notin X^{s,N,a}_{p,q}$.
Part (v) is a consequence of Lemma \ref{pu}.
This completes the proof of Corollary \ref{nec9}.
\end{proof}

\begin{corollary}\label{endpoint-smooth-inclusion}
Let $N\in\mathbb{N}$, $p\in(0,\infty)$, and $u\in(0,\infty]$. Then
$C_0^\infty\subset Y^{N,N,\infty}_{p,\infty,u}$ if and only if
$N\in(d(\frac{1}{p}-\frac{1}{u}),\infty).$
\end{corollary}
\begin{proof}
Necessity follows from Corollary \ref{nec9}(v).
For sufficiency, suppose that $N\in(d(\frac{1}{p}-\frac{1}{u}),\infty)$,
and fix $f\in C_0^\infty$.
Choose $R\in[1,\infty)$ such that ${\mathrm{supp}\,} f\subset B({\bf 0},R)$,
and let $D_\infty$ be as in \eqref{eq:Da} with $s=N$ and $q=\infty$.
By Taylor's formula and the boundedness of the derivatives
of $f$ of order $N$, we obtain $|\Delta_h^Nf(x)|\lesssim |h|^N$ for any
$x,h\in\mathbb{R}^d$, where the implicit positive constant is independent of $x$ and $h$.
From \eqref{eq:Da}, it follows that
$D_\infty f$ is uniformly bounded on $\mathbb{R}^d$.

Fix $x\in\mathbb{R}^d$ with $|x|\ge2R$.
Using the support condition and
$|x+kh|\ge |x|-N|h|>R$ for $|h|<\frac{|x|}{2N}$ and
$k\in\{0,\ldots,N\}$, we find that $\Delta_h^Nf(x)=0$
when $|h|<\frac{|x|}{2N}$.
It remains to consider $t\ge \frac{|x|}{2N}$.
For $u\in(0,\infty)$, from the expansion of the difference
and the change of variables $y=x+kh$, we infer that, for any
$t\in(0,\infty)$,
\begin{align*}
 \int_{|h|<t}|\Delta_h^Nf(x)|^u\,dh
 \lesssim\sum_{k=1}^N\frac1{k^{d}}
       \int_{|y-x|<kt}|f(y)|^u\,dy\lesssim\|f|L_u\|^u.
\end{align*}
Consequently,
\begin{align*}
 D_\infty f(x)\lesssim\|f|L_u\|
       \sup_{t\ge\frac{|x|}{2N}}\frac1{t^{N+\frac{d}{u}}}
       \lesssim\frac{\|f|L_u\|}{|x|^{N+\frac{d}{u}}},
\end{align*}
where the implicit positive constants are independent of $x$.
For $u=\infty$, applying \eqref{eq:Da} with
$|\Delta_h^Nf(x)|\le2^N\|f|L_\infty\|$, we obtain the same bound for
$D_\infty f(x)$ with $\frac{1}{u}=0$.
From $p(N+\frac{d}{u})\in(d,\infty)$, we deduce that
\[
 \int_{|x|\ge2R}|D_\infty f(x)|^p\,dx
 \lesssim\|f|L_u\|^p
       \int_{2R}^\infty \,\frac{dr}{r^{1+p(N+\frac{d}{u})-d}}<\infty.
\]
By combining the estimates on $B({\bf 0},2R)$ and its complement,
we conclude that $D_\infty f\in L_p$.
Since $f\in L_p$, it follows that
$f\in Y^{N,N,\infty}_{p,\infty,u}$.
This completes the proof of Corollary \ref{endpoint-smooth-inclusion}.
\end{proof}

\begin{remark}
For $N=1$ and
$s\in(\sigma_p,\min\{1,\frac{d}{p}-\frac{d}{q}\})$,
Stein's argument \cite{St} gives a simpler proof of
Corollary \ref{nec9}(iv).
Choose $\alpha\in(\frac{d}{q},\frac{d}{p}-s)$, and let
$f_\alpha(x):=|x|^{-\alpha}\psi(x)$ for any $x\in\mathbb{R}^d\setminus\{{\bf 0}\}$, where
$\psi\in C_0^\infty$ equals one near the origin.
By \cite[Lemma~2.3.1/1]{RS} with
$s\in(\sigma_p,\infty)$ and $\alpha<\frac{d}{p}-s$, we conclude that
$f_\alpha\in F^s_{p,q}$.
Choose $\varepsilon\in(0,1)$ such that $4\varepsilon<a$ and
$\psi=1$ on $B({\bf 0},\varepsilon)$.
For $|x|\in(\varepsilon,2\varepsilon)$, note that
$B(-x,\frac{\varepsilon}{4})\subset B({\bf 0},a)$.
Restricting the integral to this ball and changing variables $y=x+h$
gives, for $q\in(0,\infty)$,
\[
 \int_{|h|<a}\frac{|f_\alpha(x+h)-f_\alpha(x)|^q}{|h|^{d+sq}}\,dh
 \gtrsim \int_{|y|<\frac{\varepsilon}{4}}
       \left|\frac1{|y|^{\alpha}}-f_\alpha(x)\right|^q\,dy=\infty,
\]
becuase $\alpha q>d$. For $q=\infty$, the corresponding essential
supremum is infinite because $\alpha\in(0,\infty)$.
Thus, $f_\alpha\notin X^{s,1,a}_{p,q}$.
\end{remark}

\subsection{Necessity of Condition \texorpdfstring{$s>d(\frac{1}{p}-1)$}{s > d(1/p - 1)}}
\label{schvy}

This subsection establishes the necessity of $s>d(\frac{1}{p}-1)$.
Lemma \ref{local-integrability-criterion} and the fact
that $Y^{s,N,a}_{p,q,u}$ consists of functions yield the following corollary.

\begin{corollary}\label{nec5}
  Let $N \in \mathbb{N}$ and  $a,u\in(0,\infty]$.
Let either $p\in(0,1)$,  $q\in(0,\infty]$, and $s\in[0,d(\frac{1}{p}-1))$
or $p\in[1,\infty)$,  $q\in(2,\infty]$, and $s=0$.
Then  $F^s_{p,q}$ is not a subset of $Y^{s,N,a}_{p,q,u}$.
\end{corollary}

We now consider the critical case $s=d(\frac{1}{p}-1)$ with
$p\in(0,1)$.

\begin{theorem}\label{completion-sigma-p}
Let $N\in\mathbb{N}$, $p\in(0,1)$, $q,a\in(0,\infty]$, and
$\sigma_p=d(\frac{1}{p}-1)\in(0,N)$.
If $u\in(0,1)$, then
$Y^{\sigma_p,N,a}_{p,q,u}\not\subset F^{\sigma_p}_{p,q}$.
If $u\in[1,\infty]$, then
$F^{\sigma_p}_{p,q}\not\subset Y^{\sigma_p,N,a}_{p,q,u}$.
\end{theorem}

\begin{proof}
Since $u\in[1,\infty]$ implies $p<u$ and
$\sigma_p\le d(\frac{1}{p}-\frac{1}{u})$, from Theorem
\ref{completion-pu-obstruction} it follows that the asserted noninclusion holds.

Suppose $u\in(0,1)$. Let $D_\infty$ be as in \eqref{eq:Da}
with $s=\sigma_p$. Choose a nonnegative
$\phi\in C_0^\infty(B({\bf 0},\frac18))$ with $\int_{\mathbb{R}^d}\phi=1$, and let
$f_m(\cdot):=2^{md}\phi(2^m\cdot)$ with $m\in\mathbb{N}$.
We first claim that $D_\infty\phi\in L_p$.
By Taylor's formula and the boundedness of $\phi$ and its derivatives of order $N$,
we find that $|\Delta_h^N\phi(x)|\lesssim\min\{|h|^N,1\}$
for any $x,h\in\mathbb{R}^d$.
From \eqref{eq:Da} and $\sigma_p\in(0,N)$, we infer that,
for $q\in(0,\infty)$,
\begin{align}\label{eq:inner-bound}
 D_\infty\phi(x)
 \lesssim \left[\int_0^1\frac1{t^{(\sigma_p-N)q}}\,\frac{dt}{t}
             +\int_1^\infty \frac1{t^{\sigma_p q}}\,\frac{dt}{t}\right]^{\frac1q}
 <\infty,
\end{align}
where the implicit positive constant is independent of $x$.
For $q=\infty$, the supremum of
$t^{-\sigma_p}\min\{t^N,1\}$ over $t\in(0,\infty)$ gives
$D_\infty\phi(x)\lesssim1$ uniformly in $x\in\mathbb{R}^d$.

Note that, for $|x|\ge2$ and $|h|<\frac{|x|}{2N}$,
$|x+kh|\ge |x|-N|h|>\frac{|x|}{2}\ge1$ for
$k\in\{0,\ldots,N\}$. The support condition ${\mathrm{supp}\,}\phi\subset B({\bf 0},1)$ implies that
\[
 \Delta_h^N\phi(x)=0,
 \quad \forall\,|x|\ge2\ \text{and}\ |h|<\frac{|x|}{2N}.
\]
Using the difference formula and the changes of variables
$y=x+kh$, with $\phi(x)=0$ for $|x|\ge2$, we obtain
\begin{align*}
 \int_{|h|<t}|\Delta_h^N\phi(x)|^u\,dh
 &\lesssim \sum_{k=1}^N\int_{|h|<t}|\phi(x+kh)|^u\,dh\\
 &=\sum_{k=1}^N\frac1{k^{d}}\int_{|y-x|<kt}|\phi(y)|^u\,dy
 \lesssim \|\phi|L_u\|^u.
\end{align*}
Consequently, for $|x|\ge2$ and $q\in(0,\infty)$,
\[
 D_\infty\phi(x)
 \lesssim \left[\int_{\frac{|x|}{2N}}^\infty
       \frac1{t^{(\sigma_p+\frac{d}{u})q}}\frac{dt}{t}\right]^{\frac1q}
 \lesssim \frac1{|x|^{\sigma_p+\frac{d}{u}}}.
\]
For $q=\infty$, the same bound follows from the corresponding supremum.
Since $p(\sigma_p+\frac{d}{u})=d(1-p+\frac{p}{u})>d$,
\[
 \int_{|x|\ge2}|D_\infty\phi(x)|^p\,dx
 \lesssim \int_2^\infty \,\frac{dr}{r^{1+(\sigma_p+\frac{d}{u})p-d}}<\infty.
\]
Together with the uniform bound \eqref{eq:inner-bound} on $B({\bf 0},2)$, this proves the claim.
Changing variables in \eqref{eq:Da} gives
$D_\infty f_m(\cdot)=2^{m(d+\sigma_p)}D_\infty\phi(2^m\cdot)$,
and hence $\|D_\infty f_m|L_p\|
 =2^{m(d+\sigma_p-\frac{d}{p})}\|D_\infty\phi|L_p\|.$
The identities $d+\sigma_p-\frac{d}{p}=0$ and
$\|f_m|L_p\|=2^{-m\sigma_p}\|\phi|L_p\|$ imply
\begin{equation}\label{completion-sigma-p-Y}
 \sup_{m\in\mathbb{N}}\|f_m|Y^{\sigma_p,N,a}_{p,q,u}\|
 \le\sup_{m\in\mathbb{N}}\|f_m|Y^{\sigma_p,N,\infty}_{p,q,u}\|<\infty.
\end{equation}

From the lower bound in
\cite[Proof of Theorem~2.2, Step~2, pp.\,150--151]{SV}
and the definition of $f_m$, we deduce that
\begin{equation}\label{completion-sigma-p-F}
 \|f_m|F^{\sigma_p}_{p,q}\|^p\gtrsim m,\quad m\in\mathbb{N},
\end{equation}
where the implicit positive constant is independent of $m$.
For $q\in(0,p)$, \eqref{completion-sigma-p-F} follows from
\cite[Proof of Theorem~2.3, Step~2, p.\,152]{SV}.
By Lemma \ref{emb1}(ii) and Definition \ref{ypsilon},
we conclude that
both quasi-Banach spaces embed continuously into $L_p$.
If $Y^{\sigma_p,N,a}_{p,q,u}\subset F^{\sigma_p}_{p,q}$,
then Lemma \ref{quasi-banach-closed-graph} would yield
$\|f|F^{\sigma_p}_{p,q}\|
 \lesssim \|f|Y^{\sigma_p,N,a}_{p,q,u}\|$
for any $f\in Y^{\sigma_p,N,a}_{p,q,u}.$
Applying this estimate to $f_m$ contradicts
\eqref{completion-sigma-p-Y} and \eqref{completion-sigma-p-F}.
Therefore, $Y^{\sigma_p,N,a}_{p,q,u}\not\subset F^{\sigma_p}_{p,q}$.
This completes the proof of Theorem \ref{completion-sigma-p}.
\end{proof}

\subsection{Necessity of Condition \texorpdfstring{$s>d(\frac{1}{q}-\frac{1}{u})$}{s > d(1/q - 1/u)}}\label{s6.4}

In this subsection, we show the necessity of $s>d(\frac{1}{q}-\frac{1}{u})$
by adapting the random constructions of Christ and Seeger.
For $u=\infty$, Christ and Seeger \cite[Theorem~1.3]{CS1} established the necessity of
$s>\frac{d}{q}$ for characterizations by pointwise moduli
of smoothness. In our notation, their result gives
\[
 F^s_{p,q}\not\subset Y^{s,N,1}_{p,q,\infty},
 \quad p\in(0,\infty),\ q\in(0,p),\ \text{and}\ s\in\left(\frac{d}{p},\frac{d}{q}\right]\cap(0,N).
\]
They also quantified the failure of the corresponding quasi-norm
estimate in terms of the Fourier support. At
$s=\frac{d}{q}\in(0,N)$, with $D_1$ as in \eqref{eq:Da} and
$u=\infty$, they proved, for sufficiently large $v$,
\[
 \sup_{\genfrac{}{}{0pt}{}{f\in F^s_{p,q},\ \|f|F^s_{p,q}\|\le1}
                  {{\mathrm{supp}\,}\mathcal{F} f\subset\{\xi\in\mathbb{R}^d:|\xi|\le v\}}}
       \|D_1f|L_p\|
 \gtrsim (\log\log v)^{\frac{1}{q}}.
\]
The matching upper bound holds for $q\in(0,1]$; for $q\in(1,p)$,
they obtained an upper bound of order $\log\log v$.
They also indicated an extension to finite $u$-means in
\cite[Section~6.2, Final Remark]{CS1}. We refer to \cite{Ho} for further details.

After selecting a sparse family of dyadic cubes by means of independent
Bernoulli random variables, Christ and Seeger convolved the indicator
functions of these cubes with kernels whose Fourier supports lie in
separated annuli. Using the sparsity of the selection and the Fourier
support conditions, they obtained an upper bound for the expectation of
the $p$-th power of the $F^s_{p,q}$ quasi-norm.
To estimate the difference expression from below, they summed the
contributions over annuli in the spatial variable and use the decay of
the kernels and the separation of scales to bound the remaining terms;
see \cite[Sections~2 and~6.2]{CS1}.

To treat finite $u$-means directly, we retain the random selection of
dyadic cubes and use compactly supported smooth atoms with independent
random signs. For a selected atom, we can choose a ball of increments
$h$ such that $x+Nh$ lies
where the atom has a positive lower bound, whereas
$x,x+h,\ldots,x+(N-1)h$ lie outside its support. Its difference of order $N$
then equals its value at $x+Nh$ throughout that ball.
This gives both a lower bound and an explicit measure for the
increments contributing to the $u$-mean.

\begin{theorem}\label{completion-q-obstruction}
Let $N\in\mathbb{N}$, $p\in(0,\infty)$, $q\in(0,p]$, $u\in(q,\infty]$,
$a\in(0,\infty]$, and $s\in(0,N)$. If
$s\in(-\infty,d(\frac{1}{q}-\frac{1}{u})]$,
then
$F^s_{p,q}\not\subset Y^{s,N,a}_{p,q,u}$.
\end{theorem}

\begin{proof}
We shall construct a sequence of smooth functions $f_W$ such that
\[
 \mathbb E\|f_W|F^s_{p,q}\|^p\lesssim 1,\quad
 \mathbb E\|D_af_W|L_p\|^p\to\infty
 \quad\text{as }W\to\infty,
\]
where $D_a$ is defined in \eqref{eq:Da}.
Here $\mathbb E$ denotes expectation on the probability space introduced in Step~1 below.
Choose a real function $\eta$ as in the proof of
Theorem~\ref{completion-pu-obstruction}.

\noindent\emph{Step 1.} First fix $J\in\mathbb{N}$ such that
$2^J\ge4\max\{\sqrt d,N\}$.  For any integer $W\ge4J$, let $L:=2^{Wd}$ and
$\alpha:=L^{-1}\in(0,1)$. Fix such a $W$,
choose $n_1\in\mathbb{N}$ such that
$2^{W-n_1+3}<\min\{a,\frac{1}{16}\}$, and let
$n_k:=n_1+(k-1)(W+10)$ for $k\in\{1,\ldots,L\}$.
For $k\in\{1,\ldots,L\}$, write
$\mathcal Q_k:=\{Q\in\mathcal Q(n_k):Q\subset[0,1)^d\}$, and,
for $Q\in\mathcal{Q}_k$, let $\theta_{k,Q}$ be independent Bernoulli random
variables satisfying $\mathbb{P}(\theta_{k,Q}=1)=\alpha$ and $\mathbb{P}(\theta_{k,Q}=0)=1-\alpha$.
Moreover, let $\varepsilon_{k,Q}$ be independent Rademacher random variables,
also independent of the above
Bernoulli random variables. All these random variables are defined on a
common probability space $(\Omega,\mathcal A,\mathbb P)$.
For any $x\in\mathbb R^d$, consider
\begin{equation}\label{completion-random-sum}
 f_W(x):=\sum_{k=1}^L2^{-n_ks}
       \sum_{Q\in\mathcal Q_k}\varepsilon_{k,Q}\theta_{k,Q}
                \eta(2^{n_k}(x-y_Q)),
\end{equation}
where $y_Q$ denotes the centre of $Q$.
For fixed $x\in[0,1)^d$, denote by $Q_k(x)$ the unique cube in $\mathcal Q_k$
 containing $x$. Hence the random variable
\[
 S(x):=\sum_{k=1}^L\sum_{Q\in\mathcal Q_k}\theta_{k,Q}{\bf 1}_Q(x)
      =\sum_{k=1}^L\theta_{k,Q_k(x)}
\]
is the sum of $L$ independent Bernoulli random variables.
Independence and $L\alpha=1$ give
\[
 \mathbb E e^{S(x)}
 =\prod_{k=1}^L\mathbb E e^{\theta_{k,Q_k(x)}}
 =[1+\alpha(e-1)]^L
 \le e^{L\alpha(e-1)}=e^{e-1},
\]
where we used $1+z\le e^z$ for $z\ge0$.
Since $z^{\frac{p}{q}}\lesssim e^z$ for $z\ge0$, it follows that
$\mathbb E[S(x)^{\frac{p}{q}}]\lesssim 1$, uniformly in $x$ and $W$.

We now apply \eqref{completion-atomic} with
$c_Q=\varepsilon_{k,Q}\theta_{k,Q}$ at the levels $n_k$ and zero
coefficients at the other levels. The conditions $|\varepsilon_{k,Q}|=1$ and
$\theta_{k,Q}\in\{0,1\}$, together with disjointness of the cubes at a fixed level, imply
\[
 \sum_{k=1}^L
 \left[\sum_{Q\in\mathcal Q_k}
       |\varepsilon_{k,Q}\theta_{k,Q}|{\bf 1}_Q(x)\right]^q
 =S(x),\quad x\in[0,1)^d.
\]
Taking the $p$-th power in \eqref{completion-atomic} and applying Tonelli's theorem
give
\begin{equation}\label{completion-random-upper}
 \mathbb E\|f_W|F^s_{p,q}\|^p
 \lesssim \mathbb E\int_{[0,1)^d}S(x)^{\frac{p}{q}}\,dx
 =\int_{[0,1)^d}\mathbb E[S(x)^{\frac{p}{q}}]\,dx
 \lesssim 1.
\end{equation}

\noindent\emph{Step 2.} Restrict $x$ to $I:=[\frac{1}{4},\frac{3}{4}]^d$.
Use the integer $J$ fixed in Step~1. The assumption $W\ge4J$ ensures that the range
$J\le j\le W-J$ contains $W-2J+1\ge\frac{W}{2}$ integers $j$.
Fix $k\in\{1,\ldots,L\}$ and $j\in\{J,\ldots,W-J\}$.
Write $r:=2^{-n_k}$, and define
\[
 \mathcal S_{k,j}(x):=
 \{Q\in\mathcal Q_k:2^jr\le|y_Q-x|<2^{j+1}r\}.
\]
Clearly,
$\#\mathcal S_{k,j}(x)\sim 2^{jd}$ uniformly in $x$, $k$, and $j$.
For $Q\in\mathcal S_{k,j}(x)$, define the event $E_Q\in\mathcal A$ by
\begin{align*}
 E_Q:=\{\omega\in\Omega:\ &\theta_{k,Q}(\omega)=1,\ \theta_{k,Q'}(\omega)=0
 \text{ for any }Q'\in\mathcal S_{k,j}(x)\setminus\{Q\}\}.
\end{align*}
Note that these events are pairwise disjoint and satisfy
$\mathbb P(E_Q)=\alpha(1-\alpha)^{\#\mathcal S_{k,j}(x)-1}\gtrsim \alpha$,
because $\alpha\#\mathcal S_{k,j}(x)\lesssim 1$,
where the implicit positive constants depend only on $d$.

Let $Q\in \mathcal{S}_{k,j}(x)$, $t\in[2^{j+2}r,2^{j+3}r]$, and
$H_{Q,x}:=B(\frac{y_Q-x}{N},\frac{\delta r}{2N})$.
Then, for $h\in H_{Q,x}$,
$|h|\le\frac{2^{j+1}r}{N}+\frac{\delta r}{2N}<t$
and, for $\ell\in\{0,\ldots,N-1\},$
$|x+\ell h-y_Q|\ge\frac{2^jr}{N}-\frac{\delta r}{2}>\frac{r}{4},$
where the last inequality follows from $2^j\ge2^J\ge4N$ and
$\delta\in(0,\frac14)$.
Since $\eta\ge1$ on $B({\bf 0},\delta)$ and
${\mathrm{supp}\,}\eta\subset B({\bf 0},\frac14)$, from these inequalities it follows that
\[
 \Delta_h^N\left[\eta\left(\frac{\,\cdot-y_Q}{r}\right)\right](x)
 =\eta\left(\frac{x+Nh-y_Q}{r}\right)\ge1,
 \quad h\in H_{Q,x}.
\]
For fixed $x,k,Q$, define functions of $h$ by
\begin{align}\label{eq:vR}
 v(h):=2^{-n_ks}\Delta_h^N[\eta(2^{n_k}(\,\cdot-y_Q))](x)
 \ \text{and}\ R(h):=\Delta_h^Nf_W(x)-\varepsilon_{k,Q}v(h).
\end{align}
By the inclusion $H_{Q,x}\subset B({\bf 0},t)$ and
the identity
$|H_{Q,x}|=|B({\bf 0},1)|(\frac{\delta r}{2N})^d$, we obtain
\begin{equation}\label{completion-v-lower}
 t^{-\frac d u}\|v|L_u(B({\bf 0},t))\|
 \gtrsim 2^{-n_ks}\left(\frac rt\right)^{\frac d u}.
\end{equation}
With $x,k,j,t$
fixed, write
\[
 Z:=\left[\frac1{t^{s}}\left\{\frac1{t^{d}}\int_{|h|<t}
              |\Delta_h^Nf_W(x)|^u\,dh\right\}^{\frac{1}{u}}\right]^q.
\]
First fix all random variables except $\varepsilon_{k,Q}$, and denote
averaging over its two equally likely values by
$\mathbb E_{\varepsilon_{k,Q}}$.
From the linearity of the difference operator, we infer
that the $(k,Q)$ term in \eqref{completion-random-sum} contributes
$\varepsilon_{k,Q}\theta_{k,Q}v(h)$ to $\Delta_h^Nf_W(x)$.
Using $\theta_{k,Q}=1$ on $E_Q$, we find that
subtracting $\varepsilon_{k,Q}v(h)$ in \eqref{eq:vR} cancels this term.
Thus, on $E_Q$, both $R(h)$ and $v(h)$ are fixed under this averaging $\mathbb E_{\varepsilon_{k,Q}}$ and
$\Delta_h^Nf_W(x)$ takes the values $R(h)+v(h)$ and $R(h)-v(h)$.
If $v,R\in L_u(B({\bf 0},t))$, the quasi-triangle inequality implies
\begin{equation}\label{completion-sign}
 \frac{1}{2}\left[\|R+v|L_u(B({\bf 0},t))\|^q+\|R-v|L_u(B({\bf 0},t))\|^q\right]
 \gtrsim \|v|L_u(B({\bf 0},t))\|^q.
\end{equation}
Indeed, with $\rho:=\min\{1,u\}$, the identity
$2v=(R+v)-(R-v)$ gives
\[
 2^\rho\|v|L_u(B({\bf 0},t))\|^\rho
 \le\|R+v|L_u(B({\bf 0},t))\|^\rho+\|R-v|L_u(B({\bf 0},t))\|^\rho.
\]
From \eqref{eq:vR}, \eqref{completion-sign}, and \eqref{completion-v-lower},
we deduce that, on $E_Q$,
\[
\begin{aligned}
 \mathbb E_{\varepsilon_{k,Q}}Z
 &=\frac{t^{-q(s+\frac{d}{u})}}{2}
   \left[\|R+v|L_u(B({\bf 0},t))\|^q
        +\|R-v|L_u(B({\bf 0},t))\|^q\right]\\
 &\gtrsim t^{-q(s+\frac{d}{u})}\|v|L_u(B({\bf 0},t))\|^q
 \gtrsim t^{-sq}2^{-n_ksq}\left(\frac{r}{t}\right)^{\frac{dq}{u}}.
\end{aligned}
\]
Since $E_Q$ depends only on the Bernoulli variables, it follows that its indicator
is unchanged by this averaging. Taking expectation over the remaining
random variables therefore yields
\begin{align*}
 \mathbb E[{\bf 1}_{E_Q}Z]
 =\mathbb E\left[{\bf 1}_{E_Q}
                    \mathbb E_{\varepsilon_{k,Q}}Z\right]\gtrsim \mathbb P(E_Q)\,t^{-sq}2^{-n_ksq}
                    \left(\frac{r}{t}\right)^{\frac{dq}{u}}.
\end{align*}
By summing the last estimate over the pairwise disjoint events $E_Q$,
$Q\in\mathcal S_{k,j}(x)$ and using $Z\ge0$, we conclude that
\begin{align}\label{completion-shell-lower}
 &\mathbb E\left\{\left[
 \frac1{t^{s}}\left\{\frac1{t^{d}}\int_{|h|<t}|\Delta_h^Nf_W(x)|^u\,dh
       \right\}^{\frac{1}{u}}\right]^q\right\}\notag\\
 &\quad\ge\sum_{Q\in\mathcal S_{k,j}(x)}\mathbb E[{\bf 1}_{E_Q}Z]
 \gtrsim \sum_{Q\in\mathcal S_{k,j}(x)}\mathbb P(E_Q)
             t^{-sq}2^{-n_ksq}\left(\frac{r}{t}\right)^{\frac{dq}{u}}\notag\\
 &\quad\gtrsim \alpha\,2^{j[d-q(s+\frac{d}{u})]}.
\end{align}
In the last step we used $\mathbb P(E_Q)\gtrsim \alpha$,
$\#\mathcal S_{k,j}(x)\gtrsim 2^{jd}$, $r=2^{-n_k}$, and
$t\in[2^{j+2}r,2^{j+3}r]$.

Since, as $(k,j)$ varies, the intervals $[2^{j+2}r,2^{j+3}r]$ have disjoint interiors
 and lie in $(0,a)$, integrating
\eqref{completion-shell-lower} yields
\begin{equation}\label{completion-random-lower-q}
 \mathbb E\int_I|D_af_W(x)|^q\,dx
 \gtrsim L\alpha\sum_{j=J}^{W-J}2^{j[d-q(s+\frac{d}{u})]}.
\end{equation}
From H\"older's inequality with $\frac{p}{q}\ge1$ and from
\eqref{completion-random-lower-q}, it follows that
\begin{align}
 \mathbb E\|D_af_W|L_p\|^p
 &\ge \mathbb E\int_I|D_af_W(x)|^p\,dx\nonumber\\
 &\ge |I|^{1-\frac{p}{q}}
       \mathbb E\left[\left\{\int_I|D_af_W(x)|^q\,dx\right\}^{\frac{p}{q}}\right]\nonumber\\
 &\ge |I|^{1-\frac{p}{q}}
       \left[\mathbb E\int_I|D_af_W(x)|^q\,dx\right]^{\frac{p}{q}}
 \gtrsim \left(\sum_{j=J}^{W-J}
                  2^{j[d-q(s+\frac{d}{u})]}\right)^{\frac{p}{q}},
\label{completion-random-lower-p}
\end{align}
where we used $L\alpha=1$ and $|I|=2^{-d}$ and where the implicit positive
constant is independent of $W$. The inequality $d-q(s+\frac{d}{u})\ge0$
therefore implies that the right-hand side tends to infinity.

If $s\in(-\infty,\sigma_p)$, Corollary \ref{nec5} already gives the assertion.
Therefore, it remains to consider $s\in[\sigma_p,\infty)\cap(0,N)$.
Using (ii) and (iii) of Lemma \ref{emb1} and using Definition \ref{ypsilon},
we obtain continuous embeddings of $F^s_{p,q}$ and $Y^{s,N,a}_{p,q,u}$ into $L_p$.
Suppose that $F^s_{p,q}\subset Y^{s,N,a}_{p,q,u}$.
From Lemma \ref{quasi-banach-closed-graph}, we infer that
\[
 \|f|Y^{s,N,a}_{p,q,u}\|
 \lesssim \|f|F^s_{p,q}\|,
 \quad f\in F^s_{p,q}.
\]
Applying this estimate to $f_W$ defined in \eqref{completion-random-sum},
taking expectations, and using \eqref{completion-random-upper}
contradict \eqref{completion-random-lower-p}. Thus,
$F^s_{p,q}\not\subset Y^{s,N,a}_{p,q,u}$. This completes the proof of Theorem
\ref{completion-q-obstruction}.
\end{proof}

\subsection{Necessity of Condition \texorpdfstring{$s>d(\frac{1}{q}-1)$}{s > d(1/q - 1)}}\label{s6.5}

We next show the necessity of $s>d(\frac{1}{q}-1)$ using
Netrusov classes and the sparse random constructions of
Christ and Seeger \cite{CS1}.

\begin{theorem}\label{nec-sigma-q-netrusov}
Let $p\in(0,\infty)$, $q\in(0,\min\{p,1\})$, $r\in(0,q)$, and
$s\in(\sigma_p,\sigma_q].$
Then
$F^s_{p,q}\subsetneqq FL^s_{p,q,r}$.
\end{theorem}

\begin{proof}
Let $f\in F^s_{p,q}$. By (ii) and (iii) of Lemma~\ref{emb1},
we find that $f\in L_{\max\{1,p\}}$. For $j\in\mathbb{N}_0$, let
$f_j:=\mathcal{F}^{-1}[\varphi_j\mathcal{F} f]$. The support conditions on $\varphi_j$ give
${\mathrm{supp}\,}\mathcal{F} f_j\subset B({\bf 0},2^{j+1})$. From $\sum_{j=0}^M\varphi_j(\cdot)=\varphi_0(2^{-M}\cdot)$ and the approximation
of the identity used in the proof of Lemma~\ref{emb10}, we deduce that
$\sum_{j=0}^M f_j\to f$ in $L_{\max\{1,p\}}$ as $M\to\infty$.
By H\"older's inequality on bounded sets, we obtain the convergence in
$L_r^{\mathrm{loc}}$, because $r\in(0,1)$. Thus, $\{f_j\}_{j=0}^\infty$
is an admissible representation of $f$ in Definition~\ref{def-ne}
and
\begin{equation}\label{nec-sigma-q-FL-upper}
 \|f|FL^s_{p,q,r}\|
 \leq \|f|F^s_{p,q}\|.
\end{equation}
We shall construct functions $f^{(m)}$ such that
\[
 \|f^{(m)}|FL^s_{p,q,r}\|\lesssim 1\ \text{and}\
 \|f^{(m)}|F^s_{p,q}\|\to\infty
 \quad\text{as }m\to\infty.
\]

\noindent\emph{Step 1.} For $m\in\mathbb{N}$, let $L:=2^{md}$ and
$\alpha:=L^{-1}$. Choose $k_1,\ldots,k_L\in\mathbb{N}$ such that
$k_{i+1}\ge k_i+m+2$ for $i\in\{1,\ldots,L-1\}$, and let
$n_i:=k_i+m$. Thus, the intervals $\{[k_i,n_i]\}_{i=1}^{L-1}$ are pairwise disjoint.
Choose $\eta\in\mathcal{S}$ such that
\[
 {\mathrm{supp}\,}\mathcal{F}\eta\subset B({\bf 0},2^{-10})
 \ \text{and}\ A:=\int_{\mathbb{R}^d}\eta(x)\,dx\neq0.
\]
For $n\in\mathbb{N}$ and $y\in\mathbb{R}^d$, write
$a_{n,y}(\cdot):=\eta(2^n(\cdot-y))$.
For $i\in\{1,\ldots,L\}$, let
$\mathcal Q_i:=\{Q\in\mathcal Q(k_i):Q\subset[0,1)^d\}$.
For $Q\in\mathcal Q_i$, let $y_{i,Q}$ be the centre of a dyadic subcube
of $Q$ with edge length $2^{-n_i}$ and let $\varepsilon_{i,Q}\in\{-1,1\}$.
For $x\in\mathbb{R}^d$, define
\begin{equation}\label{nec-sigma-q-sparse-blocks}
 f_i(x):=2^{-n_i s}
 \sum_{Q\in\mathcal Q_i}
 \varepsilon_{i,Q}\,a_{n_i,y_{i,Q}}(x)\ \text{and}\
 f^{(m)}(x):=\sum_{i=1}^L f_i(x).
\end{equation}
To apply Definition~\ref{def-ne}, consider the sequence $\{g_j\}_{j\ge0}$ given by
\[
 g_j:=\begin{cases}
 f_i,&j=n_i\ \text{and}\ i\in\{1,\ldots,L\},\\
 0,&j\notin\{n_1,\ldots,n_L\}.
 \end{cases}
\]
The definition gives $f^{(m)}=\sum_{j=0}^\infty g_j$. Since only finitely
many terms are nonzero and each belongs to $\mathcal{S}$, it follows that
the sum converges in $L_r^{\mathrm{loc}}$ and the expression in
\eqref{ws-11} is finite.
Moreover,
\[
 {\mathrm{supp}\,}\mathcal{F} g_{n_i}={\mathrm{supp}\,}\mathcal{F} f_i
 \subset B({\bf 0},2^{n_i-10})
 \subset B({\bf 0},2^{n_i+1}),
 \quad i\in\{1,\ldots,L\},
\]
and the zero terms also satisfy \eqref{ws-12}.
Thus, this sequence satisfies the requirements of Definition~\ref{def-ne}, giving
\[
 \|f^{(m)}|FL^s_{p,q,r}\|
 \le\left\|\left(\sum_{i=1}^L2^{n_i sq}|f_i|^q\right)^{\frac{1}{q}}
       \middle|L_p\right\|.
\]

\noindent\emph{Step 2.} Since $q\in(0,1)$ and $|\varepsilon_{i,Q}|=1$,
\eqref{nec-sigma-q-sparse-blocks} gives, for $x\in\mathbb R^d$,
\begin{equation}\label{nec-sigma-q-sparse-H}
 \sum_{i=1}^L2^{n_i sq}|f_i(x)|^q
 \le H(x):=\sum_{i=1}^L H_i(x),
\end{equation}
where $H_i(x):=\sum_{Q\in\mathcal Q_i}|a_{n_i,y_{i,Q}}(x)|^q$.
We now choose $y_{i,Q}$ uniformly from the centres of the $L$ dyadic
subcubes of $Q$ with edge length $2^{-n_i}$, independently for distinct
pairs $(i,Q)$. Thus, each such centre is chosen with probability $\alpha$.
Let $\mathbb E$ denote the expectation on the probability space of these
choices.

Next, we claim that $\mathbb E\int_{\mathbb{R}^d}H(x)^{\frac{p}{q}}\,dx\lesssim 1$.
For a dyadic cube $R$, denote its centre by $y_R$. By the rapid decay of
$\eta$, we conclude that
\[
 H_i(x)\le\sum_{R\in\mathcal Q(n_i)}
 \left|\eta(2^{n_i}(x-y_R))\right|^q\le c_1,
 \quad x\in\mathbb{R}^d,
\]
where $c_1\in[1,\infty)$ is independent of $i$, $m$, and the centres.
Moreover, with $w(x):=(1+|x|)^{-d-1}$, an elementary calculation gives
\begin{align}\label{nec-sigma-q-sparse-Hmean}
 \mathbb E H_i(x)
 =\alpha\sum_{\genfrac{}{}{0pt}{}{R\in\mathcal Q(n_i)}{R\subset[0,1)^d}}
 \left|\eta(2^{n_i}(x-y_R))\right|^q
\lesssim \alpha w(x).
\end{align}
Since $e^z\le1+(e-1)z$ for $z\in[0,1]$, the independence of $H_i$
for $i\in\{1,\ldots,L\}$ gives
\[
 \mathbb E e^{\frac{H(x)}{c_1}}
 =\prod_{i=1}^L\mathbb E e^{\frac{H_i(x)}{c_1}}
 \le\prod_{i=1}^L\left[1+\frac{e-1}{c_1}\mathbb E H_i(x)\right]
 \le e^{\frac{e-1}{c_1}\sum_{i=1}^L\mathbb E H_i(x)}.
\]
From \eqref{nec-sigma-q-sparse-Hmean}, $L\alpha=1$, and
$w(x)\in(0,1]$, we infer that
\[
 \mathbb E\left[e^{\frac{H(x)}{c_1}}-1\right]
 \le e^{c_2w(x)}-1\lesssim w(x),
\]
where $c_2$ is independent of $x$ and $m$ and where the last step follows
from the mean value theorem.
Since $\frac{p}{q}\in(1,\infty)$, the inequality
$z^{\frac{p}{q}}\lesssim e^z-1$ for $z\ge0$ and Tonelli's theorem yield
\[
 \mathbb E\int_{\mathbb{R}^d}H(x)^{\frac{p}{q}}\,dx
 =\int_{\mathbb{R}^d}\mathbb E\left[H(x)^{\frac{p}{q}}\right]\,dx
 \lesssim \int_{\mathbb{R}^d}w(x)\,dx\lesssim 1.
\]
This proves the claim.
Thus, there exists a choice of the centres such that
$\int_{\mathbb{R}^d}H(x)^{\frac{p}{q}}\,dx\lesssim 1$.
Fix these centres. By Definition \ref{def-ne} and
\eqref{nec-sigma-q-sparse-H}, we obtain
\begin{equation}\label{nec-sigma-q-sparse-FL-upper2}
 \|f^{(m)}|FL^s_{p,q,r}\|
 \le\left[\int_{\mathbb{R}^d}H(x)^{\frac{p}{q}}\,dx\right]^{\frac{1}{p}}
 \lesssim 1.
\end{equation}
Here the implicit positive constant is independent of $m$ and of the choice of signs $\varepsilon_{i,Q}$.

\noindent\emph{Step 3.} Using $\varphi_0$ and $\varphi_\ell$ in
\eqref{varphi1}, define
\[
 \psi(\cdot):=(2\pi)^{-\frac{d}{2}}\mathcal{F}^{-1}[\varphi_0-\varphi_0(2\,\cdot\,)]\ \text{and}\
 \psi_\ell(\cdot):=2^{\ell d}\psi(2^\ell \cdot),\quad \forall\,\ell\in\mathbb{N}.
\]
By the convolution formula, $\psi_\ell*f=\mathcal{F}^{-1}[\varphi_\ell\mathcal{F} f]$.
Since $A\ne0$ and $\psi\not\equiv0$, we can choose a bounded open set $U$ and
$c_0\in(0,\infty)$ such that $|A\psi(z)|\ge2c_0$ for $z\in U$.
For $n,\ell\in\mathbb{N}$ with $n\ge\ell$, write $\rho:=n-\ell$.
A change of variables gives
\[
 \psi_\ell*a_{n,y}(x)
 =2^{-\rho d}\int_{\mathbb{R}^d}
 \psi\left(2^\ell(x-y)-2^{-\rho}z\right)\eta(z)\,dz,
 \quad \forall\,x,y\in\mathbb{R}^d.
\]
From the mean value theorem, we deduce that
\[
 \left|2^{\rho d}\psi_\ell*a_{n,y}(x)-A\psi(2^\ell(x-y))\right|
 \le2^{-\rho}\|\nabla\psi|L_\infty\|
       \int_{\mathbb{R}^d}|z|\,|\eta(z)|\,dz.
\]
Choose $\rho_0\in\mathbb{N}$ such that the right-hand side is at most $c_0$
when $\rho\ge\rho_0$. By the triangle inequality and $|A\psi|\ge2c_0$ on $U$,
we conclude that
\begin{equation}\label{nec-sigma-q-sparse-kernel-lower}
 |\psi_\ell*a_{n,y}(x)|\ge c_0 2^{-\rho d},
 \quad \forall\,\rho\ge\rho_0\ \text{and}\ 2^\ell(x-y)\in U.
\end{equation}
Note that $\rho_0$ is independent of $m$. From now on, choose $m\ge2\rho_0$
so that the range $\rho_0\le\rho\le m$ contains at least $\frac{m}{2}$ integers.

We now take the signs $\varepsilon_{i,Q}$ to be
independent Rademacher random variables and write $\mathbb E_\varepsilon$
for the expectation on their probability space.
Fix $i\in\{1,\ldots,L\}$ and an integer $\rho\in[\rho_0,m]$, and let
$\ell:=n_i-\rho$.
From Khintchine's inequality and \eqref{nec-sigma-q-sparse-blocks},
it follows that,
for any $x\in\mathbb{R}^d$,
\begin{align}\label{nec-sigma-q-sparse-khinchine}
\mathbb E_\varepsilon
 \left|2^{\ell s}\psi_\ell*f^{(m)}(x)\right|^q
\gtrsim \left[\sum_{Q\in\mathcal Q_i}
 \left|2^{\ell s-n_i s}
 \psi_\ell*a_{n_i,y_{i,Q}}(x)\right|^2\right]^{\frac{q}{2}}.
\end{align}
Here we retained only the terms with index $i$ in the sum of squares.
Since $\ell\ge k_i$ and there exists one centre in any $Q\in\mathcal Q_i$,
the family $\{y_{i,Q}+2^{-\ell}U\}_{Q\in\mathcal Q_i}$ has bounded
overlap, with a bound independent of $i$, $m$, $\rho$, and the centres.
Consequently, \eqref{nec-sigma-q-sparse-kernel-lower} and
\eqref{nec-sigma-q-sparse-khinchine} imply, for any $x\in\mathbb{R}^d$,
\begin{align*}
 \mathbb E_\varepsilon\left|2^{\ell s}\psi_\ell*f^{(m)}(x)\right|^q
 &\gtrsim \left[\sum_{Q\in\mathcal Q_i}2^{-2\rho(s+d)}
        {\bf 1}_{y_{i,Q}+2^{-\ell}U}(x)\right]^{\frac{q}{2}}\\
 &=2^{-\rho q(s+d)}\left[\sum_{Q\in\mathcal Q_i}
        {\bf 1}_{y_{i,Q}+2^{-\ell}U}(x)\right]^{\frac{q}{2}}\\
 &\gtrsim 2^{-\rho q(s+d)}\sum_{Q\in\mathcal Q_i}
        {\bf 1}_{y_{i,Q}+2^{-\ell}U}(x).
\end{align*}
The boundedness of $U$, together with $y_{i,Q}\in[0,1)^d$ and $\ell\ge1$,
allows us to choose a fixed bounded ball $D$ containing $y_{i,Q}+2^{-(n_i-\rho)}U$ for any
$i\in\{1,\ldots,L\}$, $Q\in\mathcal Q_i$, and integer $\rho\in[\rho_0,m]$.
The ball $D$ can be chosen independently of $m$ and the centres.
By integrating over $D$ and using $\#\mathcal Q_i=2^{k_i d}$, we find that
\begin{align}
 \int_D\mathbb E_\varepsilon
 \left|2^{\ell s}\psi_\ell*f^{(m)}(x)\right|^q\,dx
 &\gtrsim 2^{k_i d}2^{-\ell d}2^{-\rho q(s+d)}
 \notag\\
 &=2^{-(m-\rho)d}2^{-\rho q(s+d)}=\alpha\,2^{\rho q(\sigma_q-s)}.
 \label{nec-sigma-q-sparse-one-scale}
\end{align}
Let
\[
 S(x):=\sum_{\ell=1}^\infty
 \left|2^{\ell s}\psi_\ell*f^{(m)}(x)\right|^q.
\]
The pairwise disjointness of the intervals $[k_i,n_i]$ implies that the integers
$\ell=n_i-\rho$ are distinct as $(i,\rho)$ varies.
From H\"older's inequality, we infer that
\begin{align}
 \mathbb E_\varepsilon\|f^{(m)}|F^s_{p,q}\|^p
 &\ge\mathbb E_\varepsilon\int_D S(x)^{\frac{p}{q}}\,dx
 \ge\int_D\left[\mathbb E_\varepsilon S(x)\right]^{\frac{p}{q}}\,dx
 \notag\\
 &\ge |D|^{1-\frac{p}{q}}
       \left[\int_D\mathbb E_\varepsilon S(x)\,dx\right]^{\frac{p}{q}}
 \notag\\
 &\ge |D|^{1-\frac{p}{q}}
       \left[\sum_{i=1}^L\sum_{\rho=\rho_0}^m
       \int_D\mathbb E_\varepsilon
       \left|2^{(n_i-\rho)s}\psi_{n_i-\rho}*f^{(m)}(x)\right|^q\,dx
       \right]^{\frac{p}{q}}
 \notag\\
 &\gtrsim \left[L\alpha\sum_{\rho=\rho_0}^m
             2^{\rho q(\sigma_q-s)}\right]^{\frac{p}{q}},
 \label{nec-sigma-q-sparse-F-lower}
\end{align}
where the last inequality used \eqref{nec-sigma-q-sparse-one-scale}
and the implicit positive constant is independent of $m$.

If $s\in(\sigma_p,\sigma_q)$, then retaining the term $\rho=m$ in
\eqref{nec-sigma-q-sparse-F-lower} and using $L\alpha=1$, we obtain
a choice of the Rademacher signs such that
$\|f^{(m)}|F^s_{p,q}\|\gtrsim 2^{m(\sigma_q-s)}.$
If $s=\sigma_q$, then the sum in \eqref{nec-sigma-q-sparse-F-lower}
equals $m-\rho_0+1\ge\frac{m}{2}$. From this and $L\alpha=1$, we deduce that
there exists a choice of the signs such that
$\|f^{(m)}|F^{\sigma_q}_{p,q}\|\gtrsim m^{\frac{1}{q}}.$
For these choices of the signs, \eqref{nec-sigma-q-sparse-FL-upper2}
continues to hold. Thus, $\|f^{(m)}|FL^s_{p,q,r}\|\lesssim 1$, whereas
$\|f^{(m)}|F^s_{p,q}\|\to\infty$ as $m\to\infty$.

\noindent\emph{Step 4.} Suppose that $F^s_{p,q}=FL^s_{p,q,r}$ as sets.
By \eqref{nec-sigma-q-FL-upper}, the identity from $F^s_{p,q}$ to
$FL^s_{p,q,r}$ is a continuous linear bijection between quasi-Banach
spaces. Lemma~\ref{quasi-banach-isomorphism} therefore yields
\[
 \|f|F^s_{p,q}\|\lesssim \|f|FL^s_{p,q,r}\|,
 \quad f\in FL^s_{p,q,r}.
\]
Applying this estimate to $f^{(m)}$ contradicts the estimates in Step~3.
Hence the inclusion in \eqref{nec-sigma-q-FL-upper} is strict.
This completes the proof of Theorem~\ref{nec-sigma-q-netrusov}.
\end{proof}

We now transfer this conclusion to the difference spaces.

\begin{corollary}\label{nec-sigma-q-differences}
Let $d,N\in\mathbb{N}$, $p\in(0,\infty)$, $q\in(0,\min\{p,1\})$,
$u,a\in(0,\infty]$, and
$s\in(\sigma_p,\sigma_q]\cap(d\max\{0,\frac{1}{q}-\frac{1}{u}\},N)$.
Then
$F^s_{p,q}\subsetneqq Y^{s,N,a}_{p,q,u}$.
\end{corollary}

\begin{proof}
The strict inequality
$d\max\{0,\frac{1}{q}-\frac{1}{u}\}<s$
allows us to choose $r\in(0,q)$ sufficiently close to $q$ such that
$d\max\{0,\frac{1}{r}-\frac{1}{u}\}<s$.
Using Lemma~\ref{banach}(ii) with $r\in(0,\min\{p,q\})$, we conclude that
$Y^{s,N,a}_{p,q,u}=FL^s_{p,q,r}$
with equivalent quasi-norms. The assertion follows from
Theorem \ref{nec-sigma-q-netrusov}.
This completes the proof of Corollary \ref{nec-sigma-q-differences}.
\end{proof}

\subsection{Necessity of Condition \texorpdfstring{$s>0$}{s > 0}}
\label{indicator}

In this subsection, we consider the necessity of $s>0$.
To exclude $s=0$, we use oscillating indicator functions of the type
considered by Besov \cite{Be} in his counterexamples for difference
characterizations of $B^0_{p,q}$.

\begin{lemma}\label{indi}
Let $p,q\in(0,\infty)$, $u,a\in(0,\infty]$, and  $N \in \mathbb{N}$.
Then there exists a sequence $\{g_j\}_j$  of functions with the following properties:
\begin{enumerate}
\item ${\mathrm{supp}\,} g_j \subset [0,1]^d$;
\item $ \| g_j |L_\infty\|\le 1$ for any $j \in \mathbb{N}$;
\item $\sup_{j \in \mathbb{N} }\, \|\, g_j\,|Y^{0,N,a}_{p,q,u}\| = \infty$.
\end{enumerate}
\end{lemma}

\begin{proof}

For $k:=(k_1,\ldots,k_d)\in\mathbb{Z}^d$, define $K(k):=k_1+\cdots+k_d$.
For $j\in\mathbb{N}$, let
\begin{equation}\label{eq-a2}
 g_j(x):=\sum_{k\in\{0,\ldots,2^j-1\}^d}
 \frac{1-(-1)^{K(k)}}2\,{\bf 1}_{[0,1)^d}(2^jx-k),\quad \forall\,x\in\mathbb{R}^d.
\end{equation}
Then both (i) and (ii)  follow directly from the definition.
We show (iii). Let $\varepsilon:=\frac{1}{16N}$ and $j\ge4$, and define
\[
 X_j:=\bigcup_{\genfrac{}{}{0pt}{}{k\in\{2^{j-3},\ldots,2^{j-2}-1\}^d}
 {K(k)\text{ odd}}}
 \frac1{2^{j}}\left[k+(1-\varepsilon,1)\times\left(0,\frac14\right)^{d-1}\right].
\]
Observe that the dyadic cubes $2^{-j}(k+[0,1)^d)$ with
$k\in\{2^{j-3},\ldots,2^{j-2}-1\}^d$ partition
$[\frac18,\frac14)^d$. Moreover, there exist $2^{d(j-3)}$ such cubes, and exactly
half of their indices have $K(k)$ odd.
Since the sets in the union defining $X_j$ are disjoint and each has measure
$2^{-jd}\varepsilon4^{-(d-1)}$, it follows that
\[
 |X_j|=\frac12\,2^{d(j-3)}2^{-jd}\varepsilon4^{-(d-1)}
      =\frac{\varepsilon}{2^{5d-1}},
\]
which is positive and independent of $j$.

Define
\[
 H_j:=2^{-j}\left[(\varepsilon,2\varepsilon)
              \times(0,\varepsilon)^{d-1}+2\mathbb{Z}^d\right].
\]
Fix $x\in X_j$ and $h\in H_j\cap B({\bf 0},\varepsilon)$.
For any $\ell\in\{0,\ldots,N\}$ and $\nu\in\{1,\ldots,d\}$,
\[
 \frac1{16}=\frac18-N\varepsilon
 <x_\nu+\ell h_\nu
 <\frac14+N\varepsilon=\frac5{16}.
\]
Thus, $x+\ell h\in(0,\frac12)^d$, so its value under $g_j$ is determined
by the parity of the index $K(k)$ of the dyadic cube containing it.
To compute this index, write
$2^jx=k+v$ and $2^jh=2z+w,$
where $K(k)$ is odd, $z\in\mathbb{Z}^d$,
$v\in(1-\varepsilon,1)\times(0,\frac14)^{d-1}$, and
$w\in(\varepsilon,2\varepsilon)\times(0,\varepsilon)^{d-1}$.
The ranges of $v$ and $w$ give, for $\ell\in\{1,\ldots,N\}$,
\[
 1<v_1+\ell w_1<1+2N\varepsilon=\frac98<2
\]
and, for $\nu\in\{2,\ldots,d\}$,
\[
 0<v_\nu+\ell w_\nu<\frac14+N\varepsilon=\frac5{16}<1.
\]
Consequently, with $e_1=(1,0,\ldots,0)$, for any $\ell\in\{1,\ldots,N\}$,
\[
 2^j(x+\ell h)\in k+2\ell z+e_1+(0,1)^d.
\]
Since $K(k+2\ell z+e_1)=K(k)+2\ell K(z)+1$ is even,
\eqref{eq-a2} gives $g_j(x)=1$ and
$g_j(x+\ell h)=0$ for $\ell\in\{1,\ldots,N\}$. Therefore,
for any $x\in X_j$ and $h\in H_j\cap B({\bf 0},\varepsilon)$,
\[
 \Delta_h^Ng_j(x)
 =\sum_{\ell=0}^N(-1)^{N-\ell}\binom N\ell g_j(x+\ell h)
 =(-1)^N.
\]

We next estimate $|H_j\cap B({\bf 0},t)|$.
The cubes $P_{j,z}:=2^{-j}(2z+[0,2)^d)$, $z\in\mathbb{Z}^d$, partition
$\mathbb{R}^d$, and
\[
 |H_j\cap P_{j,z}|=2^{-jd}\varepsilon^d
                 =\left(\frac{\varepsilon}{2}\right)^d|P_{j,z}|.
\]
The diameter $2\sqrt d\,2^{-j}$ of these cubes ensures that any one intersecting
$B({\bf 0},\frac t2)$ is contained in $B({\bf 0},t)$ whenever
$t\ge4\sqrt d\,2^{-j}$. By this inclusion, we obtain
\[
\begin{aligned}
 |H_j\cap B({\bf 0},t)|
 &\ge\sum_{\genfrac{}{}{0pt}{}{z\in\mathbb{Z}^d}{P_{j,z}\subset B({\bf 0},t)}}
             |H_j\cap P_{j,z}|=\left(\frac{\varepsilon}{2}\right)^d
       \sum_{\genfrac{}{}{0pt}{}{z\in\mathbb{Z}^d}{P_{j,z}\subset B({\bf 0},t)}}|P_{j,z}|\\
 &\ge\left(\frac{\varepsilon}{2}\right)^d
       |B({\bf 0},\tfrac t2)|
 =\frac{\varepsilon^d}{2^{2d}}|B({\bf 0},1)|t^d.
\end{aligned}
\]
From this bound, we infer that, for $x\in X_j$ and
$t\in[4\sqrt d\,2^{-j},\min\{\varepsilon,\frac a2\}]$,
\[
 \left[t^{-d}\int_{|h|<t}|\Delta_h^Ng_j(x)|^u\,dh\right]^{\frac1u}
 \ge\left[t^{-d}|H_j\cap B({\bf 0},t)|\right]^{\frac1u}
 \gtrsim 1.
\]
Let $c_a:=\log_2(\frac{4\sqrt d}{\min\{\varepsilon,\frac a2\}})$.
Applying \eqref{eq:Da} with $s=0$, we find that, for any integer $j>c_a$
and any $x\in X_j$,
\[
\begin{aligned}
 D_ag_j(x)
 &\gtrsim \left[\int_{4\sqrt d\,2^{-j}}^{\min\{\varepsilon,\frac a2\}}
                 \frac{dt}{t}\right]^{\frac1q}
                 =\left[\log\left(\frac{\min\{\varepsilon,\frac a2\}}{4\sqrt d\,2^{-j}}\right)
         \right]^{\frac1q}
 =\left[(j-c_a)\log2\right]^{\frac1q}.
\end{aligned}
\]
Finally, integrating the $p$-th power over $X_j$ yields
\[
 \|g_j|Y^{0,N,a}_{p,q,u}\|
 \ge\|D_ag_j|L_p\|
 \gtrsim |X_j|^{\frac1p}(j-c_a)^{\frac1q}
 \to\infty\quad\text{as }j\to\infty.
\]
This proves (iii)
and hence completes the proof of Lemma \ref{indi}.
\end{proof}

Let $L_\infty^*$ be the closed subspace of $L_\infty$ consisting
of functions supported in $[0,1]^d$, equipped with the $L_\infty$ norm.
The fixed support and Definition~\ref{ypsilon} give
$L_\infty^*\hookrightarrow L_p$ and
$Y^{0,N,a}_{p,q,u}\hookrightarrow L_p$.
If $L_\infty^*\subset Y^{0,N,a}_{p,q,u}$,
then Lemma \ref{quasi-banach-closed-graph} would give uniformly bounded
$Y^{0,N,a}_{p,q,u}$ quasi-norms for the functions $g_j$ from Lemma \ref{indi},
contradicting part (iii) of that lemma. Hence
 $L_\infty^* \not \subset Y^{0,N,a}_{p,q,u}$,
 which implies
$L_v \not \subset Y^{0,N,a}_{p,q,u}$ for any $v \in (0,\infty)$.
From the identity $F^0_{p,2}=L_p$ for $p\in(1,\infty)$, we deduce that $F^0_{p,2} \not\subset
Y^{0,N,a}_{p,q,u}$.
To extend this result we need to switch to Haar wavelets.
Instead of \eqref{eq-a2} we consider
\begin{equation}\label{eq-a22}
 \tilde{g}_j (x):= \sum_{k\in\{0,\ldots,2^{j-1}\}^d}
 \frac{1-(-1)^{K(k)}}{2}\, \Psi (2^j x-k)\, , \quad x\in\mathbb{R}^d\ \text{and}\ j\in\mathbb{N},
\end{equation}
where
$\Psi (x):= \prod_{j=1}^d \psi (x_j)$, $x= (x_1, \ldots \, , x_d) \in \mathbb{R}^d$,
and $\psi$ denotes the Haar wavelet, i.e.,
\[
 \psi (t):= \left\{ \begin{array}{lll}
1 &\quad& \mbox{if}\ t\in[0,\frac{1}{2}),
\\
-1 &\quad& \mbox{if}\ t\in[\frac{1}{2},1),
\\
0 &\quad& \mbox{otherwise}.
\end{array}
\right.
\]
Observe that the support properties do not change under this modification.

\begin{lemma}\label{indihaar}
Let $p,q\in(0,\infty)$,  $a,u\in(0,\infty]$,  and  $N \in \mathbb{N}$.
Then the  sequence $\{\tilde{g}_j\}_j$  has the following properties:
\begin{enumerate}
\item ${\mathrm{supp}\,} \tilde{g}_j \subset [0,1]^d$ for any $j \in \mathbb{N}$;
\item $ \| \tilde{g}_j |L_\infty\|\le 1$ for any $j \in \mathbb{N}$;
\item $\sup_{j \in \mathbb{N} }\, \|\, \tilde{g}_j\,|Y^{0,N,a}_{p,q,u}\| = \infty$;
\item $\sup_{j \in \mathbb{N} }\, \|\, \tilde{g}_j\,|{F}^{0}_{p,q}\| <  \infty$.
\end{enumerate}
\end{lemma}

\begin{proof}
Properties (i)--(iii) follow as in the proof of Lemma \ref{indi}, using the
same sets $X_j$ and $H_j$; on these sets the only change is that
$\tilde g_j(x)=-1$ instead of $g_j(x)=1$.
It remains to show (iv). Let $r:=\min\{p,q\}$ and choose
$P\in(\max\{1,p\},\infty)$. The pointwise inclusion $\ell_r\subset\ell_q$
and the triangle inequality in $L_{\frac{p}{r}}$ give
$B^0_{p,r}\hookrightarrow F^0_{p,q}$.

For the Besov estimate, choose a common compactly supported wavelet
system with sufficient regularity for both $B^0_{p,r}$ and
$B^0_{P,r}$, as in \cite[Theorem~1.20(i)]{Tr08}. For $\nu\in\mathbb{N}_0$,
let $\lambda_\nu$ denote the coefficients of $\tilde g_j$ at scale $\nu$.
Since ${\mathrm{supp}\,}\tilde g_j\subset[0,1]^d$, only wavelets whose supports meet
$[0,1]^d$ contribute, so the number of nonzero coefficients at scale
$\nu$ is bounded by a fixed multiple of $2^{\nu d}$. By H\"older's
inequality for these coefficients, we conclude that
\[
 2^{-\frac{\nu d}{p}}\|\lambda_\nu|\ell_p\|
 \lesssim 2^{-\frac{\nu d}{p}}
 2^{\nu d(\frac{1}{p}-\frac{1}{P})}\|\lambda_\nu|\ell_P\|
 =2^{-\frac{\nu d}{P}}\|\lambda_\nu|\ell_P\|.
\]
The wavelet characterization in terms of the $\ell_r$ quasi-norm over $\nu$
and the embedding $B^0_{p,r}\hookrightarrow F^0_{p,q}$ mentioned above
yield
\[
 \|\tilde g_j|F^0_{p,q}\|
 \lesssim\|\tilde g_j|B^0_{p,r}\|
 \lesssim\|\tilde g_j|B^0_{P,r}\|.
\]
Since the functions in \eqref{eq-a22} contain Haar wavelets at a single scale,
from the Haar wavelet characterization in \cite[Theorem~2.21]{Tr10Bases}
for $P\in(1,\infty)$ and $r\in(0,\infty)$, it follows that
\[
\begin{aligned}
 \|\tilde g_j|B^0_{P,r}\|
 &\lesssim\left[
 \sum_{k\in\{0,\ldots,2^{j-1}\}^d}
 \left|2^{-\frac{jd}{P}}\frac{1-(-1)^{K(k)}}{2}\right|^P
 \right]^{\frac1P}\\
 &\le2^{-\frac{jd}{P}}(2^{j-1}+1)^{\frac dP}\le1.
\end{aligned}
\]
Here the implicit positive constants are independent of $j$, which
establishes (iv).
This completes the proof of Lemma \ref{indihaar}.
\end{proof}

\begin{corollary}\label{nec7}
Let $p\in[1,\infty)$, $q,u,a\in(0,\infty]$, and $N\in\mathbb{N}$.
Then $F^0_{p,q}\not\subset Y^{0,N,a}_{p,q,u}$.
\end{corollary}
\begin{proof}
If $q\in(2,\infty]$, then the assertion follows from Corollary \ref{nec5}.
It remains to consider $q\in(0,2]$.
By Lemma \ref{emb1}(iv) and Definition \ref{ypsilon}, we obtain continuous
embeddings of both spaces into $L_p$.
If $F^0_{p,q}\subset Y^{0,N,a}_{p,q,u}$,
then Lemma \ref{quasi-banach-closed-graph} would yield
$\|f|Y^{0,N,a}_{p,q,u}\|\lesssim \|f|F^0_{p,q}\|$
for any $f\in F^0_{p,q}$.
This contradicts the parts (iii) and (iv) of Lemma \ref{indihaar},
which then completes the proof of Corollary \ref{nec7}.
\end{proof}

\subsection{Necessity of Condition \texorpdfstring{$s<N$}{s < N}}\label{s6.7}

To complete the necessity of $s<N$, we treat the remaining case
$s=N$ and $q=\infty$, in view of Lemma~\ref{monoton2}.

\begin{theorem}\label{completion-upper-endpoint}
Let $N\in\mathbb{N}$, $p\in(0,\infty)$, $a,u\in(0,\infty]$, and
$N\ge\sigma_p$. Then
$F^N_{p,\infty}\not\subset Y^{N,N,a}_{p,\infty,u}$.
\end{theorem}

\begin{proof}
Let $D_a$ be as in \eqref{eq:Da} with $s=N$ and $q=\infty$.
We first show that $D_ag(x)\gtrsim |\partial_1^Ng(x)|$ for any smooth $g$ and any $x\in\mathbb{R}^d$.
Indeed, Taylor's formula gives, for any $z\in B({\bf 0},1)$,
\[
 \lim_{t\to0^+}t^{-N}\Delta_{tz}^Ng(x)
 =(z\cdot\nabla)^Ng(x)
 =\sum_{|\beta|=N}\frac{N!}{\beta!}z^\beta\partial^\beta g(x).
\]
The change of variables $h=tz$ and Fatou's lemma for $u\in(0,\infty)$
(or the lower semicontinuity of the essential supremum for $u=\infty$) give
\begin{align*}
 D_ag(x)
 &\ge\liminf_{t\to0^+}
 \left\|t^{-N}\Delta_{tz}^Ng(x)\middle|L_u(B({\bf 0},1),dz)\right\|\\
 &\ge\left\|(z\cdot\nabla)^Ng(x)\middle|L_u(B({\bf 0},1),dz)\right\|
 \gtrsim |\partial_1^Ng(x)|,
\end{align*}
where the last inequality used the equivalence of quasi-norms on the space
of homogeneous polynomials of degree $N$.
Taking the $L_p$ quasi-norm yields
\begin{equation}\label{completion-derivative-lower}
 \|g|Y^{N,N,a}_{p,\infty,u}\|
 \gtrsim \|\partial_1^Ng|L_p\|.
\end{equation}

Choose a nonzero $\Psi\in\mathcal S$ with
${\mathrm{supp}\,}\mathcal{F}\Psi\subset B({\bf 0},\frac18)$.
For independent Rademacher random variables $\varepsilon_j$ and a fixed integer
$B\ge4$, consider, for $m\in\mathbb{N}$ and $x:=(x_1,\ldots,x_d)\in\mathbb{R}^d$,
\[
 g_m(x):=\Psi(x)\sum_{j=1}^m
                \varepsilon_j2^{-BjN}e^{i2^{Bj}x_1}.
\]
We next prove that
\begin{equation}\label{completion-lacunary-upper}
 \sup_{m\in\mathbb{N}}\ \max_{\varepsilon\in\{-1,1\}^m}
 \|g_m|F^N_{p,\infty}\|\lesssim 1.
\end{equation}
Let $\{\varphi_\ell\}_{\ell\in\mathbb N_0}$ be as in \eqref{varphi1}.
The support conditions
${\mathrm{supp}\,}\mathcal{F}[\Psi e^{i2^{Bj}x_1}]\subset B(2^{Bj}e_1,\tfrac18)$ and
$\varphi_\ell(\xi+2^{Bj}e_1)\mathcal{F}\Psi(\xi)=0$ for $|\ell-Bj|>2$
yield, for any $x\in\mathbb R^d$,
\[
 \mathcal{F}^{-1}[\varphi_\ell\mathcal{F} g_m](x)
 =\sum_{\genfrac{}{}{0pt}{}{1\le j\le m}{|\ell-Bj|\le2}}
 \varepsilon_j2^{-BjN}e^{i2^{Bj}x_1}
 \mathcal{F}^{-1}[\varphi_\ell(\,\cdot+2^{Bj}e_1)\mathcal{F}\Psi](x).
\]
Write $b_{\ell,j}:=\varphi_\ell(\cdot+2^{Bj}e_1)\mathcal{F}\Psi$. The support of
$\mathcal{F}\Psi$ gives ${\mathrm{supp}\,} b_{\ell,j}\subset B({\bf 0},\frac18)$.
From the product rule and the dyadic bounds
$\|\partial^\beta\varphi_\ell|L_\infty\|\lesssim 2^{-\ell|\beta|}$,
we infer that the derivatives of
$b_{\ell,j}$ are bounded uniformly in $\ell$ and $j$.
For any $A\in(0,\infty)$, choose $M\in\mathbb{N}$ such that $2M\ge A$.
Integration by parts using the identity
$(1-\Delta_\xi)^M e^{ix\cdot\xi}=(1+|x|^2)^M e^{ix\cdot\xi}$ yields, for any $x\in\mathbb R^d$,
\begin{align*}
 |\mathcal{F}^{-1}[b_{\ell,j}](x)|
 &=\frac1{(1+|x|^2)^{M}}|\mathcal{F}^{-1}[(1-\Delta_\xi)^M b_{\ell,j}](x)|\\
 &\lesssim \frac1{(1+|x|^2)^{M}}
       \|(1-\Delta_\xi)^M b_{\ell,j}|L_1\|\lesssim \frac1{(1+|x|)^{A}},
\end{align*}
where $\Delta_\xi$ is the Laplacian in $\xi$ and where the last inequality
used the fixed support and uniform derivative bounds of $b_{\ell,j}$.

By taking absolute values in the Fourier expansion and using this
decay estimate, we find that
\begin{align*}
 2^{\ell N}|\mathcal{F}^{-1}[\varphi_\ell\mathcal{F} g_m](x)|
 &\le \sum_{\genfrac{}{}{0pt}{}{1\le j\le m}{|\ell-Bj|\le2}}
      2^{(\ell-Bj)N}|\mathcal{F}^{-1}[b_{\ell,j}](x)|\\
 &\lesssim \frac1{(1+|x|)^{A}}
      \sum_{\genfrac{}{}{0pt}{}{1\le j\le m}{|\ell-Bj|\le2}}
      2^{(\ell-Bj)N}\lesssim \frac1{(1+|x|)^{A}},
\end{align*}
where the last inequality used $2^{(\ell-Bj)N}\le 2^{2N}$ and the fact
that at most two indices $j$ satisfy $|\ell-Bj|\le2$ because $B\ge4$.
Taking the supremum over $\ell$ and then the $L_p$ quasi-norm,
with $A\in(\frac{d}{p},\infty)$, shows that
\eqref{completion-lacunary-upper} holds.

The product rule yields
\[
 \partial_1^Ng_m
 =i^N\Psi\sum_{j=1}^m\varepsilon_je^{i2^{Bj}x_1}+R_m,
\]
where
\[
 R_m(x):=\sum_{\ell=0}^{N-1}\binom N\ell i^\ell
  \partial_1^{N-\ell}\Psi(x)
  \sum_{j=1}^m\varepsilon_j2^{-Bj(N-\ell)}e^{i2^{Bj}x_1}.
\]
For $\ell\in\{0,\ldots,N-1\}$, we have $N-\ell\ge1$ and hence
\[
 \left|\sum_{j=1}^m\varepsilon_j2^{-Bj(N-\ell)}e^{i2^{Bj}x_1}\right|
 \le\sum_{j=1}^\infty2^{-Bj(N-\ell)}
 =\frac{1}{2^{B(N-\ell)}-1}.
\]
Consequently, for any $x\in\mathbb{R}^d$,
\[
 |R_m(x)|\le\sum_{\ell=0}^{N-1}
 \frac{\binom N\ell}{2^{B(N-\ell)}-1}
 |\partial_1^{N-\ell}\Psi(x)|.
\]
Since $\Psi\in\mathcal S$, taking the $L_p$ quasi-norm in
the preceding estimate yields
\begin{align}\label{eq:rm}
\sup_{m\in\mathbb{N}}\ \max_{\varepsilon\in\{-1,1\}^m}
\|R_m|L_p\|\lesssim 1.
\end{align}

For fixed $x\in\mathbb{R}^d$, Khintchine's inequality for the independent
Rademacher variables $\varepsilon_1,\ldots,\varepsilon_m$ and the identity
$|e^{i2^{Bj}x_1}|=1$ give
\[
 \mathbb E\left|\sum_{j=1}^m\varepsilon_je^{i2^{Bj}x_1}\right|^p
 \gtrsim \left(\sum_{j=1}^m|e^{i2^{Bj}x_1}|^2\right)^{\frac p2}
 =m^{\frac p2}.
\] From the preceding estimate, after multiplying by $|\Psi(x)|^p$ and
integrating over $\mathbb{R}^d$ by Tonelli's theorem, we deduce that
\[
\begin{aligned}
 \mathbb E\left\|\Psi\sum_{j=1}^m
 \varepsilon_je^{i2^{Bj}x_1}\middle|L_p\right\|^p
 &=\int_{\mathbb{R}^d}|\Psi(x)|^p\,
 \mathbb E\left|\sum_{j=1}^m\varepsilon_je^{i2^{Bj}x_1}\right|^p\,dx\\
 &\gtrsim m^{\frac p2}\int_{\mathbb{R}^d}|\Psi(x)|^p\,dx
 =m^{\frac p2}\|\Psi|L_p\|^p.
\end{aligned}
\]
Using the preceding lower bound, together with the decomposition of
$\partial_1^Ng_m$, the inequality $|v+w|^p\lesssim |v|^p+|w|^p$, and
\eqref{eq:rm}, we obtain
$ m^{\frac p2}\lesssim \mathbb E\|\partial_1^Ng_m|L_p\|^p+1.$
Suppose that $F^N_{p,\infty}\subset Y^{N,N,a}_{p,\infty,u}$.
Since $N\ge\sigma_p$ and $N\in\mathbb{N}$, from Lemma~\ref{emb1}(ii)--(iii)
and Definition~\ref{ypsilon}, it follows that both spaces embed continuously
into $L_p$. By Lemma~\ref{quasi-banach-closed-graph}, we conclude that
the inclusion is continuous. The resulting embedding for $g_m$, combined with
\eqref{completion-derivative-lower} and \eqref{completion-lacunary-upper},
gives
\[
 \mathbb E\|\partial_1^Ng_m|L_p\|^p
 \lesssim \mathbb E\|g_m|Y^{N,N,a}_{p,\infty,u}\|^p
 \lesssim \mathbb E\|g_m|F^N_{p,\infty}\|^p
 \lesssim 1.
\]
Thus, $m^{\frac p2}\lesssim 1$ for any $m\in\mathbb{N}$, a contradiction as
$m\to\infty$.
This completes the proof of Theorem \ref{completion-upper-endpoint}.
\end{proof}

\subsection{Proof of Theorem \ref{completion-characterization}}\label{s6.8}

In this subsection, we combine the preceding results to prove Theorem
\ref{completion-characterization}. Sufficiency follows from
Corollary \ref{umittel}. For necessity,
Lemma \ref{negative-smoothness-exclusion} excludes $s\in(-\infty,0)$,
and Lemma \ref{monoton2} excludes $s\in(N,\infty)$.
Corollaries~\ref{nec5} and~\ref{nec7} exclude $s=0$ for $p\in(0,1)$
and $p\in[1,\infty)$, respectively. At $s=N$, Lemma~\ref{monoton2}
excludes $q\in(0,\infty)$. When $q=\infty$, Theorem~\ref{completion-upper-endpoint}
excludes $N\ge\sigma_p$ and Corollary~\ref{nec5} excludes $N<\sigma_p$.
We may therefore assume $s\in(0,N)$.
Corollary \ref{nec5} excludes $s\in(-\infty,\sigma_p)$, and
Theorem \ref{completion-sigma-p} excludes $s=\sigma_p$ when $p\in(0,1)$.
Hence $s>\sigma_p$.

Suppose that $F^s_{p,q}=Y^{s,N,a}_{p,q,u}$. From $s\in(0,N)$, we infer that $p<u$ whenever $s\in(-\infty,d(\frac{1}{p}-\frac{1}{u})]$.
Thus, by Theorem~\ref{completion-pu-obstruction}, we find that
$s\in(d(\frac{1}{p}-\frac{1}{u}),\infty)$. If
$s\in(-\infty,d(\frac{1}{q}-\frac{1}{u})]$, then this restriction and
the positivity of $s$ give $q<\min\{p,u\}$. From
Theorem~\ref{completion-q-obstruction}, we deduce that
$F^s_{p,q}\not\subset Y^{s,N,a}_{p,q,u}$, which leads to a contradiction.
Therefore, $s\in(d\max\{0,\frac{1}{p}-\frac{1}{u},\frac{1}{q}-\frac{1}{u}\},N)$.

Finally, if $s\in(\sigma_p,\sigma_q]$, then $q\in(0,\min\{p,1\})$.
Corollary~\ref{nec-sigma-q-differences} gives the strict inclusion
$F^s_{p,q}\subsetneqq Y^{s,N,a}_{p,q,u}$, which again leads to a contradiction.
Thus, the equality of the spaces implies \eqref{completion-range}.
This completes the proof of Theorem \ref{completion-characterization}.\qed

\section{Further Discussions When \texorpdfstring{$s=N$}{s=N}}
\label{endpoint-section}

Theorem \ref{completion-characterization} excludes $s=N$ from the
range of the difference characterization. In this section, we further investigate
characterizations of the endpoint spaces $Y^{N,N,a}_{p,q,u}$ in
Subsection \ref{endpoint-triviality-subsection} and their embedding relations
with other function spaces in Subsection \ref{skleinerN}.

\subsection{Characterizations for Triviality of
  \texorpdfstring{$Y^{N,N,a}_{p,q,u}$}{the Endpoint Difference Spaces}}
\label{endpoint-triviality-subsection}

In this subsection, we determine when $Y^{N,N,a}_{p,q,u}$ is trivial,
sharpening Lemma \ref{monoton2} at $s=N$.
In Bourgain, Brezis, and Mironescu
\cite{BBM} and Brezis, Van Schaftingen, and Yung \cite{BSY}, it is
recalled that, for $p\in[1,\infty)$, the condition
\begin{align*}
 \int_{\mathbb{R}^d}\int_{\mathbb{R}^d}
 \frac{|f(x)-f(y)|^p}{|x-y|^{d+p}}\,dy\,dx<\infty
\end{align*}
implies that $f$ is constant almost everywhere; see also
\cite{BBM1,Bre}. Using the change of variables $y=x+h$, we conclude that
\begin{align*}
 \int_{\mathbb{R}^d}\int_{\mathbb{R}^d}\frac{|f(x)-f(y)|^p}{|x-y|^{d+p}}\,dy\,dx
 =\int_{\mathbb{R}^d}\int_{\mathbb{R}^d}\frac{|f(x+h)-f(x)|^p}{|h|^{p}}\,\frac{dh}{|h|^d}\,dx.
\end{align*}
Since membership in $X^{1,1}_{p,p}$ also
requires $f\in L_p$, it follows that
$X^{1,1}_{p,p}=\{{\bf 0}\}$ for $p\in[1,\infty)$.

This leads to the following question:
\emph{What are the necessary
and sufficient conditions on $p,q,u,N$, and $a$ for
$Y^{N,N,a}_{p,q,u}=\{{\bf 0}\}$?}

Bourdaud \cite{Bou21} communicated to the authors an argument proving
this triviality when $p,q\in[1,\infty)$, $u\in(0,\infty]$, $N=1$,
and $a\in(0,\infty]$. The following theorem gives a complete answer
for arbitrary positive integer difference order. In particular, the
answer depends on whether the upper limit $a$ is finite.

\begin{theorem}\label{endpoint-triviality}
Let $p\in(0,\infty)$, $q,u\in(0,\infty]$, and $N\in\mathbb{N}$.

\begin{enumerate}
\item If $a\in(0,\infty)$, then
$Y^{N,N,a}_{p,q,u}=\{{\bf 0}\}$ if and only if
$p\in[1,\infty)$ and $q\in(0,\infty)$.

\item If $a=\infty$, then
$Y^{N,N,\infty}_{p,q,u}=\{{\bf 0}\}$ if and only if either
$p\in[1,\infty)$ and $q\in(0,\infty)$, or
$N\le\frac{d}{p}-\frac{d}{u}$.
\end{enumerate}
\end{theorem}

\begin{proof}\emph{Step 1. Triviality for $p\in[1,\infty)$ and $q\in(0,\infty)$.}
Throughout the proof, $D_a$ denotes the expression in \eqref{eq:Da}
with $s=N$.
Let $f\in Y^{N,N,a}_{p,q,u}$, where $a\in(0,\infty]$,
$p\in[1,\infty)$, and $q\in(0,\infty)$.
For $\varepsilon\in(0,\frac{a}{2})$, write
\begin{align*}
 H_\varepsilon(x):=\sup_{0<t<\varepsilon}\frac1{t^{N}}
 \left[\frac1{t^{d}}\int_{|h|<t}|\Delta_h^Nf(x)|^u\,dh\right]^{\frac1u},
 \quad \forall\,x\in\mathbb{R}^d,
\end{align*}
with the usual modification made when $u=\infty$.
For $t\in(0,\varepsilon)$ and $u\in(0,\infty)$, we restrict the scale
integral defining $D_{2\varepsilon}f(x)$ to $(t,2t)$, as in the proof of
\eqref{eq:dda}. For $\tau\in(t,2t)$, the inclusion $B({\bf 0},t)\subset B({\bf 0},\tau)$
and the bound $\tau<2t$ give, for any $x\in\mathbb R^d$,
\begin{align*}
 [D_{2\varepsilon}f(x)]^q
 &\ge \int_t^{2t}\frac1{\tau^{q(N+\frac{d}{u})}}
 \left[\int_{|h|<\tau}|\Delta_h^Nf(x)|^u\,dh\right]^{\frac q u}
 \frac{d\tau}{\tau}\\
 &\gtrsim \frac1{t^{Nq}}
 \left[\frac1{t^{d}}\int_{|h|<t}|\Delta_h^Nf(x)|^u\,dh\right]^{\frac q u},
\end{align*}
where the last inequality also used $\int_t^{2t}\frac{d\tau}{\tau}=\log 2$
and the implicit positive constant is independent of $t$ and $\varepsilon$.
The same argument yields the corresponding estimate when $u=\infty$.
By taking the $q$-th root and then the supremum over $t\in(0,\varepsilon)$,
we obtain
\begin{align}\label{endpoint-small-tail}
 H_\varepsilon(x)\lesssim D_{2\varepsilon}f(x),\quad \forall\,x\in\mathbb{R}^d.
\end{align}
From $q\in(0,\infty)$ and $D_{2\varepsilon}f\le D_af\in L_p$,
we infer that $D_{2\varepsilon}f\to0$ almost everywhere as $\varepsilon\to0^+$.
By \eqref{endpoint-small-tail} and the dominated convergence theorem,
we conclude that $\lim_{\varepsilon\to0^+}\|H_\varepsilon|L_p\|=0$.

Choose $v\in(0,\min\{1,u\})$. For a cube $Q$ with edge length
$\ell(Q)\in(0,\varepsilon)$, let $P_Q$ be a best $L_v(Q)$ approximation
to $f$ among polynomials of total degree at most $N-1$. From the averaged Whitney inequality \cite[(6.4)--(6.5), p.\,97]{DeV98}
and H\"older's inequality for the $v$- and $u$-means of differences,
we deduce that
\begin{align}\label{endpoint-whitney}
 \left(\frac1{|Q|}\int_Q|f-P_Q|^v\,dx\right)^{\frac1v}
 \lesssim \ell(Q)^N
 \left(\frac1{|Q|}\int_QH_\varepsilon^v\,dx\right)^{\frac1v}.
\end{align}
Let $\mathcal M$ be the uncentered Hardy--Littlewood maximal operator
over cubes, and write
$F_\varepsilon:=[\mathcal M(H_\varepsilon^v)]^{\frac1v}$.
For $r\in(0,\infty)$ and a cube $Q$ with $f\in L_r(Q)$, we use the
\emph{local sharp maximal function}
from \cite[(4.3)]{DS84}, defined by, for any $x\in Q$,
\[
 f^b_{N,r;Q}(x):=
 \sup_{x\in S\subseteq Q}\frac{1}{\ell(S)^N}
 \inf_{\deg P\le N-1}
 \left[\frac{1}{|S|}\int_S|f(y)-P(y)|^r\,dy\right]^{\frac1r},
\]
where the supremum is taken over all cubes $S$ containing $x$ and contained
in $Q$ and where the infimum is taken over all polynomials $P$ of total degree
at most $N-1$.
For any open cube $Q$ with $\ell(Q)\in(0,\varepsilon)$, by applying
\eqref{endpoint-whitney} on its subcubes, we find that
$f^b_{N,v;Q}(x)\lesssim F_\varepsilon(x)$ for any $x\in Q$.
With $\theta:=\frac{d}{d+N}$, \cite[Theorem~4.3]{DS84} gives
$f^b_{N,1;Q}(x)\lesssim [\mathcal M(F_\varepsilon^\theta)(x)]^{\frac1\theta}$
for almost any $x\in Q$, where we used $\mathcal M$ to bound the local
maximal operator on $Q$. The Hardy--Littlewood maximal theorem with exponents
$\frac{p}{v},\frac{p}{\theta}\in(1,\infty)$ gives
$[\mathcal M(F_\varepsilon^\theta)]^{\frac1\theta}\in L_p$.
Thus, $f$ and $f^b_{N,1;Q}$ are locally integrable on $Q$.
From \cite[Lemma~2.1 and Theorem~5.6]{DS84}, it follows that, for any
multi-index $\alpha$ with $|\alpha|=N$, the weak derivative
$\partial^\alpha f$ exists on $Q$ and satisfies
\[
 |\partial^\alpha f(x)|\lesssim f^b_{N,1;Q}(x)
 \lesssim [\mathcal M(F_\varepsilon^\theta)(x)]^{\frac1\theta}
 \quad\text{for almost every }x\in Q.
\]
Using a countable cover of $\mathbb{R}^d$ by such cubes and the same maximal bounds,
we obtain
\begin{align*}
 \|\partial^\alpha f|L_p\|
 \lesssim \|F_\varepsilon|L_p\|
 \lesssim \|H_\varepsilon|L_p\|\to0
 \quad\text{as }\varepsilon\to0^+,
\end{align*}
where the implicit positive constants are independent of $\varepsilon$.
Thus, $\partial^\alpha f=0$ for any multi-index $\alpha$ with $|\alpha|=N$.
The vanishing of these derivatives implies, by \cite[Lemma~5.7]{DCP11},
that the tempered distribution induced by $f$ is a polynomial of total
degree at most $N-1$.
From $f\in L_p$ and $p\in[1,\infty)$, we infer that $f={\bf 0}$
almost everywhere.

\noindent\emph{Step 2. Necessity when $a\in(0,\infty)$.}
If $q=\infty$, then Lemma~\ref{banach}(iii) gives
$C_0^\infty\subset Y^{N,N,a}_{p,\infty,u}$. It remains to
consider $p\in(0,1)$ and $q\in(0,\infty)$.
Choose $N+d-1$ vectors in $\mathbb{Z}^d$ such that any $d$ of them are linearly
independent, and let $B$ be the associated box spline. By the box spline
properties in \cite[Section~2, p.\,221]{DJL92}, we find that $B$ is nonzero,
bounded, compactly supported, and piecewise polynomial of total degree
$N-1$, and that $B\in C^{N-2}$ when $N\ge2$. In this case, the
derivatives of $B$ of order $N-2$ are continuous and piecewise affine,
hence Lipschitz. Thus, the weak derivatives of $B$ of order $N-1$ are
essentially bounded.

Let $\Sigma$ be the union of the finitely many hyperplanes containing
the boundaries of the polynomial pieces, and write
$\delta(\cdot):=\operatorname{dist}(\cdot,\Sigma)$ on $\mathbb{R}^d$.
For any $x,h\in\mathbb{R}^d$, the polynomial degree and the essential boundedness
of the weak derivatives of order $N-1$ give, respectively,
\begin{align*}
 \Delta_h^NB(x)=0\quad\text{if }N|h|<\delta(x),
 \quad |\Delta_h^NB(x)|\lesssim |h|^{N-1}.
\end{align*}
The second estimate for $N=1$ follows from the boundedness of $B$.
From these two estimates, we deduce that, for any $x\in\mathbb{R}^d$ with
$\delta(x)\in(0,Na)$,
\begin{align}\label{eq:Dd}
 D_aB(x)
 \lesssim \left[\int_{\frac{\delta(x)}N}^{a}t^{-q}\,\frac{dt}{t}\right]^{\frac1q}
 \lesssim \frac 1{\delta(x)}.
\end{align}
Also, $D_aB(x)=0$ for $\delta(x)\ge Na$. These bounds hold for any
$u\in(0,\infty]$. The facts that $\Sigma$ is a finite union of hyperplanes and $p\in(0,1)$
ensure the local integrability of $\delta^{-p}$. Using
\eqref{eq:Dd}
and the fact that $D_aB$ vanishes outside a bounded set containing
${\mathrm{supp}\,} B$, we conclude that $D_aB\in L_p$. Thus,
$B\in Y^{N,N,a}_{p,q,u}$, which, together with Step~1, shows that (i) holds.

\noindent\emph{Step 3. Triviality for $a=\infty$ and $N\le \frac{d}{p}-\frac{d}{u}$ and their necessity.}
We extend the argument of Lemma~\ref{pu}(i) to prove that any nonzero
$f\in L_p$ with $D_\infty f\in L_p$ must satisfy
$N\in(\frac{d}{p}-\frac{d}{u},\infty)$. Choose a bounded measurable set $E$ of
positive measure and $c\in(0,\infty)$ such that $|f(y)|\ge c$ on
$E$, and choose $\eta\in(0,\frac{c}{2(2^N-1)})$.
For $R\in(0,\infty)$ sufficiently large that $E\subset B({\bf 0},R)$, let
$A_R:=\{x\in\mathbb{R}^d:R<|x|<2R\}$ and, for any $x\in A_R$, define
\begin{align*}
 E_x:=\left\{y\in E:
 \left|f\left(\left[1-\frac jN\right]x+\frac jN y\right)\right|
 \le\eta\text{ for }j\in\{0,\ldots,N-1\}\right\}.
\end{align*}
Chebyshev's inequality and the change of variables
$z=(1-\frac jN)x+\frac jN y$ give
\begin{align*}
 \int_{A_R}|E\setminus E_x|\,dx
 &\le\sum_{j=0}^{N-1}\int_E\int_{A_R}
 {\bf 1}_{\{|f([1-\frac jN]x+\frac jN y)|>\eta\}}\,dx\,dy\\
 &\le |E|\eta^{-p}\|f|L_p\|^p
       \sum_{j=0}^{N-1}\left(1-\frac jN\right)^{-d}.
\end{align*}
Since the right-hand side is independent of $R$ and since $|A_R|\sim R^d$,
Chebyshev's inequality gives $|A_R'|\gtrsim R^d$ for sufficiently
large $R$, where
$A_R':=\{x\in A_R:|E_x|\ge\frac{|E|}{2}\}$.

For $x\in A_R'$ and $y\in E_x$, choose $h=\frac{y-x}{N}$.
Expansion of the difference yields
\begin{align*}
 |\Delta_h^Nf(x)|
 \ge |f(y)|-\sum_{j=0}^{N-1}\binom Nj|f(x+jh)|
 \ge c-(2^N-1)\eta\ge\frac c2.
\end{align*}
Since $E_x\subset E\subset B({\bf 0},R)$ and $|x|<2R$, it follows that
$|h|=\frac{|y-x|}{N}<\frac{3R}{N}<t$ for $t\in(4R,8R)$.
By restricting the integral to those $h$ with $x+Nh\in E_x$ and changing
variables $y=x+Nh$, we obtain, for $x\in A_R'$, $t\in(4R,8R)$, and
$u\in(0,\infty)$,
\begin{align*}
 \left[\frac1{t^{d}}\int_{|h|<t}|\Delta_h^Nf(x)|^u\,dh\right]^{\frac1u}
 &\ge \left[\frac1{t^{d}}\int_{\{h\in\mathbb{R}^d:\,x+Nh\in E_x\}}
 |\Delta_h^Nf(x)|^u\,dh\right]^{\frac1u}\\
 &= \left[\frac1{t^{d}N^{d}}\int_{E_x}
 |\Delta_{\frac{y-x}{N}}^Nf(x)|^u\,dy\right]^{\frac1u}\\
 &\ge \frac{c}{2}\left(\frac{|E_x|}{t^{d}N^{d}}\right)^{\frac1u}
 \gtrsim R^{-\frac du},
\end{align*}
where the equality used $dh=N^{-d}\,dy$ and the last inequality used
$t<8R$ and $|E_x|\ge\frac{|E|}{2}$.
For $u=\infty$, the same argument uses the essential supremum on this set
of positive measure.
This further implies that
\begin{align}\label{endpoint-tail-lower}
 \int_{A_R}|D_\infty f(x)|^p\,dx
 \gtrsim R^{d-p(N+\frac du)},
\end{align}
where the implicit positive constant is independent of $R$.
If $N\le\frac dp-\frac du$, summing \eqref{endpoint-tail-lower}
over disjoint dyadic annuli contradicts $D_\infty f\in L_p$.
Thus, $Y^{N,N,\infty}_{p,q,u}=\{{\bf 0}\}$ in this case.

To show the nontriviality in (ii), suppose
$N\in(\frac{d}{p}-\frac{d}{u},\infty)$ and either $p\in(0,1)$ or
$q=\infty$. By (i) with $a=1$, we choose a nonzero
$f\in Y^{N,N,1}_{p,q,u}$.
With $s=N$, \eqref{aa1} gives
\begin{align*}
 \|D_\infty f|L_p\|
 &\lesssim \|D_1f|L_p\|+\|f|L_p\|+\|A_1f|L_p\|\\
 &\lesssim \|D_1f|L_p\|+\|f|L_p\|,
\end{align*}
where the last inequality used \eqref{local-mean-bound} with $a=R=1$.
From $f\in Y^{N,N,1}_{p,q,u}$, we infer that the right-hand side
is finite. Thus, $f$ is a nonzero element of $Y^{N,N,\infty}_{p,q,u}$.
This completes the proof of Theorem \ref{endpoint-triviality}.
\end{proof}

\subsection{Higher-Order Hardy--Sobolev Embedding}
\label{skleinerN}
We next prove that $Y^{N,N,a}_{p,\infty,u}$ embeds continuously
into $F^N_{p,2}$ for $p\in(\frac{d}{d+N},\infty)$ in this subsection.

The space $\mathcal P_{N-1}$ consists of the polynomials of total degree at most
$N-1$, and $\mathcal M$ is the uncentered Hardy--Littlewood maximal operator
over cubes.

\begin{theorem}\label{all-order-endpoint-embedding}
Let $N\in\mathbb{N}$,
$p\in(\frac{d}{d+N},\infty)$, and $u,a\in(0,\infty]$.
Then
\[
 Y^{N,N,a}_{p,\infty,u}\hookrightarrow F^N_{p,2}.
\]
\end{theorem}

Let all the symbols be as in Theorem \ref{all-order-endpoint-embedding}.
Throughout this subsection, $D_a$ is as in \eqref{eq:Da} with $s=N$ and
$q=\infty$.
Let $r\in(0,\min\{1,u\})$ and $f,D_af\in L_r^{\mathrm{loc}}$.
For a cube $Q$ with $\ell(Q)\in(0,\frac{a}{4\sqrt d})$, let
$P_Q\in\mathcal P_{N-1}$ be a best $L_r(Q)$ approximation to $f$.
The averaged Whitney inequality in \cite[Theorem~A.1]{HN} gives
\begin{align}\label{whitney-small-r}
 \left(\frac{1}{|Q|}\int_Q|f-P_Q|^r\,dx\right)^{\frac{1}{r}}
 &\lesssim\left[\frac{\ell(Q)^{-d}}{|Q|}\int_Q
 \int_{|h|<\ell(Q)}|\Delta_h^N f(x)|^r\,dh\,dx\right]^{\frac{1}{r}}\notag\\
 &\lesssim \ell(Q)^N
 \left[\frac{1}{|Q|}\int_Q(D_af)^r\,dx\right]^{\frac{1}{r}},
\end{align}
where the last inequality used H\"older's inequality in $h$ with exponent
$\frac{u}{r}\in(1,\infty]$ and the essential supremum in $D_af$ over
$t\in(\ell(Q),2\ell(Q))\subset(0,a)$, on which $t\sim\ell(Q)$ and
$B({\bf 0},\ell(Q))\subset B({\bf 0},t)$. For $r=1$ we need a modification with a different power $\rho$ on the right-hand side.

\begin{lemma}\label{lone-improvement}
Let $N\in\mathbb{N}$, $a,u\in(0,\infty]$, $\rho\in(\frac{d}{d+N},1)$, and
$r\in(0,\min\{\rho,u\})$. Suppose
$f,D_af\in L_\rho^{\mathrm{loc}}$.
If $Q$ is a cube with edge length
$\ell(Q)\in(0,\frac{a}{4\sqrt d})$, then
$f\in L_1^{\mathrm{loc}}$ and
the polynomial $P_Q$ in \eqref{whitney-small-r} also satisfies
\begin{equation}\label{whitney-lone}
 \frac{1}{|Q|}\int_Q|f-P_Q|\,dx
 \le c\ell(Q)^N
 \left[\frac{1}{|Q|}\int_Q(D_af)^\rho\,dx\right]^{\frac{1}{\rho}},
\end{equation}
where $c$ depends only on $d,N,u,\rho$, and $r$.
\end{lemma}

\begin{proof}
Let $F:=f^b_{N,r;Q}$, with the notation from Step~1 of the proof of
Theorem~\ref{endpoint-triviality}. Applying \eqref{whitney-small-r} on the subcubes of $Q$, we conclude that
$F(x)\lesssim [\mathcal M((D_af)^r\mathbf 1_Q)(x)]^{\frac1r}$ for any
$x\in Q$. From the Hardy--Littlewood maximal theorem with $\frac{\rho}{r}\in(1,\infty)$,
we deduce that
$\|F|L_\rho(Q)\|\lesssim\|D_af|L_\rho(Q)\|$.

For $t\in(0,2^{-d}|Q|)$, the rearrangement estimate in
\cite[(4.11)]{DS84}, in its $b$ version, yields
\[
 (|f-P_Q|\mathbf 1_Q)^*(t)
 \lesssim \int_t^{|Q|}F^*(s)s^{\frac Nd-1}\,ds+t^{\frac Nd}F^*(t),
\]
where $F^*$ is the decreasing rearrangement of $F$ on $Q$.
Since $(|f-P_Q|\mathbf 1_Q)^*$ is decreasing, its integral on
$(0,|Q|)$ is bounded by $2^d$ times its integral on $(0,2^{-d}|Q|)$.
Integrating the last estimate and interchanging the order of integration,
we find that
\begin{align*}
 \int_Q|f-P_Q|\,dx
 \lesssim \int_0^{|Q|}F^*(s)s^{\frac Nd}\,ds
 \lesssim |Q|^{1+\frac Nd-\frac1\rho}\|F|L_\rho(Q)\|,
\end{align*}
where the last inequality used $F^*(s)\le s^{-\frac1\rho}\|F|L_\rho(Q)\|$
and $\rho\in(\frac{d}{d+N},1)$. This gives \eqref{whitney-lone} and, since $P_Q\in L_1(Q)$,
yields $f\in L_1^{\mathrm{loc}}$.
This completes the proof of Lemma \ref{lone-improvement}.
\end{proof}

We turn to the proof of Theorem~\ref{all-order-endpoint-embedding}.
\begin{proof}[Proof of Theorem \ref{all-order-endpoint-embedding}]
Let $f\in Y^{N,N,a}_{p,\infty,u}$, and choose
$\rho\in(\frac{d}{d+N},\min\{p,1\})$ and $r\in(0,\min\{\rho,u\})$.
Since $f,D_af\in L_p$ and $\rho\in(0,p)$, it follows that
$f,D_af\in L_\rho^{\mathrm{loc}}$. Choose $\lambda\in(0,1)$ so that
$4\sqrt d\,\lambda<a$ if $a$ is finite, and let $g:=f(\lambda\cdot)$.
For $\nu\in\{1,p\}$ and any $x\in\mathbb{R}^d$, write
\[
 g^b_{N,\nu}(x):=
 \sup_{\genfrac{}{}{0pt}{}{x\in Q}{\ell(Q)\in(0,1)}}
 \frac{1}{\ell(Q)^N}
 \inf_{P\in\mathcal P_{N-1}}
 \left[\frac{1}{|Q|}\int_Q|g(y)-P(y)|^\nu\,dy\right]^{\frac1\nu},
\]
where the supremum is taken over all cubes $Q$ containing $x$ with $\ell(Q)\in(0,1)$.
Fix $x\in\mathbb{R}^d$. For any such cube $Q$ containing $x$, note that
$\ell(\lambda Q)\in(0,\frac{a}{4\sqrt d})$.
Let $P_{\lambda Q}\in\mathcal P_{N-1}$ be a best $L_r(\lambda Q)$
approximation to $f$, as in \eqref{whitney-small-r}.
The change of variables $z=\lambda y$ and \eqref{whitney-lone} on
$\lambda Q$ give
\begin{align*}
 &\frac{1}{\ell(Q)^N}\inf_{P\in\mathcal P_{N-1}}\frac{1}{|Q|}
 \int_Q|g(y)-P(y)|\,dy\\
 &\quad\le \frac{1}{\ell(Q)^N|Q|}\int_Q|g(y)-P_{\lambda Q}(\lambda y)|\,dy\\
 &\quad= \frac{\lambda^N}{\ell(\lambda Q)^N|\lambda Q|}
       \int_{\lambda Q}|f(z)-P_{\lambda Q}(z)|\,dz\\
 &\quad\lesssim \lambda^N
       \left\{\frac{1}{|\lambda Q|}\int_{\lambda Q}[D_af(z)]^\rho\,dz\right\}^{\frac1\rho}
       \le \lambda^N[\mathcal M((D_af)^\rho)(\lambda x)]^{\frac1\rho},
\end{align*}
where the last inequality used $\lambda x\in\lambda Q$.
Taking the supremum over $Q$ and using the Hardy--Littlewood maximal
theorem with $\frac p\rho\in(1,\infty)$ give
\begin{equation}\label{endpoint-sharp-lp}
 \|g^b_{N,1}|L_p\|\lesssim
 \lambda^{N-\frac{d}{p}}\|D_af|L_p\|.
\end{equation}
Next, we consider the following two cases for $p\in(0,\infty)$.

\emph{Case 1: $p\in(\frac{d}{d+N},1]$.} In this case, by H\"older's inequality, we obtain
$g^b_{N,p}(x)\le g^b_{N,1}(x)$ for any $x\in\mathbb{R}^d$.
From \cite[Theorem~3]{Miy90} and $g,g^b_{N,p}\in L_p$, we infer that
\[
 \|g|h_p\|+\sum_{|\alpha|=N}\|D^\alpha g|h_p\|
 \lesssim \|g|L_p\|+\|g^b_{N,p}|L_p\|,
\]
where $h_p$ denotes Goldberg's local Hardy space \cite{Go79}.

\emph{Case 2: $p\in(1,\infty)$}. In this case, $g,g^b_{N,1}\in L_1^{\mathrm{loc}}$.
For any open cube $U$ with $\ell(U)\in(0,1)$, let $g^b_{N,1;U}$ be
defined as in Step~1 of the proof of Theorem~\ref{endpoint-triviality}.
Restricting the supremum to subcubes of $U$ gives
$g^b_{N,1;U}\le g^b_{N,1}$ on $U$.
Using this bound and \cite[Lemma~2.1 and Theorem~5.6]{DS84}, we conclude that
the weak derivatives $D^\alpha g$, $|\alpha|=N$, exist on $U$ and satisfy
$|D^\alpha g|\lesssim g^b_{N,1}$ almost everywhere on $U$, where the
implicit positive constant is independent of $U$. A countable cover
of $\mathbb{R}^d$ by such cubes yields
$\|D^\alpha g|L_p\|\lesssim\|g^b_{N,1}|L_p\|$.

From the estimates in Cases~1 and~2, together with the identities
$h_p=F^0_{p,2}$ for $p\in(0,1]$ and $L_p=F^0_{p,2}$
for $p\in(1,\infty)$, we deduce that
\[
 \|g|F^0_{p,2}\|+\sum_{|\alpha|=N}\|D^\alpha g|F^0_{p,2}\|
 \lesssim \|g|L_p\|+\|g^b_{N,1}|L_p\|.
\]
Lemma~\ref{flex} and \eqref{coordinate-derivative-characterization}
with $s=m=N$ and $q=2$ yield
\begin{align*}
 \|f|F^N_{p,2}\|
 &\lesssim \|g|F^N_{p,2}\|
 \lesssim \|g|L_p\|+\|g^b_{N,1}|L_p\|\\
 &\lesssim \|f|L_p\|+\|D_af|L_p\|,
\end{align*}
where the last inequality used $g=f(\lambda\cdot)$ and
\eqref{endpoint-sharp-lp}.
This completes the proof of Theorem \ref{all-order-endpoint-embedding}.
\end{proof}

Theorem~\ref{all-order-endpoint-embedding} has the following consequences.

\begin{corollary}\label{example3}
Let $d,N\in\mathbb{N}$ and $u,a\in(0,\infty]$.
\begin{enumerate}
\item If $p\in(1,\infty)$, then
$Y^{N,N,a}_{p,\infty,u}\hookrightarrow W^N_p$.
\item If $p\in(\frac{d}{d+1},\infty)$, then
$Y^{N,N,a}_{p,\infty,u}\hookrightarrow M_p^N$.
\end{enumerate}
\end{corollary}

\begin{proof}
Theorem~\ref{all-order-endpoint-embedding} and Lemma~\ref{bessel}(ii) give (i). Assertion (ii) follows from
Theorem~\ref{all-order-endpoint-embedding} combined with
Theorem~\ref{kosk1} for $N=1$ and Theorem~\ref{kosk2} for $N\in[2,\infty)$.
This completes the proof of Corollary \ref{example3}.
\end{proof}

Recall that the space $\mathbb L_p^N(\mathbb{R}^d)^N$ is defined by the
pointwise difference inequality \eqref{triebel-pointwise-difference}.

\begin{corollary}\label{pointwise-hardy-sobolev}
Let $N\in\mathbb{N}\cap[2,\infty)$ and $p\in(\frac{d}{d+N},1]$. Then
$\mathbb L_p^N(\mathbb{R}^d)^N=F^N_{p,2}$ as sets. Moreover, on this space,
\[
 \|f|F^N_{p,2}\|
 \sim \|f|L_p\|+\inf_g\|g|L_p\|,
\]
where the infimum is taken over all nonnegative $g\in L_p$
satisfying \eqref{triebel-pointwise-difference} and where the implicit positive
constants depend only on $d,N$, and $p$.
\end{corollary}

\begin{proof}
Let $f\in\mathbb L_p^N(\mathbb{R}^d)^N$, and let $g$ satisfy
\eqref{triebel-pointwise-difference}. Choose $u:=\frac{p}{2}$.
By Fubini's theorem, for almost every $x\in\mathbb{R}^d$,
\eqref{triebel-pointwise-difference} holds for almost every $h$ with
$|h|\in(0,1]$. Using this, $u\in(0,1)$, and the changes of variables
$y=x+jh$ for $j\in\{1,\ldots,N\}$, we find that,
for $t\in(0,1)$ and almost every $x\in\mathbb{R}^d$,
\[
 \frac1{t^{N}}\left[\frac1{t^{d}}\int_{B({\bf 0},t)}|\Delta_h^Nf(x)|^u\,dh\right]^{\frac1u}
 \lesssim g(x)+[\mathcal M(g^u)(x)]^{\frac1u}.
\]
Theorem~\ref{all-order-endpoint-embedding} and the Hardy--Littlewood
maximal theorem in $L_{\frac p u}$ give, as in \cite[proof of (4.7)]{Tr10},
\[
 \|f|F^N_{p,2}\|\lesssim\|f|Y^{N,N,1}_{p,\infty,u}\|
 \lesssim\|f|L_p\|+\|g|L_p\|.
\]
Taking the infimum over such $g$ gives $\mathbb L_p^N(\mathbb{R}^d)^N\hookrightarrow F^N_{p,2}$.

For the reverse embedding, let $f\in F^N_{p,2}$.
Since $N>d(\frac1p-1)$, from (ii) and (iii) of
Lemma~\ref{emb1}, it follows that $f\in L_p\cap L_1^{\mathrm{loc}}$
and
\begin{equation}\label{pointwise-f-lp}
 \|f|L_p\|\lesssim\|f|F^N_{p,2}\|.
\end{equation}
By the derivative characterization preceding
\eqref{coordinate-derivative-characterization} and the identity
$F^0_{p,2}=h_p$ in \cite[Section~2.5.8]{Tr83}
and \cite[Theorem~9.2]{NS12}, we obtain
\begin{equation}\label{pointwise-hp-derivatives}
 \sum_{|\alpha|=N}\|D^\alpha f|h_p\|\lesssim\|f|F^N_{p,2}\|,
\end{equation}
where $h_p$ denotes Goldberg's local Hardy space.
Let $G$ be the sum of Miyachi's grand maximal functions
(see \cite[p.\,75]{Miy90} for its precise definition) of $D^\alpha f$,
$|\alpha|=N$, with $m:=N$ and $\alpha:=2N\sqrt d$ therein.
From \cite[(2.3)]{Miy90} with $N>d(\frac1p-1)$, we infer that
\begin{equation}\label{pointwise-maximal-lp}
 \|G|L_p\|\lesssim\|f|F^N_{p,2}\|.
\end{equation}
By \eqref{pointwise-hp-derivatives} and H\"older's inequality on balls of
diameter less than $1$, we conclude that the distributional derivatives
$D^\alpha f$ with $|\alpha|=N$ satisfy the local Hardy-space hypothesis of
\cite[Theorem~4]{Miy90} for any $p_0\in(\frac{d}{d+N},p)$.
Thus, from \cite[(5.15)]{Miy90}, we deduce that, for any cube $Q$ with
$\ell(Q)\in(0,2N)$, there exists a polynomial $P_Q$ of total degree at most
$N-1$ such that
\[
 |f(y)-P_Q(y)|\lesssim\ell(Q)^N G(y)
 \quad\text{for almost every }y\in Q,
\]
where we used $\sqrt d\,\ell(Q)<2N\sqrt d$
and the implicit positive constant is independent of $Q$.

Fix $h\in\mathbb{R}^d$ with $|h|\in(0,1]$. By the countability of the cubes with
rational vertices and the translation invariance of Lebesgue measure,
we find that, for almost every $x\in\mathbb{R}^d$, the estimate for $|f-P_Q|$
holds at $x,x+h,\ldots,x+Nh$ for any such cube $Q$ containing these
points and satisfying $\ell(Q)\in(N|h|,2N|h|)$. Choose one such cube $Q$.
Since $\Delta_h^N P_Q=0$, it follows that
\begin{align*}
 \frac{|\Delta_h^N f(x)|}{|h|^{N}}
 &=\frac{|\Delta_h^N(f-P_Q)(x)|}{|h|^{N}}\\
 &\lesssim \sum_{j=0}^N\frac{|f(x+jh)-P_Q(x+jh)|}{|h|^{N}}
 \lesssim \sum_{j=0}^N G(x+jh).
\end{align*}
Thus, by \eqref{triebel-pointwise-difference}, \eqref{pointwise-f-lp},
and \eqref{pointwise-maximal-lp}, we obtain the reverse embedding.
This completes the proof of Corollary~\ref{pointwise-hardy-sobolev}.
\end{proof}

\noindent\textbf{Acknowledgements.}
The main mathematical ideas and approaches in this article
originated from the authors. Generative AI tools were used as
supplementary aids during the exploratory and manuscript-preparation
stages, particularly in refining the presentation and examining
technical details. All mathematical arguments and proofs in the
final manuscript were independently verified and finalized by
the authors, who take full responsibility for their correctness.

Marc Hovemann and Winfried Sickel thank D.~Bazarkhanov,
V.~I.~Burenkov, M.~Gol'dman,
V.~Kolyada, and H.~Triebel for helpful comments on Proposition
\ref{besov}, including details of its proof for $N\in(1,\infty)$.

\bigskip
\noindent\begin{minipage}{\linewidth}
\noindent Marc Hovemann
\medskip

\noindent Faculty of Mathematics and Computer Science,
Friedrich-Schiller-Universit\"at Jena,
Inselplatz 5, Jena 07743, Germany
\smallskip

\noindent\textit{E-mail:} \texttt{marc.hovemann@uni-jena.de}
\end{minipage}

\bigskip
\noindent\begin{minipage}{\linewidth}
\noindent Winfried Sickel
\medskip

\noindent Mathematisches Institut,
Friedrich-Schiller-Universit\"at Jena,
Jena 07743, Germany
\smallskip

\noindent\textit{E-mail:} \texttt{winfried.sickel@uni-jena.de}
\end{minipage}

\bigskip
\noindent\begin{minipage}{\linewidth}
% Corresponding author: to be designated.

\noindent Dachun Yang, Wen Yuan, and Yirui Zhao

\medskip

\noindent Laboratory of Mathematics and Complex Systems
(Ministry of Education of China), School of Mathematical Sciences,
Institute for Advanced Study, Beijing Normal University,
Beijing 100875, The People's Republic of China

\smallskip

\noindent\textit{E-mails:} \texttt{dcyang@bnu.edu.cn} (D. Yang)

\noindent\phantom{\textit{E-mails:}} \texttt{wenyuan@bnu.edu.cn} (W. Yuan)

\noindent\phantom{\textit{E-mails:}} \texttt{yiruizhao@mail.bnu.edu.cn} (Y. Zhao)
\end{minipage}

\end{document}